\pdfoutput=1
\documentclass[11pt]{article}
\usepackage[a4paper,total={155mm,237mm},left=27.5mm,top=30mm]{geometry}
\usepackage[T1]{fontenc}
\usepackage{lmodern,microtype}
\usepackage{amssymb,amsthm,amsmath,mathtools}
\usepackage{bm}
\usepackage{booktabs,array}
\usepackage{enumitem}
\usepackage{graphicx,xcolor,leftindex}
\usepackage{tikz,tikz-cd}
\usetikzlibrary{arrows.meta,positioning,calc}
\usepackage{authblk}
\definecolor{ink}{HTML}{183549}
\definecolor{teal}{HTML}{246A72}
\definecolor{pale}{HTML}{EDF3F5}
\definecolor{muted}{HTML}{53636E}
\usepackage[colorlinks=true,linkcolor=ink,citecolor=ink,urlcolor=teal]{hyperref}

\newcommand{\N}{\mathbb{N}}

\newcommand{\R}{\mathbb{R}}

\newcommand{\sphere}[1]{\mathbb{S}^{#1}}

\newcommand{\vct}[1]{\mathbf{#1}}
\newcommand{\Hyp}{\mathsf{H}}   
\newcommand{\cK}{\mathcal{K}}
\newcommand{\cF}{\mathcal{F}}

\newcommand{\cL}{\mathcal{L}}

\newcommand{\cU}{\mathcal{U}}
\newcommand{\cV}{\mathcal{V}}

\DeclareMathOperator{\lin}{\operatorname{lin}}
\DeclareMathOperator{\Proj}{\Pi}
\DeclareMathOperator{\pos}{pos}
\DeclareMathOperator{\aff}{aff}
\DeclareMathOperator{\conv}{conv}

\DeclareMathOperator{\relint}{relint}

\DeclareMathOperator{\intr}{int}
\DeclareMathOperator{\dist}{dist}
\DeclareMathOperator{\vol}{vol}
\DeclarePairedDelimiter{\ceil}{\lceil}{\rceil}
\DeclarePairedDelimiter{\abs}{\lvert}{\rvert}
\DeclarePairedDelimiter{\norm}{\lVert}{\rVert}
\DeclarePairedDelimiter{\inner}{\langle}{\rangle}

\newtheorem{theorem}{Theorem}[section]
\newtheorem{proposition}[theorem]{Proposition}
\newtheorem{corollary}[theorem]{Corollary}
\newtheorem{lemma}[theorem]{Lemma}
\newtheorem{conjecture}[theorem]{Conjecture}
\theoremstyle{definition}
\newtheorem{definition}[theorem]{Definition}
\newtheorem{remark}[theorem]{Remark}
\newtheorem{example}[theorem]{Example}
\hypersetup{pdftitle={Orthoscheme Dissections},pdfauthor={Martin Lotz}}

\title{The orthoscheme dissection of a simplex}
\author{Martin Lotz}
\affil{Mathematics Institute, University of Warwick}

\begin{document}

\maketitle

\begin{abstract}
We show that every Euclidean $d$-simplex can be dissected into a finite number of orthoschemes, for any dimension $d\geq 3$.
\end{abstract}

\section{Introduction}
An orthoscheme is a simplex whose vertices admit an ordering so that the successive steps are mutually perpendicular. While a simplex is the higher-dimensional generalization of a triangle, an orthoscheme generalises the notion of a right-angled triangle. A standard result, with wide-ranging applications in pure and applied mathematics, is the fact that every polytope can be dissected into simplices. It is well-known that triangles can be further dissected into right triangles by drawing the incircle, the perpendiculars from the incentre to the sides, and the segments from the incentre to the vertices.
In this article, we prove an analogous result for orthoschemes in arbitrary dimension, settling a conjecture of Hadwiger~\cite{hadwiger1956dissection,hadwiger1957vorlesungeninhalt} (see also~\cite[Conjecture 23]{brandts2009nonobtusesimplicial}). Orthoschemes can thus be seen as universal building blocks for polytopes.

\begin{theorem}\label{thm:main}
Every Euclidean simplex can be dissected into finitely many orthoschemes.
\end{theorem}

\begin{figure}[htbp]
    \centering
  \begin{tikzpicture}[font=\small,line join=round,line cap=round,
    view/.style={x={(1.8cm,.24cm)},y={(.88cm,.64cm)},z={(0cm,2.7cm)}},
    edge/.style={draw=ink,line width=.8pt},
    hidden edge/.style={draw=muted,densely dashed,line width=.55pt},
    cut/.style={draw=teal,line width=.9pt},
    path edge/.style={draw=teal!80!black,line width=1.8pt},
    heading/.style={font=\small}]
\def\tetrapoints{\coordinate (A) at (-1,0,0); \coordinate (B) at (1,0,0);
  \coordinate (C) at (0,-1,1); \coordinate (D) at (0,1,1);
  \coordinate (M) at (0,0,0);  \coordinate (F) at (0,0,1);}
\begin{scope}[view]
  \tetrapoints
  \fill[teal!19] (M)--(C)--(D)--cycle;
  \draw[hidden edge] (A)--(D);
  \draw[cut,densely dashed] (M)--(D);
  \draw[edge] (A)--(B)--(D)--(C)--cycle (B)--(C);
  \draw[cut] (M)--(C)--(D);
  \foreach \pt/\place in {A/below left,B/below right,C/left,D/above,M/below}
    {\fill[ink] (\pt) circle (1.3pt) node[\place,inner sep=2pt] {$\pt$};}
\end{scope}

\begin{scope}[xshift=5.25cm]
  \begin{scope}[view]
    \tetrapoints
    \fill[teal!13] (A)--(M)--(C)--cycle;
    \fill[teal!29] (M)--(F)--(C)--cycle;
    \draw[hidden edge] (A)--(D) (A)--(F);
    \draw[edge] (A)--(C)--(D)--(M) (M)--(C);
    \draw[path edge] (A)--(M)--(F)--(C);
\draw[cut] (-.13,0,0)--(-.13,0,.09)--(0,0,.09);
    \draw[cut] (0,0,.91)--(0,-.13,.91)--(0,-.13,1);
    \foreach \pt/\place in {A/below left,M/below right,F/above left,C/left,D/above}
      {\fill[ink] (\pt) circle (1.3pt) node[\place,inner sep=2pt] {$\pt$};}
  \end{scope}
\end{scope}

\begin{scope}[shift={(9.25,1.52)}]
  \fill[teal!29] (-1.25,-1.25) rectangle (0,0);
  \draw[edge] (-1.25,-1.25) rectangle (1.25,1.25);
  \draw[cut] (-1.25,0)--(1.25,0) (0,-1.25)--(0,1.25);
  \foreach \xx/\yy/\pair in {-.625/-.625/AC,.625/-.625/BC,
                              -.625/.625/AD,.625/.625/BD}
    {\node at (\xx,\yy) {$T_{\pair}$};}
\end{scope}
\end{tikzpicture}
   \caption{Left, the first cut passes through \(M,C,D\). Centre, the
  second cut meets the half containing \(A\) in triangle \(AMF\).
  Right, a horizontal slice halfway up shows all four pieces, with \(T_{AC}\) shaded.}
  \label{fig:tetra-worked}
\end{figure}
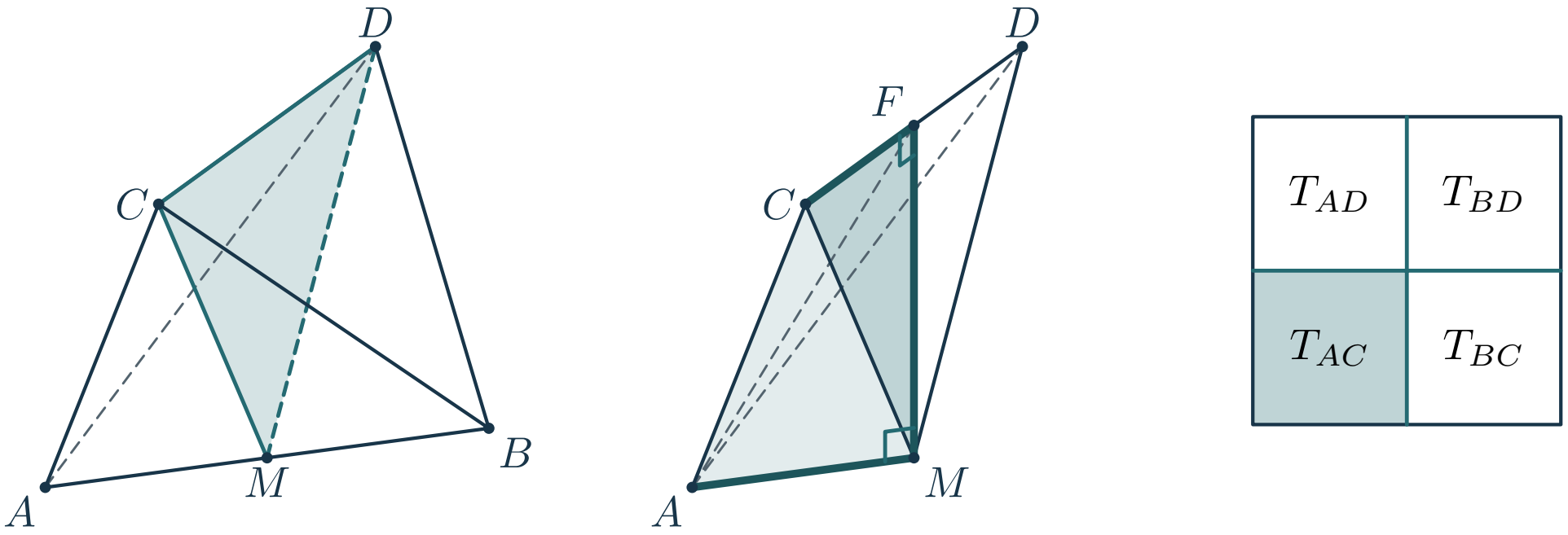

To illustrate the idea of our construction, consider first a regular tetrahedron $T$ with all edges of equal length, as shown in Figure~\ref{fig:tetra-worked}.
The two cuts split the tetrahedron into four pieces. For $X\in\{A,B\}$ and $Y\in\{C,D\}$, the pieces $T_{XY}=[X,M,F,Y]$ form four congruent orthoschemes. Assume that the edges have length $2$ and that $A=(-1,0,0)$, $B=(1,0,0)$, $C=(0,-1,h)$ and $D=(0,1,h)$ with $h=\sqrt{2}$, so that $AB$ is parallel to the $x$-axis and $CD$ is parallel to the $y$-axis at height $h$. For every $t\in (0,1)$, any point at height $th$ is a convex combination of a point in $AB$ and a point in $CD$, and the section at height $th$ parallel to the $xy$-plane is the rectangle
\begin{equation*}
  \{(x,y,th)\colon -(1-t)\leq x\leq 1-t, -t\leq y\leq t\}
\end{equation*}
Every sign combination of $x$ and $y$ corresponds to one of the four orthoschemes, and every point of the tetrahedron at height $th$, $t\in (0,1)$, with $x\neq 0$ and $y\neq 0$ lies in exactly one orthoscheme. At the limit $t\in \{0,1\}$, the sections reduce to the original edges. This shows that the orthoschemes dissect the tetrahedron (which is also obvious from the construction).

\begin{figure}[htbp]
  \centering
  \begin{tikzpicture}[font=\small,line cap=round,line join=round,
 edge/.style={draw=ink,line width=.9pt},
 cut/.style={draw=teal,line width=1pt}]
\begin{scope}[shift={(0,.38)},x={(3.8cm,0cm)},y={(1.05cm,2.12cm)}]
  \fill[teal!27] (1/3,.5)--(2/3,.5)--(2/3,1)--(1/3,1)--cycle;
  \draw[edge] (0,0)--(1,0)--(1,1)--(0,1)--cycle;
  \draw[cut] (1/3,0)--(1/3,1) (2/3,0)--(2/3,1) (0,.5)--(1,.5);
  \node[below,inner sep=4pt] at (.5,0) {parallel to \(AB\)};
  \node[above,sloped,rotate=64,inner sep=3pt] at (.012,.53) {\small parallel to \(CD\)};
\end{scope}
\begin{scope}[shift={(8.6,-.06)},x={(7.8cm,1.7cm)},y={(10.5cm,-6.3cm)},z={(0cm,3.1cm)}]
  \coordinate (O) at (0,0,0); \coordinate (B) at (0,.16,.12);
  \coordinate (L) at (-.25,0,1); \coordinate (R) at (.25,0,1);
  \foreach \id/\u in {a/.4,c/.55}{
    \pgfmathsetmacro{\s}{(\u-.12)/.88}
    \coordinate (OL\id) at ({-.25*\u},0,\u);
    \coordinate (OR\id) at ({ .25*\u},0,\u);
    \coordinate (BL\id) at ({-.25*\s},{.16*(1-\s)},\u);
    \coordinate (BR\id) at ({ .25*\s},{.16*(1-\s)},\u);
  }
  \fill[teal!10] (OLa)--(BLa)--(BLc)--(OLc)--cycle;
  \fill[teal!17] (BLa)--(BRa)--(BRc)--(BLc)--cycle;
  \fill[teal!21] (OLa)--(ORa)--(BRa)--(BLa)--cycle;
  \fill[teal!30] (OLc)--(ORc)--(BRc)--(BLc)--cycle;
  \draw[edge] (O)--(B)--(R)--(L)--cycle (B)--(L);
  \draw[ink!60,dashed] (O)--(R);
  \foreach \id in {a,c}{
    \draw[cut] (OL\id)--(BL\id)--(BR\id);
    \draw[cut,dashed] (BR\id)--(OR\id)--(OL\id);
  }
  \foreach \pt/\label/\place in {O/{\mathbf{0}}/below left,B/{r\mathbf{e}}/below right,
                                   L/{\mathbf{p}+h\mathbf{q}_1}/left,R/{\mathbf{p}+h\mathbf{q}_2}/above right}
    {\fill[ink] (\pt) circle (1.3pt) node[\place,inner sep=2pt] {$\label$};}
  \draw[ink!55] (BRa)--++(1.05cm,0cm) node[right,text=ink] {\(u=2r\)};
  \draw[ink!55] (BRc)--++(1.08cm,0cm) node[right,text=ink] {\(u=2r+w\)};
\end{scope}
\end{tikzpicture}
   \caption{Left, a section of a tetrahedron parallel to two opposite edges. Right, a needle with its near cap and one layer.}
  \label{fig:tetra-short-edge}
\end{figure}
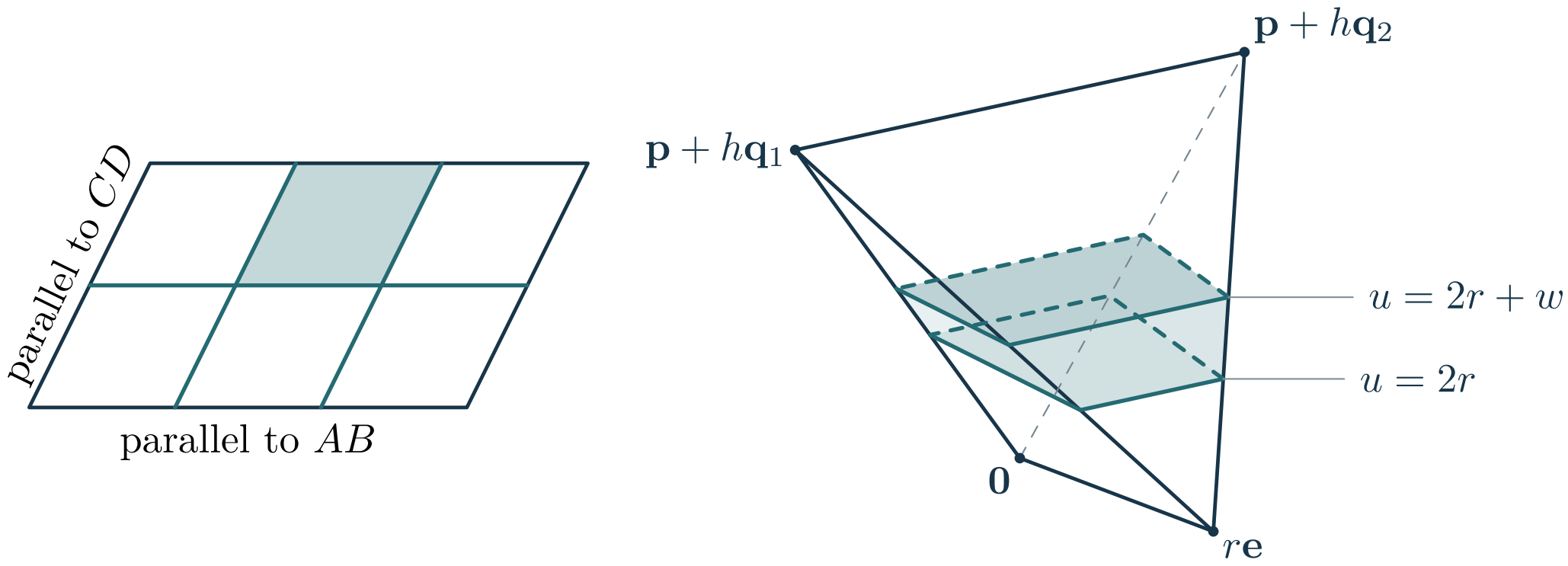

Consider now a general, non-degenerate tetrahedron $T$ and label the vertices in the same way as before. The edges $AB$ and $CD$ lie in distinct parallel planes spanned by their directions, and at a fraction $t\in(0,1)$ of the distance between these planes the section of $T$ is the parallelogram
\begin{equation*}
  \{(1-t)\left(A+s(B-A)\right)+t\left(C+v(D-C)\right)\colon s,v\in [0,1]\}.
\end{equation*}
Subdividing both edges (not necessarily in the middle and not necessarily into two pieces) subdivides each of these parallelograms into smaller ones, as shown in the left panel of Figure~\ref{fig:tetra-short-edge}, and the join of a subsegment of $AB$ with a subsegment of $CD$ is a small tetrahedron. Unlike in the regular case, the small tetrahedra are in general not orthoschemes. They are thin, however, and thin simplices can be handled by induction on the dimension. The argument has three steps, which we describe for the tetrahedron and which carry over to arbitrary dimension.

In the first step, we take one subsegment of $AB$ as the \emph{near edge} $[\vct{0},r\vct{e}]$, with $\vct{e}$ a unit vector along $AB$ and $r>0$ small, and join it with the whole \emph{far edge} $CD=[\vct{v}_1,\vct{v}_2]$. It suffices to dissect the tetrahedron $[\vct{0},r\vct{e},\vct{v}_1,\vct{v}_2]$ for all sufficiently small $r$. How small $r$ has to be may depend on the position of the origin on $AB$, and a compactness argument along $AB$ takes care of this.

In the second step, we bisect the far edge repeatedly. If $[\vct{0},r\vct{e},\vct{v}_1,\vct{v}_2]$ could not be dissected for small $r$, then the same would be true for one half of the far edge, then for one half of that half, and so on. These nested subsegments shrink to a point $\vct{p}$ of $CD$. After some transformations and cuts, we reduce the problem to the dissection of flat tetrahedra and 
a tetrahedron whose far edge has the form $\vct{p}+hQ$, with $Q$ an interval perpendicular to $\vct{p}$, and where both $r$ and $h$ are small. A plane orthogonal to $\vct{p}$ at level $u=\inner{\vct{p},\vct{x}}=2r$ separates a cap with the near edge from the rest of the simplex, as shown in Figure~\ref{fig:tetra-short-edge}. Inside the cap, two planes through the endpoints of the near edge separate two pyramids from a middle part, which consists of short parallel segments over a quadrilateral. Above the cap we cut the needle by planes perpendicular to $\vct{p}$ into layers. The section at level $u$ is a quadrilateral with two sides parallel to $Q$, whose lengths are comparable to $hu$, and the thickness of a layer is chosen comparable to this length. Each layer is cut into tetrahedra that either approach a planar quadrilateral or are pyramids over a triangle with a short edge. The pieces arising in this way are again flat or thin, and are dealt with using the lower-dimensional case, which here is the dissection of polygons into right triangles.

The proof of Theorem~\ref{thm:main} is by induction on the dimension $d$ and follows the steps described for the tetrahedron. 
The difference is that we joing segments of an edge with the opposite $(d-2)$-face $F$, which reduces the problem to dissecting simplices $[\vct{0},r\vct{e}]*F$ with a short edge. The precise statement is Theorem~\ref{thm:short-edges}, and Section~\ref{sec:induction} derives Theorem~\ref{thm:main} from it by a compactness argument.
To prove Theorem~\ref{thm:short-edges}, we subdivide the far face $F$ into small cells. If no subdivision makes the resulting simplex dissectable, we could choose cells nested inside each other and shrinking to a point $\vct{p}$ of $F$, such that the join of each cell with a short edge fails to be dissectable no matter how short the edge is. From Proposition~\ref{prop:rays} it follows that we can assume that each cell lives in the hyperplane through and perpendicular to $\vct{p}$. The join of a short edge with such a cell is dissectable once the edge and the cell are small enough (Proposition~\ref{prop:needle}).

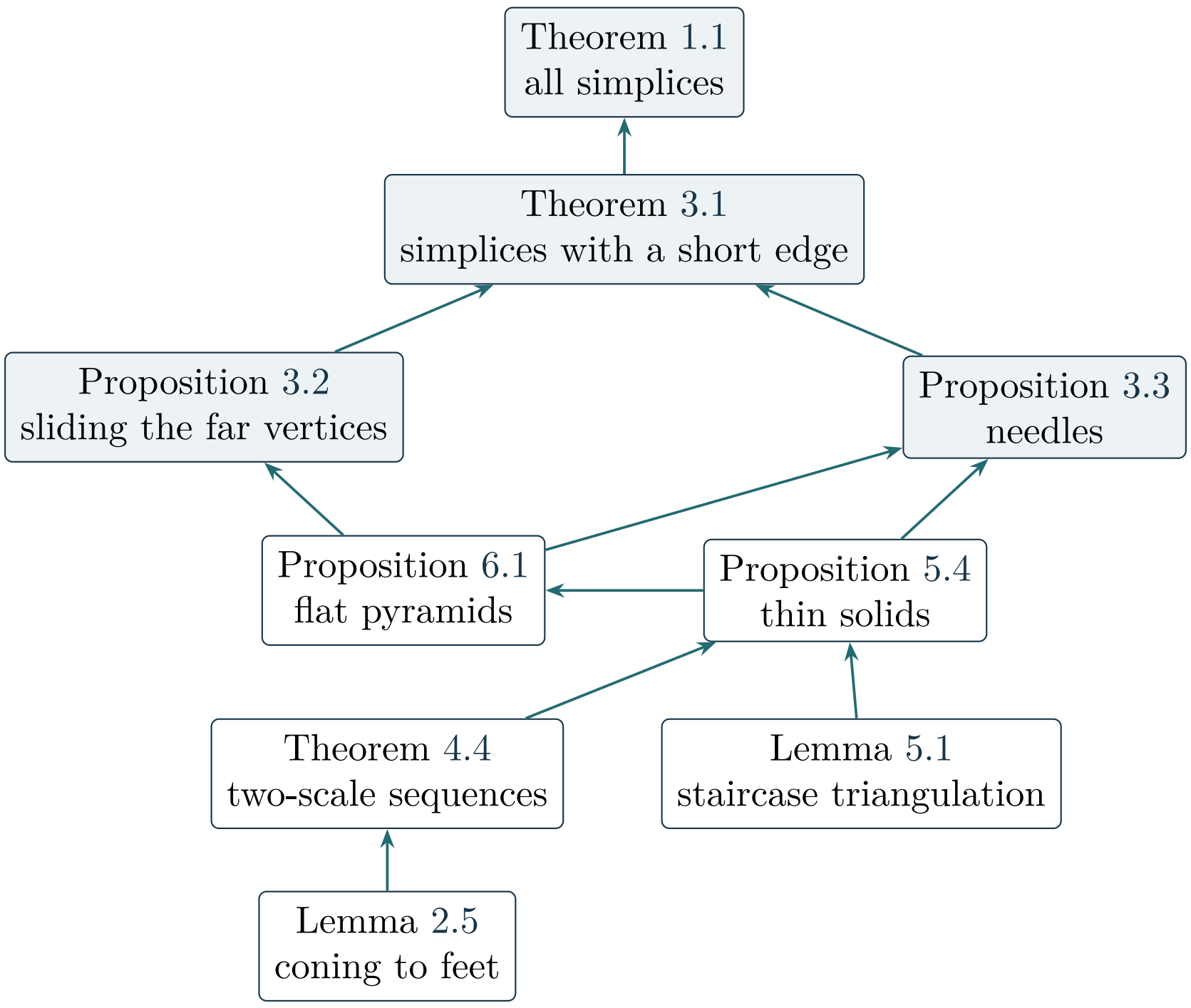
\begin{figure}[htbp]
  \centering
  \begin{tikzpicture}[font=\small,
  box/.style={draw=ink,rounded corners=2pt,align=center,inner sep=4pt,
              fill=pale,minimum height=9mm},
  tool/.style={box,fill=white},
  arr/.style={-{Stealth[length=5pt]},draw=teal,line width=.7pt}]
\node[box] (main) at (0,0) {Theorem~\ref{thm:main}\\ all simplices};
\node[box] (step) at (0,-1.55) {Theorem~\ref{thm:short-edges}\\ simplices with a short edge};
\node[box] (rays) at (-3.9,-3.2) {Proposition~\ref{prop:rays}\\ sliding the far vertices};
\node[box] (needle) at (3.9,-3.2) {Proposition~\ref{prop:needle}\\ needles};
\node[tool] (flat) at (-2.05,-4.9) {Proposition~\ref{prop:flat-pyramid}\\ flat pyramids};
\node[tool] (thin) at (2.05,-4.9) {Proposition~\ref{prop:thin}\\ thin solids};
\node[tool] (two) at (-2.2,-6.6) {Theorem~\ref{thm:two-scale}\\ two-scale sequences};
\node[tool] (stair) at (2.2,-6.6) {Lemma~\ref{lem:stairs}\\ staircase triangulation};
\node[tool] (flag) at (-2.2,-8.2) {Lemma~\ref{lem:coning}\\ coning to feet};
\draw[arr] (step)--(main);
\draw[arr] (rays)--(step);
\draw[arr] (needle)--(step);
\draw[arr] (flat)--(rays);
\draw[arr] (thin)--(flat);
\draw[arr] (thin)--(needle);
\draw[arr] (flat)--(needle);
\draw[arr] (two)--(thin);
\draw[arr] (stair)--(thin);
\draw[arr] (flag)--(two);
\end{tikzpicture}
   \caption{The structure of the proof.}
  \label{fig:roadmap}
\end{figure}

Both propositions rely on two tools. The first concerns thins solids that have a base $P$ in some directions and, in the perpendicular directions, fibres that are translates of multiples of a polytope $Q$, scaled by a factor that tends to zero. The polytopes $P$ and $Q$ have dimension less than $d$ and are dissectable by the induction hypothesis. A staircase triangulation, built from orthoschemes in $P$ and in $Q$, cuts a thin solid into simplices that each have a path of \emph{nearly} perpendicular steps, some of length of order one and some of the order of the small factor. Theorem~\ref{thm:two-scale}, the technical core of the paper, shows that such simplices are dissectable into a number of orthoschemes that is bounded in terms of the dimension. This is the only place where orthoschemes are actually constructed, and the construction consists of dropping perpendiculars from suitably chosen points onto nested sequences of faces (Lemma~\ref{lem:coning}). The resulting statement about thin solids is Proposition~\ref{prop:thin}. The second tool concerns flat pyramids, which are simplices whose vertices approach a hyperplane (Proposition~\ref{prop:flat-pyramid}). They are reduced to thin solids by a sequence of cuts. Figure~\ref{fig:roadmap} shows how the statements depend on each other.

The number of orthoschemes produced by the construction depends on the simplex. The thresholds for the subdivision of an edge depend on the position along the edge, and the number of layers of a needle grows as the needle becomes thinner. In particular, the proof gives no bound on the number of pieces that depends only on the dimension. We return to this question in Section~\ref{sec:conclusions}.

\subsection{History of the problem and related work}
Orthoschemes were first introduced by Schl\"afli in 1853~\cite{schlafli1901kontinuitaet}. The decomposition of a triangle into right triangles is classic: take the incircle of the triangle and draw the perpendiculars to the sides and the segments to the vertices from the incentre. Schoute~\cite{schoute1905mehrdimensionalegeometrie} claimed that essentially the 
same argument works to decompose a $d$-simplex into $(d+1)!$ orthoschemes. The construction does work for \emph{regular} simplices, and the pieces are the congruent orthoschemes of Coxeter's face flags \cite[\S 7.6, 7.9]{coxeter1973regularpolytopes}, see also Corollary~\ref{cor:flag}.
In 1956, Hadwiger~\cite{hadwiger1956dissection} gave a counterexample (attributed to H.~Kummer) to Schoute's claim, showing that the decomposition is not always possible.
Shortly after, Lenhard~\cite{lenhard1960orthogonaltetraeder} gave a dissection of a tetrahedron into at most twelve orthoschemes and B\"ohm
exhibited a tetrahedron that needs all twelve~\cite{bohm1980orthogonaltetraeder}. For arbitrary four-simplices Kharazishvili
obtained a bound of 730 pieces in 1977, Kaiser obtained 610 in 1986, and
Tschirpke obtained 500 in 1993~\cite{kharazishvili1977orthogonalsimplexes,kaiser1986orthoscheme,tschirpke1993dissection}. Tschirpke also settled dimension five, with at most 12{,}598{,}800 pieces
\cite[\S2, p.~7]{tschirpke1994fivedimensional}. B\"ohm's paper includes non-Euclidean
tetrahedra, and Tschirpke's paper includes spherical and hyperbolic simplices of
dimension five. In their survey of
2009, Brandts, Korotov, Křížek and Šolc state the general problem as a
conjecture and report that it is settled for $d\le5$ only
\cite[Conjecture~23]{brandts2009nonobtusesimplicial}. We note that a signed decomposition --- a decomposition of the indicator function $\mathbf{1}_P=\sum_{i=1}^n \sigma_i \mathbf{1}_{P_i}$ for some signs $\sigma_i\in\{\pm 1\}$ --- has been established already by Schl\"afli~\cite[\S25, pp.~76--78]{schlafli1901kontinuitaet}
and variants of it play a role in the classification of invariant valuations \cite{chen2004hadwiger,knoerr2026sphericalvaluations,knoerr2026polytopalvaluations,lotz2026hadwiger}.

There has been a related strand of work on dissecting orthoschemes and simplices without obtuse angles. The altitude cuts a right triangle into two right triangles. Coxeter cut
a three-dimensional orthoscheme into three orthoschemes
\cite{coxeter1989trisection}. Debrunner dissected a $d$-dimensional
orthoscheme in Euclidean, spherical or hyperbolic space into $d+1$
orthoschemes, with one free parameter \cite{debrunner1990dissection}, and Brandts,
Korotov and Křížek dissected a Euclidean one into $d$ orthoschemes
\cite{brandts2007pathsimplex}. The latter authors also show that a simplex without
obtuse dihedral angles is cut into $(d+1)!$ orthoschemes from any of its
interior points \cite[Theorem~3.2]{brandts2007pathsimplex}. 

Orthoschemes have also been studied in numerical analysis as \emph{path-simplices},
that have some relevance for the finite element method; see \cite{ciarlet1973maximumprinciple},
\cite[\S4]{brandts2009nonobtusesimplicial} or~\cite{brandts2020simplicialpartitions}. Dissections of orthoschemes into
orthoschemes are useful to refine meshes~\cite{korotov2005nonobtuserefinement,brandts2007pathsimplex}.

\subsection{Organisation of the paper}
In Section~\ref{sec:preliminaries}, we collect facts from convex geometry that will be used later. When a result is folklore or not readily accessible, we include a proof. In Section~\ref{sec:induction}, we state our main technical theorem about simplices with a short edge and
prove~Theorem~\ref{thm:main} by induction. The proof of the technical theorem is reduced to two propositions, one on sliding the far vertices along rays and one on needles, whose proofs occupy the rest of the paper. Section~\ref{sec:orthogonal-limits} shows that simplices whose paths have nearly perpendicular steps on two scales are dissectable, and does not use the induction hypothesis. Section~\ref{sec:thin-solids} introduces the staircase triangulation and uses it, together with the induction hypothesis, to dissect thin solids. Section~\ref{sec:flat} deals with simplices that flatten onto a hyperplane and derives the proposition on sliding the far vertices. Section~\ref{sec:needle} dissects needles and thereby completes the proof. Finally, Section~\ref{sec:conclusions} states a conjecture on the number of pieces, derives the spherical case from the Euclidean one, and comments on the hyperbolic case.

\subsection{Notation and conventions}
We write $\N$ for the natural numbers starting from $1$ and $[d]=\{1,2,\ldots,d\}$ for the set of integers from $1$ to $d$.
For a sequence we often omit the index set and write $(P_j)=(P_j)_{j\in \N}$.
We use boldface for vectors in order to distinguish them from scalars
and denote the coordinates of a vector $\vct{x}$ as $x_1,\dots,x_d$. The vertices of the tetrahedra in our examples are an exception and are denoted by capital letters $A,B,C,D$.
We write $\inner{\vct{x},\vct{y}}$ for the Euclidean inner product, $\norm{\vct{x}}$ for the corresponding norm, and $\vct{x}^{\perp}$ for the orthogonal complement of $\vct{x}$.
Following the convention of Schneider~\cite{schneider2014convexbodies}, we write $\lin S$ for the linear span, $\aff S$ for the affine span, $\conv S$ for the convex hull, $\pos S$ for the positive hull, and $L(S):=\aff S-\aff S$ for the direction space of $S$. The dimension of a polytope is the dimension of its affine span, and $\relint P$ and $\intr P$ denote the relative interior and the interior of $P$.
For a closed convex set $C\subseteq \R^d$ and $\vct{p}\in \R^d$, we write $\Proj_C(\vct{p})$ for the orthogonal projection
of $\vct{p}$ onto $C$, and $\dist(\vct{p},C)$ for the distance of $\vct{p}$ from $C$. We write $[\vct{v}_1,\dots,\vct{v}_m]$ for the convex hull of a finite set of vectors, and for line segments often omit the brackets and write $\vct{v}_1\vct{v}_2$. A face of a simplex is often identified with its set of vertices, and for a set $M$ of vertices and a point $\vct{x}$ we write $\vct{x}_M$ for the orthogonal projection of $\vct{x}$ onto $\aff M$.

Most statements in this paper are about sequences. A subscript on a vertex or a step labels its position, while a superscript records the term of the sequence, so that $\vct{v}_i^j$ is the $i$-th vertex of the $j$-th simplex. For paths we write the sequence index in brackets, as in $\vct{s}^{(j)}_k$, and an unindexed symbol in a statement about limits denotes the limit. When the index $j$ is clear from the context we omit it. For sequences $(a_j)$ and $(b_j)$ of positive numbers we write $a_j=O(b_j)$ if $a_j/b_j$ is bounded, $a_j=o(b_j)$ if $a_j/b_j\to 0$, and $a_j\asymp b_j$ if $a_j/b_j$ stays between two positive constants. For vectors, $\vct{x}^j=\vct{x}+O(b_j)$ means that $\norm{\vct{x}^j-\vct{x}}=O(b_j)$. The $k$-dimensional volume is denoted by $\vol_k$.

\subsection{Use of AI}
The paper was written by the author and revised using of Anthropic's Claude Code (Fable 5.2), who also 
provided the TikZ templates. During the research phase, OpenAI's Codex (Astra 6.2) was used to 
work out the convergence of two-scale sequences in Section~\ref{sec:orthogonal-limits} and the technical implementation of the geometric ideas in Sections 6 and 7.

\section{Preliminaries}\label{sec:preliminaries}
We work in $d$-dimensional Euclidean space ($d\geq 1$), which we identify with $\R^d$. We assume familiarity with the basic concepts of convex geometry. A polytope is the convex hull of finitely many points.
An $n$-simplex is the convex hull $[\vct{v}_0,\dots,\vct{v}_n]$ of $n+1$ affinely independent vertices, $n\in [d]$. A \emph{labelled} simplex is a simplex together with an ordering of its vertices. If the $\vct{v}_i$ are affinely dependent, we call this a \emph{degenerate simplex} (note that this need not be a simplex in its span). A face of a simplex is the convex hull of a subset of its vertices, and is itself a simplex. A facet is a proper face of maximal dimension. A \emph{path} is a list $\vct{s}=(\vct{s}_1,\ldots,\vct{s}_n)$
of $n$ vectors, called \emph{steps}. The convex hull
\begin{equation}\label{eq:path}
   P(\vct{s})=[\vct{0},\vct{s}_1,\vct{s}_1+\vct{s}_2,\dots,\vct{s}_1+\cdots+\vct{s}_n]
\end{equation}
is an $n$-simplex if and only
if $\vct{s}_1,\ldots,\vct{s}_n$ are linearly independent, and every labelled
$n$-simplex is a translate of $P(\vct{s})$ for exactly one path
$\vct{s}$, with $\vct{v}_k-\vct{v}_{k-1}=\vct{s}_k$ for $k\in [n]$. An \emph{orthoscheme} is a labelled simplex such that the steps $\vct{s}_i$ in the path representation are mutually orthogonal.

\subsection{Dissections}
  A \emph{dissection} of a polytope $P$ is a finite family of polytopes $\mathcal{P}=\{P_1,\dots,P_k\}$ such that $P=\bigcup_{P_i\in \mathcal{P}} P_i$, the $P_i$ have the same dimension as $P$, and the relative interiors of the $P_i$ are pairwise disjoint.
A simple example of a dissection of a polytope $P$ is given by the sets $\conv(F\cup\{\vct{p}\})$ for a point $\vct{p}\in P$, where $F$ runs over all facets of $P$ that do not contain $\vct{p}$. A simplicial dissection is given by the \emph{barycentric subdivision}, which 
is as follows. Let $F_0\subsetneq F_1\subsetneq \cdots \subsetneq F_n$ be a chain of non-empty faces of $P$, where $\dim P = n$, such that $\dim F_i = i$ for all $i\in \{0,\dots,n\}$. Let $\vct{x}_i$ be the vertex mean of $F_i$, that is, the sum of its vertices divided by their number. The convex hull $[\vct{x}_0,\dots,\vct{x}_n]$ forms a simplex, and the barycentric subdivision of $P$ consists of all such simplices for all complete face chains in the face lattice of $P$.

A key observation that forms the basis of our approach is the following well-known result.
Given two disjoint convex polytopes $P,Q$, their \emph{join} is defined as $P*Q:=\conv(P\cup Q)$. 

\begin{lemma}
Let $P,Q$ be disjoint polytopes in $\R^d$ such that $\dim P*Q=\dim P+\dim Q+1$.  
If $\{P_i\}_{i\in I}$ and $\{Q_j\}_{j\in J}$ are two dissections of $P$ and $Q$, respectively, then $\{P_i*Q_j\}_{i\in I,j\in J}$ is a dissection of $P*Q$. 
\end{lemma}

In particular, if $S$ is a simplex and $F,G$ are two disjoint faces such that their vertices span $S$, then $F*G=S$ and a dissection $\{F_i\}_{i\in I}$ of $F$ and a dissection $\{G_j\}_{j\in J}$ of $G$ give a dissection $\{F_i*G_j\}_{i\in I,j\in J}$ of $S$. 

The following is a classic simplicial subdivision due to Freudenthal~\cite{freudenthal1942simplizialzerlegungen}.

\begin{lemma}\label{lem:simplex-dissectable}
Let $S=[\vct{v}_0,\dots,\vct{v}_{n}]$ be a labelled $n$-simplex in $\R^n$ with steps $\vct{s}_i=\vct{v}_i-\vct{v}_{i-1}$. For a permutation $\sigma$, define 
\begin{equation*}
  S_\sigma = [\vct{0},\vct{s}_{\sigma(1)},\vct{s}_{\sigma(1)}+\vct{s}_{\sigma(2)},\dots,\vct{s}_{\sigma(1)}+\dots+\vct{s}_{\sigma(n)}].
\end{equation*}
Then for every integer $N\geq 1$, there exists a dissection $\mathcal{K}_N(S)$ of $S$ into simplices, each of which is a translate of $N^{-1}S_\sigma$ for some permutation $\sigma$, and such that each simplex of $\mathcal{K}_{2N}(S)$ is contained in a simplex of $\mathcal{K}_N(S)$. In particular, the simplices of $\mathcal{K}_{2N}(S)$ that are contained in a given simplex of $\mathcal{K}_N(S)$ dissect it.
\end{lemma}

The precise form of a cell in the dissection is $\vct{v}_0+\frac{1}{N}\sum_{i=1}^k m_i \vct{s}_{i}+\frac{1}{N}S_\sigma$, for coefficients $m_i\in \{0,\dots,N-1\}$ such that this cell is contained in $S$.

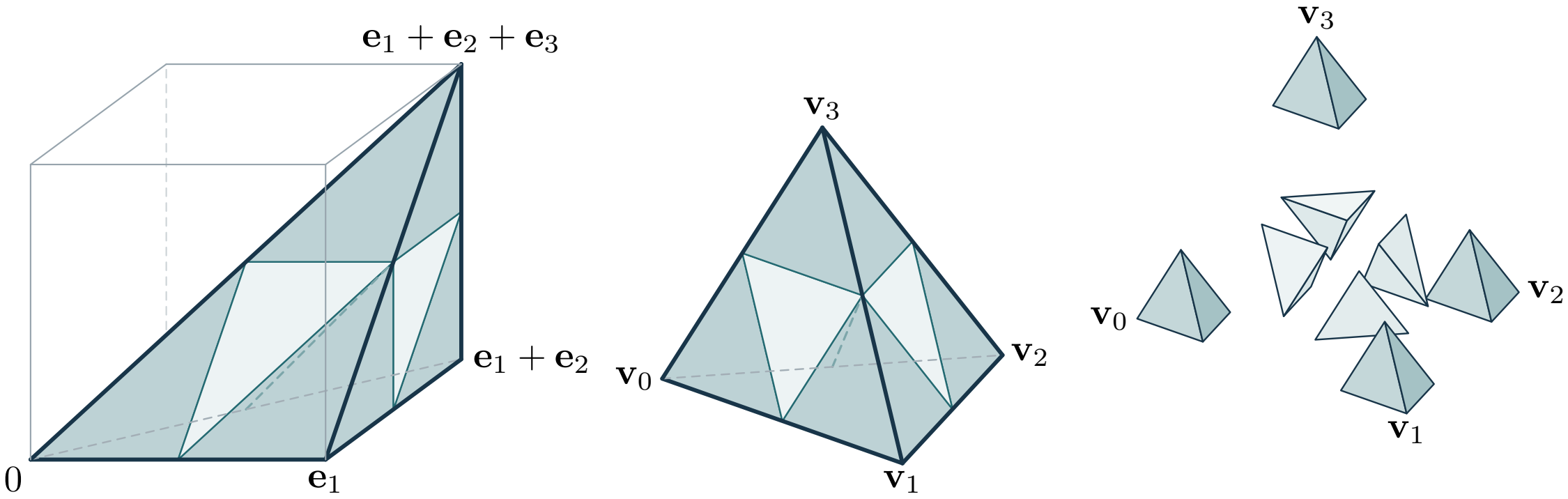
\begin{figure}[htbp]
  \centering
\begin{tikzpicture}[font=\small,line cap=round,line join=round,
  cellA/.style={fill=teal!30},
  cellB/.style={fill=teal!8},
  fine/.style={draw=teal,line width=.45pt},
  coarse/.style={draw=ink,line width=1.1pt},
  hid/.style={draw=ink!40,line width=.45pt,dash pattern=on 2.2pt off 1.8pt},
  diag/.style={draw=teal!60,line width=.6pt,dash pattern=on 2.2pt off 1.8pt},
  cube/.style={draw=ink!45,line width=.4pt},
  cubehid/.style={draw=ink!22,line width=.4pt,dash pattern=on 2.2pt off 1.8pt},
  heading/.style={font=\small\sffamily\bfseries,text=ink}]
\draw[cubehid] (0.000,0.000)--(1.288,0.952);
\draw[cubehid] (1.288,0.952)--(4.088,0.952);
\draw[cubehid] (1.288,0.952)--(1.288,3.752);
\fill[cellA] (0.000,0.000)--(1.400,0.000)--(2.044,1.876)--cycle;
\draw[fine] (0.000,0.000)--(1.400,0.000)--(2.044,1.876)--cycle;
\fill[cellA] (1.400,0.000)--(2.800,0.000)--(3.444,1.876)--cycle;
\draw[fine] (1.400,0.000)--(2.800,0.000)--(3.444,1.876)--cycle;
\fill[cellA] (2.800,0.000)--(3.444,0.476)--(3.444,1.876)--cycle;
\draw[fine] (2.800,0.000)--(3.444,0.476)--(3.444,1.876)--cycle;
\fill[cellB] (1.400,0.000)--(2.044,1.876)--(3.444,1.876)--cycle;
\draw[fine] (1.400,0.000)--(2.044,1.876)--(3.444,1.876)--cycle;
\fill[cellA] (3.444,0.476)--(4.088,0.952)--(4.088,2.352)--cycle;
\draw[fine] (3.444,0.476)--(4.088,0.952)--(4.088,2.352)--cycle;
\fill[cellB] (3.444,0.476)--(3.444,1.876)--(4.088,2.352)--cycle;
\draw[fine] (3.444,0.476)--(3.444,1.876)--(4.088,2.352)--cycle;
\fill[cellA] (2.044,1.876)--(3.444,1.876)--(4.088,3.752)--cycle;
\draw[fine] (2.044,1.876)--(3.444,1.876)--(4.088,3.752)--cycle;
\fill[cellA] (3.444,1.876)--(4.088,2.352)--(4.088,3.752)--cycle;
\draw[fine] (3.444,1.876)--(4.088,2.352)--(4.088,3.752)--cycle;
\draw[diag] (2.044,0.476)--(3.444,1.876);
\draw[coarse] (0.000,0.000)--(2.800,0.000);
\draw[hid] (0.000,0.000)--(4.088,0.952);
\draw[coarse] (0.000,0.000)--(4.088,3.752);
\draw[coarse] (2.800,0.000)--(4.088,0.952);
\draw[coarse] (2.800,0.000)--(4.088,3.752);
\draw[coarse] (4.088,0.952)--(4.088,3.752);
\draw[cube] (0.000,0.000)--(0.000,2.800);
\draw[cube] (0.000,2.800)--(2.800,2.800);
\draw[cube] (0.000,2.800)--(1.288,3.752);
\draw[cube] (1.288,3.752)--(4.088,3.752);
\draw[cube] (2.800,0.000)--(2.800,2.800);
\draw[cube] (2.800,2.800)--(4.088,3.752);
\node[below left,inner sep=2pt] at (0.000,0.000) {$0$};
\node[below,inner sep=3pt] at (2.800,0.000) {$\vct{e}_1$};
\node[right,inner sep=3pt] at (4.088,0.952) {$\vct{e}_1+\vct{e}_2$};
\node[above,inner sep=3pt] at (4.088,3.752) {$\vct{e}_1+\vct{e}_2+\vct{e}_3$};
\fill[cellA] (5.995,0.768)--(7.135,0.366)--(6.755,1.959)--cycle;
\draw[fine] (5.995,0.768)--(7.135,0.366)--(6.755,1.959)--cycle;
\fill[cellA] (7.135,0.366)--(8.275,-0.035)--(7.895,1.558)--cycle;
\draw[fine] (7.135,0.366)--(8.275,-0.035)--(7.895,1.558)--cycle;
\fill[cellA] (8.275,-0.035)--(8.750,0.478)--(7.895,1.558)--cycle;
\draw[fine] (8.275,-0.035)--(8.750,0.478)--(7.895,1.558)--cycle;
\fill[cellB] (7.135,0.366)--(6.755,1.959)--(7.895,1.558)--cycle;
\draw[fine] (7.135,0.366)--(6.755,1.959)--(7.895,1.558)--cycle;
\fill[cellA] (8.750,0.478)--(9.225,0.991)--(8.370,2.070)--cycle;
\draw[fine] (8.750,0.478)--(9.225,0.991)--(8.370,2.070)--cycle;
\fill[cellB] (8.750,0.478)--(7.895,1.558)--(8.370,2.070)--cycle;
\draw[fine] (8.750,0.478)--(7.895,1.558)--(8.370,2.070)--cycle;
\fill[cellA] (6.755,1.959)--(7.895,1.558)--(7.515,3.150)--cycle;
\draw[fine] (6.755,1.959)--(7.895,1.558)--(7.515,3.150)--cycle;
\fill[cellA] (7.895,1.558)--(8.370,2.070)--(7.515,3.150)--cycle;
\draw[fine] (7.895,1.558)--(8.370,2.070)--(7.515,3.150)--cycle;
\draw[diag] (7.610,0.879)--(7.895,1.558);
\draw[coarse] (5.995,0.768)--(8.275,-0.035);
\draw[hid] (5.995,0.768)--(9.225,0.991);
\draw[coarse] (5.995,0.768)--(7.515,3.150);
\draw[coarse] (8.275,-0.035)--(9.225,0.991);
\draw[coarse] (8.275,-0.035)--(7.515,3.150);
\draw[coarse] (9.225,0.991)--(7.515,3.150);
\node[left,inner sep=2pt] at (5.995,0.768) {$\vct{v}_0$};
\node[below,inner sep=2pt] at (8.275,-0.035) {$\vct{v}_1$};
\node[right,inner sep=2pt] at (9.225,0.991) {$\vct{v}_2$};
\node[above,inner sep=2pt] at (7.515,3.150) {$\vct{v}_3$};
\filldraw[fill=teal!27!white,draw=ink,line width=.45pt] (13.242,1.527)--(13.866,1.307)--(13.658,2.179)--cycle;
\filldraw[fill=teal!41!white,draw=ink,line width=.45pt] (13.866,1.307)--(14.126,1.588)--(13.658,2.179)--cycle;
\filldraw[fill=teal!27!white,draw=ink,line width=.45pt] (10.502,1.337)--(11.126,1.118)--(10.918,1.990)--cycle;
\filldraw[fill=teal!41!white,draw=ink,line width=.45pt] (11.126,1.118)--(11.386,1.398)--(10.918,1.990)--cycle;
\filldraw[fill=teal!15!white,draw=ink,line width=.45pt] (12.639,1.674)--(13.263,1.455)--(12.795,2.046)--cycle;
\filldraw[fill=teal!14!white,draw=ink,line width=.45pt] (13.263,1.455)--(12.795,2.046)--(13.055,2.326)--cycle;
\filldraw[fill=teal!13!white,draw=ink,line width=.45pt] (12.193,1.137)--(13.077,1.198)--(12.609,1.789)--cycle;
\filldraw[fill=teal!15!white,draw=ink,line width=.45pt] (12.339,1.897)--(11.871,2.488)--(12.495,2.269)--cycle;
\filldraw[fill=teal!17!white,draw=ink,line width=.45pt] (12.339,1.897)--(12.495,2.269)--(12.755,2.549)--cycle;
\filldraw[fill=teal!7!white,draw=ink,line width=.45pt] (11.871,2.488)--(12.495,2.269)--(12.755,2.549)--cycle;
\filldraw[fill=teal!17!white,draw=ink,line width=.45pt] (11.893,1.360)--(12.153,1.641)--(12.309,2.012)--cycle;
\filldraw[fill=teal!8!white,draw=ink,line width=.45pt] (11.893,1.360)--(11.685,2.232)--(12.309,2.012)--cycle;
\filldraw[fill=teal!27!white,draw=ink,line width=.45pt] (12.436,0.656)--(13.060,0.437)--(12.852,1.308)--cycle;
\filldraw[fill=teal!41!white,draw=ink,line width=.45pt] (13.060,0.437)--(13.320,0.717)--(12.852,1.308)--cycle;
\filldraw[fill=teal!27!white,draw=ink,line width=.45pt] (11.791,3.359)--(12.415,3.139)--(12.207,4.011)--cycle;
\filldraw[fill=teal!41!white,draw=ink,line width=.45pt] (12.415,3.139)--(12.675,3.420)--(12.207,4.011)--cycle;
\node[left,inner sep=2pt] at (10.502,1.337) {$\vct{v}_0$};
\node[below,inner sep=2pt] at (13.060,0.437) {$\vct{v}_1$};
\node[right,inner sep=2pt] at (14.126,1.588) {$\vct{v}_2$};
\node[above,inner sep=2pt] at (12.207,4.011) {$\vct{v}_3$};
\end{tikzpicture}
 \caption{Lemma~\ref{lem:simplex-dissectable} for a tetrahedron.}
\label{fig:kuhn-mesh}
\end{figure}

In addition to the simplicial dissection, we will need the staircase triangulation of a product of simplices. 
A reference for this is~\cite[\S6.2.3]{deloera2010triangulations}.
Let $P=[\vct{v}_0,\ldots,\vct{v}_k]\subseteq \R^k$ be a labelled $k$-simplex and $Q=[\vct{w}_0,\ldots,\vct{w}_m]\subseteq\R^m$ be a labelled $m$-simplex, and let $P\times Q\subseteq \R^{k}\times \R^m\cong \R^{k+m}$ be the product polytope. 
The vertices of $P\times Q$ are then $\vct{p}_{ij} = (\vct{v}_i,\vct{w}_j)$. 
  A \emph{lattice path} is a sequence of $k+m+1$ index pairs $\gamma_\ell=(i_\ell,j_\ell)\in \{0,\ldots,k\}\times \{0,\ldots,m\}$
  such that 
  \begin{equation*}
    \gamma_0 = (0,0), \quad \gamma_{\ell+1}-\gamma_\ell\in \{(0,1), (1,0)\}, \ \ell\in \{0,\dots,k+m-1\}, \quad \gamma_{k+m} = (k,m).
  \end{equation*}
Note that there are $\binom{k+m}{k}$ lattice paths.
A lattice path corresponds to a sequence of points $\vct{p}_{\gamma_\ell}$ in $P\times Q$.

\begin{lemma}\label{lem:staircase-triangulation}
  Let $P=[\vct{v}_0,\ldots,\vct{v}_k]$ and $Q=[\vct{w}_0,\ldots,\vct{w}_m]$ be labelled simplices and denote by $\vct{p}_{ij}=(\vct{v}_i,\vct{w}_j)$ the vertices of the product polytope $P\times Q$. Then the simplices
  \begin{equation*}
    S_{\gamma}=\conv\{\vct{p}_{\gamma_\ell}\colon \ell\in \{0,\ldots,k+m\}\}, \quad \gamma \text{ a lattice path}
  \end{equation*}
  dissect $P\times Q$ into simplices.
\end{lemma}

\subsection{Orthoschemes}
Recall that an orthoscheme is a labelled simplex $O=[\vct{v}_0,\dots,\vct{v}_n]$ for which the steps $\vct{s}_i:=\vct{v}_i-\vct{v}_{i-1}$ in the path representation~\eqref{eq:path} are mutually orthogonal. 
There exist orthonormal vectors $\vct{e}_1,\dots,\vct{e}_n$ such that $\vct{s}_i=a_i\vct{e}_i$ for some $a_i>0$ and $i\in [n]$, and every point in $O$ has the unique
representation
\begin{equation*}
  \vct{x}=\vct{v}_0+\sum_{i=1}^n a_i t_i\vct{e}_i.
\end{equation*}
The $t_i$ are called the \emph{path coordinates} of $\vct{x}$, and we use the convention that $t_0=1$ and $t_{n+1}=0$. 
The $t_i$ are functions of $\vct{x}$ and in these coordinates, the orthoscheme $O$ has the representation
\begin{equation}\label{eq:staircase}
  O=\{\vct{x}\colon 1\geq t_1\geq \cdots \geq t_n\geq 0\}.
\end{equation}

It is easy to see that the affine function $\lambda_i:=t_{i}-t_{i+1}$ takes the value $1$ at $\vct{v}_i$ and $0$ at the other vertices. The $\lambda_i$ are called the \emph{barycentric coordinates} of $\vct{x}$. The following properties of 
orthoschemes are well known, see~\cite[\S 25]{schlafli1901kontinuitaet} for the spherical case or~\cite{debrunner1990dissection,brandts2009nonobtusesimplicial}.

\begin{lemma}\label{lem:ortho}
Let $O=[\vct{v}_0,\dots,\vct{v}_n]$ be an orthoscheme with steps of length $a_1,\dots,a_n$. Then
\begin{enumerate}[label=\textup{(\alph*)}]
\item\label{ortho:faces} Every face of $O$ is an orthoscheme with the induced order of vertices.
\item\label{ortho:feet} The orthogonal projection of any point in $O$ onto the affine span of a face $F$ lies in $F$. For an interior 
point of $O$, the projection lies in the relative interior of $F$.
\item\label{ortho:normals}  The gradients $\vct{g}_i=\nabla \lambda_i$ of the barycentric coordinates satisfy 
\begin{equation*}
  \inner{\vct{g}_{i-1},\vct{g}_i}=-\frac{1}{a_i^{2}}, \ i\in [n], \quad \inner{\vct{g}_i,\vct{g}_j}=0 \ \text{ for } |i-j|>1.
\end{equation*}
In particular, $\inner{\vct{g}_i,\vct{g}_j}\leq 0$ for $i\neq j$.
\end{enumerate}
\end{lemma}

The vector $\vct{g}_i$ is normal to the facet opposite $\vct{v}_i$, and~\ref{ortho:normals} states that the facets of an orthoscheme 
can be ordered so that all but consecutive ones are perpendicular. 

All orthoschemes in this paper are produced in the same way, by dropping
perpendiculars from one point onto a nested sequence of faces. One important
consequence of this construction is that dissections persist
under small perturbations. For a point $\vct{x}$ and a face $F$ of a simplex we write $\vct{x}_F:=\Proj_{\aff F}(\vct{x})$ 
and call this the \emph{foot} of $\vct{x}$ on $\aff F$. If $G\subseteq F$, then $\vct{x}_{G}$ is also the foot of $\vct{x}_F$
on $\aff G$, so $\vct{x}_F-\vct{x}_{G}$ is perpendicular to $L(G)$.

\begin{lemma}\label{lem:coning}
Let $S$ be a simplex and $\vct{x}\in\aff S$. Let $\cF$ be a non-empty set of non-empty faces of $S$ such that $G\in \cF$ and $ G\subseteq F$ implies $F\in \cF$. Suppose that $\vct{x}_F\in F$ for every $F\in\cF$. Then $S$ is dissected by the simplices
\begin{equation*}
   F_{k+1}*[\ \vct{x}_{F_k},\ \vct{x}_{F_{k-1}},\ \ldots,\ \vct{x}_{F_0}\,],
\end{equation*} 
where 
\begin{equation*}
 S=F_0\supsetneq F_1\supsetneq \cdots \supsetneq F_{k}\supsetneq F_{k+1}
\end{equation*}
is a flag of faces with 
$F_i\in \cF$, $F_{k+1}\not\in \cF$, $\dim F_i=\dim F_{i+1}+1$ and $\vct{x}_{F_i}\in F_i\backslash F_{i+1}$ for $i\in \{0,\dots,k\}$. The differences $\vct{x}_{F_i}-\vct{x}_{F_{i+1}}$, $i\in\{0,\dots,k-1\}$, are non-zero, mutually perpendicular and perpendicular
to $L(F_k)$.
\end{lemma}

If $F_k$ is a vertex, then $F_{k+1}=\varnothing$, and we use the conventions $\dim\varnothing=-1$ and $\varnothing*A=A$. 

\begin{proof}
Let $F\in\cF$. Since $\vct{x}_F\in F$, the cones $\conv(G\cup\{\vct{x}_F\})$ over the
facets $G$ of $F$ with $\vct{x}_F\notin G$ dissect $F$. If such a facet $G$
is not in $\cF$, we keep its cone. If $G\in\cF$, we dissect $G$ in the
same way, starting from $\vct{x}_{G}$, and take the cones from $\vct{x}_F$ over the
resulting pieces. Starting with $F=S$ and repeating until no face of $\cF$
remains gives the stated simplices. The step $\vct{x}_{F_{i-1}}-\vct{x}_{F_i}$ is
perpendicular to $L(F_i)$, which contains $L(F_k)$ and all the later
steps. It is non-zero because $\vct{x}_{F_{i-1}}\notin F_i$.
\end{proof}

When $\cF$ consists of all non-empty faces, the process only stops at
vertices, and every piece is an orthoscheme. For simplicial cones, this was shown 
by Schl\"afli~\cite[\S25, pp.~76--78]{schlafli1901kontinuitaet}, for regular simplices this
is done by Coxeter~\cite[\S 7.6]{coxeter1973regularpolytopes} and for nonobtuse simplices this
is~\cite[Theorem 3.2]{brandts2007pathsimplex}.

\begin{corollary}\label{cor:flag}
Let $S$ be an $n$-simplex and $\vct{x}\in S$ such that $\vct{x}_F\in F$ for
every non-empty face $F$ of $S$. Then $S$ is dissected by the orthoschemes
$[\vct{x}_{F_n},\vct{x}_{F_{n-1}},\ldots,\vct{x}_{F_0}]$, where $S=F_0\supsetneq\cdots\supsetneq F_n$
runs over the flags of faces with $\dim F_i=n-i$ for which these $n+1$ feet
are distinct.
\end{corollary}

We call such a point $\vct{x}$ a \emph{centre} of $S$, and a \emph{strict
centre} if $\vct{x}_F$ lies in the relative interior of $F$ for every $F$. For a
strict centre all $(n+1)!$ flags contribute. By
Lemma~\ref{lem:ortho}\ref{ortho:feet}, every interior point (and in particular, the barycentre) of an
orthoscheme is a strict centre of it and hence Corollary~\ref{cor:flag} gives a dissection of an orthoscheme into
further orthoschemes.

\subsection{Sequences and convergence}
The Hausdorff metric on the space $\cK^d$ of convex bodies (non-empty, compact convex sets) in $\R^d$ is defined as
\begin{equation*}
  d_H(P,Q)=\max\left\{\max_{\vct{x}\in P}\min_{\vct{y}\in Q}\norm{\vct{x}-\vct{y}},\max_{\vct{y}\in Q}\min_{\vct{x}\in P}\norm{\vct{x}-\vct{y}}\right\}.
\end{equation*}
By the Blaschke selection theorem~\cite[Theorem 1.8.7]{schneider2014convexbodies}, every bounded sequence of convex bodies in $\cK^d$ has a convergent subsequence in the Hausdorff metric. Note that a convergent sequence of polytopes need not necessarily converge to a polytope. 

For our purposes, it is useful to consider sequences and convergence of labelled simplices and polytopes in terms of their vertices, steps or other labelled elements, rather than the Hausdorff metric on the space of
convex bodies. Labelled simplices $S_j=[\vct{v}_0^j,\ldots,\vct{v}_n^j]$ are said to \emph{converge} to
$S=[\vct{v}_0,\ldots,\vct{v}_n]$ if $\vct{v}_i^j\to \vct{v}_i$ for each $i$. 
The limit is \emph{non-degenerate} if $S$ is again an $n$-simplex. 
Polytopes $P_j$
\emph{converge with fixed combinatorics} to $P$ 
if there are isomorphisms from the face lattice of $P$ to those of the $P_j$ under which every vertex of $P_j$ 
converges to the corresponding vertex of $P$. 
Convergence with fixed combinatorics implies convergence in the Hausdorff metric, since $d_H(\conv\{\vct{x}_i\},\conv\{\vct{y}_i\})\leq \max_{i}\norm{\vct{x}_i-\vct{y}_i}$.
Since dissectability is invariant under similarities, we can move and
rescale the terms of a sequence freely. When talking about convergence of polytopes and not otherwise stated, we mean convergence with respect to fixed combinatorics.

We use the following elementary fact several times.
Let $\vct{u}_1^j,\ldots,\vct{u}_k^j$ converge to linearly independent vectors
$\vct{u}_1,\ldots,\vct{u}_k$, and let $\vct{x}^j\to \vct{x}$. Then the orthogonal projection of
$\vct{x}^j$ onto $L_j:=\lin\{\vct{u}^j_1,\ldots,\vct{u}^j_k\}$ is $\Proj_{L_j}(\vct{x}^j)=\sum_{t} c_{t}^j\vct{u}_t^j$ with
$c_t^j\to c_t$, where $\sum_tc_t\vct{u}_t$ is the projection of $\vct{x}$ onto
$\lin\{\vct{u}_1,\ldots,\vct{u}_k\}$. In particular, if labelled simplices $S_j$
converge to a non-degenerate simplex $S$ and $\vct{x}^j\to \vct{x}$, then the
barycentric coordinates of the foot of $\vct{x}^j$ on $\aff S_j$ converge to those
of $\Proj_{\aff S}(\vct{x})$ in $\aff S$. 

Many of our arguments are about sequences of simplices or polytopes that degenerate in a 
controlled way. We call a sequence $(P_j)$ \emph{eventually dissectable} if $P_j$ is dissectable into finitely many orthoschemes for sufficiently large $j$. It is clear that a sequence is eventually dissectable if each subsequence contains a further subsequence that is eventually dissectable. Whenever we prove that a sequence is eventually dissectable we use this principle without comment. A proof attaches further quantities to the terms of the sequence, such as a ratio of two lengths, a direction, or the choice of a nearest vertex. We pass to subsequences so that each of them converges if it is bounded, and is constant if it is a choice from a finite list.

\section{The induction step}\label{sec:induction}
Let $\Hyp(d)$ denote the statement that every non-degenerate Euclidean $d$-simplex can be dissected into finitely many orthoschemes. Clearly, $\Hyp(1)$ and $\Hyp(2)$ are true. From now on, we assume $d\geq 3$ and make the following standing assumption:
\begin{equation}\label{eq:standard}\tag{A}
\Hyp(k) \text{ holds for all } k\in \{1,\dots,d-1\}. 
\end{equation}
In particular, if assumption~\eqref{eq:standard} holds, then every convex polytope of dimension less than $d$ is dissectable.

The main technical result, which leads directly to an inductive proof of the main theorem, is that under the assumption~\eqref{eq:standard}, simplices with a sufficiently short edge are dissectable. In what follows, we call a sequence of linearly independent vectors $(\vct{e},\vct{v}_1,\dots,\vct{v}_{d-1})$ a \emph{datum} and associate with it a family of simplices $[\vct{0},r\vct{e},\vct{v}_1,\dots,\vct{v}_{d-1}]$, $r>0$. We call a datum \emph{eventually dissectable} if there exists $\delta>0$ such that for all $0<r<\delta$, the simplex is dissectable (this is equivalent to asking for the sequence $[\vct{0},r_j\vct{e},\vct{v}_1,\dots,\vct{v}_{d-1}]$ to be eventually dissectable as $r_j\to 0$).

\begin{theorem}\label{thm:short-edges}
Under the assumption~\eqref{eq:standard}, every datum $(\vct{e},\vct{v}_1,\dots,\vct{v}_{d-1})$ is eventually dissectable.
\end{theorem}

\begin{proof}[Proof of Theorem~\ref{thm:main}]
The statement is trivially true for $d=1$ and follows from elementary plane geometry for $d=2$. Let therefore $d\geq 3$ and assume~\eqref{eq:standard}. Without loss of generality, assume that the simplex is given by $[\vct{0},\vct{e},\vct{v}_1,\dots,\vct{v}_{d-1}]$, with $\vct{e}$ a unit vector.  Set $F:=[\vct{v}_1,\dots,\vct{v}_{d-1}]$. For every $t\in [0,1]$, 
the vector sequences $\vct{e},\vct{v}_1-t\vct{e},\dots,\vct{v}_{d-1}-t\vct{e}$ are linearly independent. 
By Theorem~\ref{thm:short-edges}, the simplices 
\begin{equation*}
[\vct{0},\pm r\vct{e},\vct{v}_1-t\vct{e},\dots,\vct{v}_{d-1}-t\vct{e}]
\end{equation*}
are dissectable for sufficiently small $r>0$. In particular, after translating these simplices by $t\vct{e}$, it follows that there exists $\delta_t>0$ such that
\begin{equation}\label{eq:dissectable}
  [t\vct{e},t'\vct{e}]*F \ \text{ is dissectable whenever } 0< |t-t'|\leq \delta_t.
\end{equation}
For an interval $I=[t,t']$ we write $I*F:=[t\vct{e},t'\vct{e}]*F$. If $[0,1]*F$ is not dissectable, then at least one of $[0,1/2]*F$ and $[1/2,1]*F$ is not dissectable either. Continuing in this way, we get a nested sequence of intervals $I_0\supsetneq I_1\supsetneq \cdots$ with $I_n$ having length $2^{-n}$ such that $I_n*F$ is not dissectable. These intervals have a common point $t\in \bigcap_{n=0}^\infty I_n$. Moreover, for large enough $n$ we have $I_n\subseteq [t-\delta_t,t+\delta_t]$. Cutting $I_n$ at $t$ gives at most two intervals of positive length with endpoint $t$, and their joins with $F$ are dissectable by~\eqref{eq:dissectable}. This contradicts the assumption that $[0,1]*F$ is not dissectable.
\end{proof}

The proof of Theorem~\ref{thm:short-edges} follows from two propositions, whose proofs are provided in later sections.

\begin{proposition}\label{prop:rays}
  Let $a_1>0,\dots,a_{d-1}>0$. Then the datum $(\vct{e},\vct{v}_1,\dots,\vct{v}_{d-1})$ is eventually dissectable if and only if the datum
  $(\vct{e},a_1\vct{v}_1,\dots,a_{d-1}\vct{v}_{d-1})$ is eventually dissectable.
\end{proposition}

\begin{proposition}\label{prop:needle}
  Let $\vct{p}$ be a unit vector, $E\subsetneq \vct{p}^\perp$ a linear subspace of
  dimension $d-2$, and $\vct{e}$ a unit vector outside $\R\vct{p}\oplus E$. Let
  $Q_j$ be labelled $(d-2)$-simplices in $E$converging to a
  non-degenerate simplex $Q$, and let $(r_j)$, $(h_j)$ be positive sequences that converge to zero. Then the
  simplices
  \begin{equation*}
      [\vct{0},r_j\vct{e}]*(\vct{p}+h_jQ_j)
  \end{equation*}
  are eventually dissectable.
  \end{proposition}

\begin{proof}[Proof of Theorem~\ref{thm:short-edges}]
Let $(\vct{e},\vct{v}_1,\dots,\vct{v}_{d-1})$ be a datum and assume that it is not eventually dissectable. Replacing $\vct{e}$ by $\vct{e}/\norm{\vct{e}}$ only rescales $r$, so that we may assume that $\vct{e}$ is a unit vector. Let $F=[\vct{v}_1,\dots,\vct{v}_{d-1}]$. By assumption, every finite simplicial subdivision of $F$ contains a simplex $F'=[\vct{w}_1,\dots,\vct{w}_{d-1}]\subseteq F$ such that $(\vct{e},\vct{w}_1,\dots,\vct{w}_{d-1})$ is not eventually dissectable (otherwise, we can choose $\delta>0$ such that
$[\vct{0},r\vct{e},\vct{w}_1,\dots,\vct{w}_{d-1}]$ is dissectable for all $0<r<\delta$ and every simplex $F'$ in the subdivision, hence also $[\vct{0},r\vct{e}]*F$). Using Freudenthal subdivision in Lemma~\ref{lem:simplex-dissectable} repeatedly, we get a sequence of nested simplices 
$F^{(1)}\supsetneq F^{(2)}\supsetneq \cdots$ with $F^{(j)}\in \mathcal{K}_{2^j}(F)$ and $h_j=2^{-j}$, so that $\bigcap_{j\geq 1} F^{(j)}=\{\vct{p}\}$, $\vct{p}\in F$. After scaling we can assume without loss of generality that $\|\vct{p}\|=1$. 

Let $\vct{s}_i=\vct{v}_{i+1}-\vct{v}_{i}$ be the steps of $F$, $i\in [d-2]$. For a permutation $\sigma\in S_{d-2}$ write $\vct{u}_{\ell}(\sigma)=\vct{s}_{\sigma(1)}+\dots+\vct{s}_{\sigma(\ell-1)}$ for $\ell\in[d-1]$ and $F_{\sigma}=[\vct{u}_1(\sigma),\dots,\vct{u}_{d-1}(\sigma)]$ for the simplex with these vertices. By Lemma~\ref{lem:simplex-dissectable}, the simplex $F^{(j)}$ has the form $\vct{z}_j+h_j F_{\sigma}$ for some permutation $\sigma$. Writing out its vertices in terms of $\vct{p}$, 
\begin{equation*}
  \vct{z}_j+h_j\vct{u}_k(\sigma) = \vct{p} + h_j \left( \frac{\vct{z}_j-\vct{p}}{h_j}+ \vct{u}_k(\sigma)\right)=:\vct{p}+h_j\vct{x}_k^j.
\end{equation*}
Passing to a subsequence, since there are only finitely many permutations, we can assume that $\sigma$ is constant for increasing $j$,
and hence $\vct{u}_k:=\vct{u}_k(\sigma)$ is constant as $j\to \infty$.  
Since $\vct{p}\in F^{(j)}$ and $\vct{z}_j$ is a corner, the sequence $(\vct{z}_j-\vct{p})/h_j$ is bounded, and passing to a further subsequence so that it converges, we have $\vct{x}^j_i\to \vct{x}_i$ for $i\in [d-1]$ and 
\begin{equation*}
   \frac{F^{(j)}-\vct{p}}{h_j} = [\vct{x}_1^j,\dots,\vct{x}_{d-1}^j]\to [\vct{x}_1,\dots,\vct{x}_{d-1}],  \quad j\to \infty. 
\end{equation*}
Consider now the affine hyperplane $H:=\{\vct{x}\colon \inner{\vct{x},\vct{p}}=1\}$. Let $L=\lin F$ and $E=L\cap \vct{p}^{\perp}$, so that
$L=\R\vct{p}\oplus E$. Let $\varphi(\vct{x})=\vct{x}/\inner{\vct{x},\vct{p}}$ be the map that sends points $\vct{x}\in L\setminus E$ to the 
intersection of their linear spans with $\vct{p}+E=H\cap L$. Setting $a_i^j:= (1+h_j\inner{\vct{x}_i^j,\vct{p}})^{-1}$, which is positive for sufficiently large $j$, the vertices of $F^{(j)}$ are mapped to 
\begin{equation*}
  \varphi(\vct{p}+h_j\vct{x}^j_i) = a_i^j (\vct{p}+h_j\vct{x}^j_i) = \vct{p}+h_j\vct{q}_i^j, \quad \vct{q}_i^j=a_i^j\Proj_E(\vct{x}_i^j)\in E,
\end{equation*}
see Figure~\ref{fig:rays} for an illustration.

\begin{figure}[htbp]
  \centering
  \begin{tikzpicture}[font=\small,line cap=round,line join=round,
  x=1.15cm,y=1.15cm,
  ray/.style={draw=muted,line width=.45pt,dash pattern=on 2.2pt off 1.8pt},
  faint/.style={draw=ink!30,line width=.45pt},
  old/.style={draw=ink,line width=1.3pt},
  new/.style={draw=teal,line width=1.6pt},
  move/.style={draw=teal,line width=.9pt,-{Stealth[length=5pt,width=4pt]},
    shorten >=2.5pt,shorten <=2.5pt},
  pt/.style={circle,fill=ink,inner sep=1.3pt},
  npt/.style={circle,fill=teal,inner sep=1.5pt}]
\coordinate (O)  at (0,0);
\coordinate (P)  at (0,3);
\coordinate (V1) at (-1.6,2.2);
\coordinate (V2) at (2,4);
\coordinate (W1) at (-2.1818,3);
\coordinate (W2) at (1.5,3);
\draw[faint] (-3.5,3)--(3.5,3) node[right,text=ink] {$\mathbf{p}+E$};
\draw[faint] (-2.9,1.55)--(2.9,4.45);
\draw[ray] (O)--(W1);
\draw[ray] (O)--($(O)!1.12!(V2)$);
\draw[draw=ink,line width=.8pt,-{Stealth[length=5pt,width=4pt]},shorten >=1.5pt]
  (O)--(P) node[pos=.45,right] {$\mathbf{p}$};
\draw[draw=ink,line width=.4pt] (0,2.8)--(0.2,2.8)--(0.2,3);
\draw[old] (V1)--(V2);
\draw[new] (W1)--(W2);
\draw[move] (V1)--(W1);
\draw[move] (V2)--(W2);
\node[pt] at (O) {};
\node[pt] at (P) {};
\node[pt] at (V1) {};
\node[pt] at (V2) {};
\node[npt] at (W1) {};
\node[npt] at (W2) {};
\node[below] at (O) {$\mathbf{0}$};
\node[left=2pt]  at (V1) {$\mathbf{p}+h_j\mathbf{x}_1^j$};
\node[right=2pt] at (V2) {$\mathbf{p}+h_j\mathbf{x}_2^j$};
\node[above=2pt,text=teal,anchor=south east,xshift=4pt] at (W1) {$\mathbf{p}+h_j\mathbf{q}_1^j$};
\node[below right=1pt,text=teal]  at (W2) {$\mathbf{p}+h_j\mathbf{q}_2^j$};
\node[above left=0pt,text=ink] at (1.15,3.6) {$F^{(j)}$};
\node[above,text=teal] at (-0.75,3) {$\mathbf{p}+h_jQ_j$};
\end{tikzpicture}
   \caption{Moving the far vertices into $\vct{p}+E=H\cap L$.}
  \label{fig:rays}
  \end{figure}
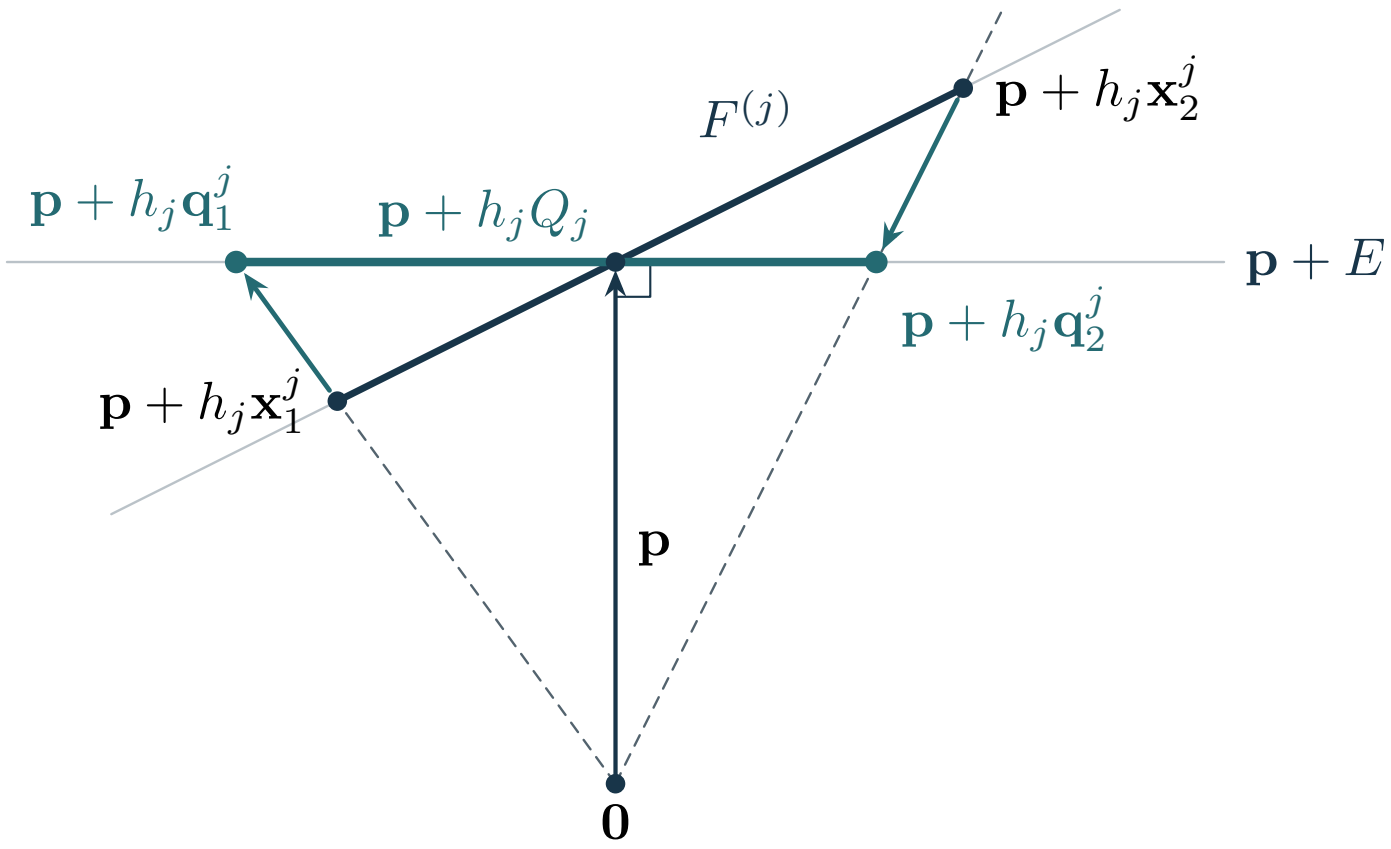
  
Since $\vct{x}_i^j\to \vct{x}_i$ and $h_j\to 0$, the denominators converge to $1$ and 
\begin{equation*}
  Q_j:=[\vct{q}_1^j,\dots,\vct{q}_{d-1}^j]\to Q:=[\vct{q}_1,\dots,\vct{q}_{d-1}]=\Proj_E([\vct{x}_1,\dots,\vct{x}_{d-1}]).
\end{equation*}
Since $\ker \Proj_E=\R\vct{p}$, restricted to $L$, meets the direction space $L(F)$ only at the origin (otherwise $\aff F$ would have to contain $\vct{0}=\vct{p}-\vct{p}$), $Q$ is non-degenerate. 

For sufficiently large $j$, applying Proposition~\ref{prop:rays} to the data $(\vct{e},\vct{p}+h_j\vct{q}_1^j,\dots,\vct{p}+h_j\vct{q}_{d-1}^j)$ and 
$(\vct{e},\vct{p}+h_j\vct{x}_1^j,\dots,\vct{p}+h_j\vct{x}_{d-1}^j)$, which are related by the factors $a_i^j$, we conclude 
that the datum with face $\vct{p}+h_jQ_j$ is not eventually dissectable. This implies that for every such $j$ there exists $r_j\in (0,1/j)$
such that $[\vct{0},r_j\vct{e}]*(\vct{p}+h_jQ_j)$ is not dissectable. On the other hand, these simplices satisfy the conditions
of Proposition~\ref{prop:needle}, which implies that they are eventually dissectable. This is a contradiction to the assumption
that the datum with face $F$ is not eventually dissectable, and establishes the claim.
\end{proof}

\section{Orthogonal limits of clustered paths}\label{sec:orthogonal-limits}
In this section we study the dissectability of simplices in the neighbourhood of orthoschemes. 
Since non-degenerate orthoschemes themselves are dissectable into further orthoschemes by coning from any interior point (Lemma~\ref{lem:ortho}\ref{ortho:feet} and Corollary~\ref{cor:flag}), this remains true for sufficiently small perturbations of the vertices. Lemma~\ref{lem:persist} records this observation. The main result of this section concerns the dissectability of labelled simplices that approach \emph{degenerate} orthoschemes in a controlled way. For the rest of this section, fix an integer $n\geq 1$ for the ambient dimension and set $N_n=((n+1)!)^{n+1}$.

\begin{lemma}\label{lem:persist}
Let $(S_j)$ be a sequence of labelled simplices in $\R^n$ that converges to a non-degenerate simplex $S$ and assume that $S$ has a dissection into $q$ orthoschemes. Then for sufficiently large $j$, $S_j$ admits a dissection into $q(n+1)!$ orthoschemes, each of which converges to a non-degenerate orthoscheme in a dissection of $S$.
\end{lemma}
  
\begin{proof}
Consider first the case where $S$ is an orthoscheme. By the non-degeneracy assumption, the barycentre of $S$
is a strict centre (Lemma~\ref{lem:ortho}\ref{ortho:feet}). Let $A_j\colon \R^n\to \R^n$ be the affine map that
maps the labelled vertices of $S$ to those of $S_j$. Then $A_j$ maps the barycentre $\vct{b}$ of $S$ to that of $S_j$. By continuity of the projection onto the face spans, for sufficiently large $j$, $A_j\vct{b}$ is a strict
centre of $S_j$ and Corollary~\ref{cor:flag} dissects $A_jS=S_j$ into $(n+1)!$
orthoschemes. If $S$ is a simplex and $O_k$ is an orthoscheme in a dissection of $S$, then $S_j$ is dissected into simplices $A_jO_k$ that converge to $O_k$. We apply the same argument to each of these.
\end{proof}

The proof of Lemma~\ref{lem:persist} relies on the existence of a strict centre from which the coning construction of Corollary~\ref{cor:flag} produces a dissection. Such a centre may fail to exist if some steps shrink and the sequence of simplices approaches a degenerate orthoscheme, even if all angles between steps tend to right angles (see Example~\ref{ex:no-centre} for an illustration). To circumvent this problem, we group the vertices that coalesce into clusters and perform a partial coning (Lemma~\ref{lem:coning}), 
stopping at the first face in a flag that fails to meet every cluster. Choosing a new starting point and repeating the procedure on the resulting simplex (which is supported by fewer clusters) produces a dissection. In Section~\ref{sec:two-scale}, we introduce the types of sequences for which this construction works. 

In what follows, we consider paths $(\vct{v}_0,\dots,\vct{v}_n)$ (ordered sequences of vertices) with $\vct{v}_0=\vct{0}$, parametrised by their sequence of steps $\vct{s}=(\vct{s}_1,\dots,\vct{s}_n)$, where $\vct{s}_k=\vct{v}_k-\vct{v}_{k-1}$ for $k\in [n]$.
The convex hull 
\begin{equation}\label{eq:pathP}
  P(\vct{s}):=[\vct{0},\vct{v}_1,\dots,\vct{v}_n]=[\vct{0},\vct{s}_1,\vct{s}_1+\vct{s}_2,\dots,\vct{s}_1+\vct{s}_2+\dots+\vct{s}_n]
\end{equation}
is thus a labelled simplex if the steps are linearly independent, a degenerate simplex otherwise, an orthoscheme if the steps are mutually orthogonal, and a degenerate orthoscheme if some of the steps vanish. 

\subsection{Two-scale sequences}\label{sec:two-scale}
Since we are interested in eventual dissectability of a sequence of non-degenerate simplices, we can always assume that $S_j=P(\vct{s}^{(j)})$ as in~\eqref{eq:pathP}. If the sequence converges to a (possibly degenerate) simplex $S=P(\vct{s}^*)$, some of the steps $\vct{s}_k^{(j)}$ may converge to zero and this can happen at different scales. We consider the case where those steps that converge to zero in the normalised sequence do so at the same scale, i.e., $\vct{s}_k^{(j)}=t_j\vct{s}_k^*+o(t_j)$ as $t_j\to 0$. 

\begin{definition}\label{def:two-scale}
A sequence of paths $\vct{s}^{(j)}=(\vct{s}^{(j)}_1,\dots,\vct{s}^{(j)}_n)$ is called \emph{two-scale} if there exists $I\subseteq [n]$, a sequence $(t_j)_{j\in \N}$ with $t_j\in \R_{>0}$ and $t_j\to 0$, and non-zero, mutually orthogonal vectors $\vct{s}_k^*$, such that 
\begin{equation}\label{eq:twoscale}
  \vct{s}_k^{(j)}\to \vct{s}_k^* \quad  (k\in I^c),  \quad \quad \frac{\vct{s}_k^{(j)}}{t_j} \to \vct{s}_k^*, \quad (k\in I).
\end{equation}
The steps indexed by $I$ are called \emph{short}, while those indexed by $I^c$ are called \emph{long}.
\end{definition}

Note that if $I=[n]$ or $I=\varnothing$, then we are in the setting of Lemma~\ref{lem:persist} (if all steps are short, just divide the whole sequence by $t_j$; this converges to an orthoscheme and doesn't affect the eventual dissectability of the original sequence).

\begin{example}\label{ex:no-centre}
  Our running example in this section is a variant of Kummer's simplex (Hadwiger's counterexample~\cite{hadwiger1956dissection} to Shoute's construction).
  To see that the proof of Lemma~\ref{lem:persist} fails in the setting of two-scale sequences, 
  consider a sequence of paths with vertices
  \begin{equation*}
    A=(0,0,0), \ B=(t^3,0,t^2), \ C=(1,0,0), \ D=(1-t^3,t^2,0), \quad \ t\in (0,1/4],
  \end{equation*}
  see Figure~\ref{fig:two-scale-tetrahedron}. The steps are
  \begin{equation*}
    \vct{s}_1(t)=(t^3,0,t^2), \quad \vct{s}_2(t)=(1-t^3,0,-t^2), \quad \vct{s}_3(t)=(-t^3,t^2,0).
  \end{equation*}
  Using $t^2$ as scale, as $t\to 0$, $\vct{s}_1/t^2\to \vct{e}_3$, $\vct{s}_2\to \vct{e}_1$ and $\vct{s}_3/t^2\to \vct{e}_2$ converge to 
  the standard basis. Let $\vct{x}$ be a point in the interior. 
  The coning construction of Corollary~\ref{cor:flag}, as in the proof of Lemma~\ref{lem:persist}, requires 
  that $\vct{x}$ is a strict centre, i.e., that its projections onto the affine space of each face lies in the interior of that face. For the edges $AB$ and $CD$, the requirement that the projection of $\vct{x}=(x,y,z)$ lies in their interior translates to the conditions
  \begin{equation*}
    \frac{z}{t}+x< t(1+t^2), \qquad \frac{y}{t}+(1-x)< t(1+t^2). 
  \end{equation*}
  Since $y$ and $z$ are positive and $t\leq 1/4$, these inequalities force $x<1/2$ and $1-x<1/2$. 
  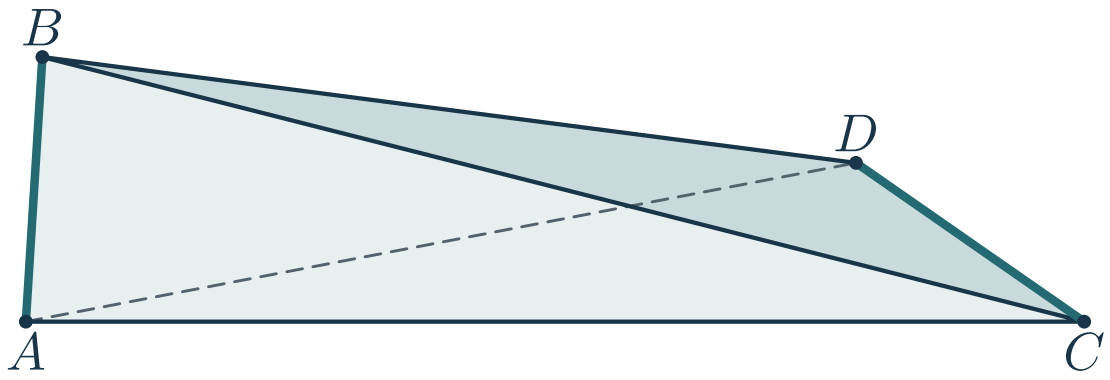
\begin{figure}[htbp]
    \centering
    \begin{tikzpicture}[font=\small,line join=round,line cap=round,
    x={(7cm,0cm)},y={(-4*5.6cm,4*4.2cm)},z={(0cm,4*7cm)},
    edge/.style={draw=ink,line width=.8pt},
    hidden edge/.style={draw=muted,densely dashed,line width=.55pt},
    short edge/.style={draw=teal,line width=1.6pt},
    axis/.style={draw=muted,line width=.55pt,-{Stealth[length=4pt]}}]
  \pgfmathsetmacro{\tsquared}{(1/4)^2}
  \pgfmathsetmacro{\tcubed}{(1/4)^3}
  \coordinate (A) at (0,0,0);
  \coordinate (B) at (\tcubed,0,\tsquared);
  \coordinate (C) at (1,0,0);
  \coordinate (D) at ({1-\tcubed},\tsquared,0);

  \fill[teal!11] (A)--(B)--(C)--cycle;
  \fill[teal!25] (B)--(C)--(D)--cycle;
  \draw[hidden edge] (A)--(D);
  \draw[edge] (A)--(C)--(B)--(D);
  \draw[short edge] (A)--(B) (C)--(D);
  \foreach \pt/\place in {A/below,B/above,C/below,D/above}
    {\fill[ink] (\pt) circle (1.3pt) node[\place,inner sep=2pt] {$\pt$};}

\end{tikzpicture}
     \caption{The two-scale simplex from Example~\ref{ex:no-centre} at $t=1/4$.
      The $y$- and $z$-coordinates are enlarged by a factor of $4$ to make the short edges $AB$ and $CD$ visible. }
    \label{fig:two-scale-tetrahedron}
  \end{figure}
  \end{example}

The main result of this section is the following theorem, which generalises Lemma~\ref{lem:persist} to two-scale paths, where Lemma~\ref{lem:persist} is the special case where all steps are long.

\begin{theorem}\label{thm:two-scale}
Let $(\vct{s}^{(j)})$ be a two-scale sequence. Then for sufficiently large $j$, $P(\vct{s}^{(j)})$ is an $n$-simplex admitting a dissection into at most $N_n$ orthoschemes. 
\end{theorem}

\begin{remark}\label{rem:exact-models}
A path sequence is two-scale with short steps indexed by $I$ if and only if there exists a sequence of linear maps $L_j\colon \R^n\to \R^n$
with $L_j\to \mathrm{id}$, such that $P(\vct{s}^{(j)})=L_jO_j$, where $O_j$ is the orthoscheme with steps $\vct{s}_k^*$ 
for $k\in I^c$ and $t_j\vct{s}_k^*$ for $k\in I$.
\end{remark}

We can give a sequence-free characterisation of Theorem~\ref{thm:two-scale}.

\begin{corollary}\label{cor:uniform}
For every $\kappa\geq 1$ there exists an $\varepsilon>0$ such that every simplex $P(\vct{s})$, for which there 
exists a subset $I\subseteq [n]$ with the properties
\begin{enumerate}[label=\textup{(\alph*)}]
\item $\max_{\ell\in I} \|\vct{s}_\ell\|\leq \kappa \min_{\ell\in I} \|\vct{s}_\ell\|$ and $\max_{\ell\in I^c} \|\vct{s}_\ell\|\leq \kappa \min_{\ell\in I^c} \|\vct{s}_\ell\|$, where a condition is void if the index set is empty;
\item $|\inner{\vct{s}_k,\vct{s}_{\ell}}|<\varepsilon \|\vct{s}_k\|\|\vct{s}_{\ell}\|$, $k\neq \ell$;
\end{enumerate}
admits a dissection into at most $N_n$ orthoschemes.
\end{corollary}

\begin{proof}
Assume that the statement is not true and no $\varepsilon>0$ has the stated property. In particular, for every $j$ there exist simplices $S_j:=P(\vct{s}^{(j)})$ that satisfy the conditions (a) and (b) with $\varepsilon=1/j$ but
are not dissectable into at most $N_n$ orthoschemes. Normalise the largest step in $S_j$ to one and pass
to a subsequence along which the index set $I$ is fixed, the longest step is indexed in $I^c$ (exchanging $I$ and $I^c$ if necessary), and the normalised steps $\vct{s}_\ell^{(j)}/\|\vct{s}_\ell^{(j)}\|$ converge. By condition (b) their limits form an orthonormal basis. If $I=\varnothing$, then, passing to a subsequence,
all step lengths converge in $[1/\kappa,1]$. In particular, the simplices $S_j$ converge to a non-degenerate orthoscheme and Lemma~\ref{lem:persist} implies that 
$S_j$ is dissectable into $(n+1)!\leq N_n$ orthoschemes for large $j$, which is a contradiction. If $I\neq \varnothing$, then passing to a subsequence, assume that $t_j:=\max_{\ell\in I}\|\vct{s}_\ell^{(j)}\|$ converges in $[0,1]$. If the limit $\kappa'$ is positive, then again all the lengths converge in $[\kappa'/\kappa,1]$ along a subsequence and Lemma~\ref{lem:persist} applies. If, on the other hand, $t_j\to 0$, then along a subsequence the lengths of the steps indexed by $I^c$ converge in $[1/\kappa,1]$ and the ratios $\|\vct{s}_k^{(j)}\|/t_j$, $k\in I$, converge to a limit in $[1/\kappa,1]$. The sequence is then two-scale, and Theorem~\ref{thm:two-scale} implies that $S_j$ is dissectable into at most $N_n$ orthoschemes for large $j$, which is again a contradiction.
\end{proof}

Corollary~\ref{cor:uniform} implies Theorem~\ref{thm:two-scale}, since along a two-scale sequence the normalised steps converge to an orthonormal basis, and the ratios of step lengths converge.
Note that Example~\ref{ex:no-centre} falls into the setting of Corollary~\ref{cor:uniform} with $\kappa=1$: for any $\varepsilon>0$, for which the statement is true, we can choose $t$ small enough so that conditions (a) and (b) are satisfied, with $I=\{1,3\}$ being the index set of short steps.

\subsection{Clusters and acceptable faces}\label{sec:clusters}
\begin{figure}[htbp]
  \centering
  \begin{tikzpicture}[font=\small,line join=round,line cap=round,x=1cm,y=1cm]
\coordinate (b0) at (0,0); \coordinate (b1) at (4.2,0); \coordinate (b2) at (4.2,2.4);
  \fill[teal!8] (b0)--(b1)--(b2)--cycle;
  \draw[ink,line width=.8pt] (b0)--(b1)--(b2)--cycle;
  \foreach \p/\q/\r in {b0/{(0,.42)}/{(-.3,.14)}, b1/{(4.62,.1)}/{(4.4,-.32)}, b2/{(4.52,2.62)}/{(3.95,2.86)}}{
    \fill[teal!35] (\p)--\q--\r--cycle; \draw[teal,line width=.7pt] (\p)--\q--\r--cycle;}
  \node[below left] at (b0) {$b_0$}; \node[below] at (4.05,-.05) {$b_1$};
  \node[right] at (4.55,2.5) {$b_2$};
  \node at (2.9,.85) {$B$};
  \node[teal!70!black] at (-.8,.45) {$t_jC_0$};
  \node[teal!70!black] at (5.1,-.3) {$t_jC_1$};
  \node[teal!70!black] at (3.5,3.05) {$t_jC_2$};
\end{tikzpicture}
  \caption{A simplex with three clusters: each vertex of the orthoscheme $B$ is replaced by a small simplex.}
  \label{fig:clusters}
\end{figure}
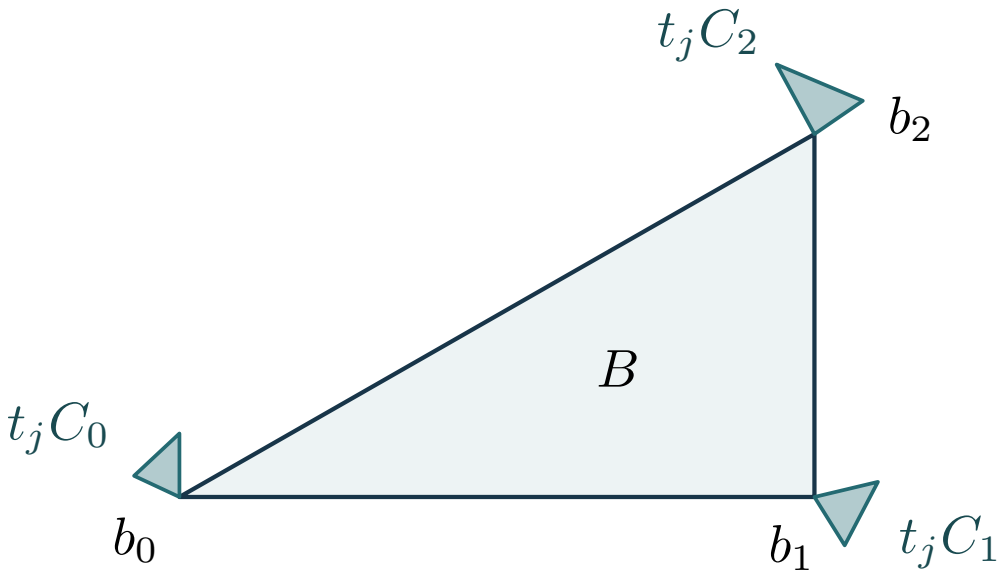

For the rest of this section, we fix a two-scale sequence $(\vct{s}^{(j)})$ with the notation of Definition~\ref{def:two-scale}, and we assume that the set $I$ of short indices is neither empty nor equal to $[n]$.
We write $S_j:=P(\vct{s}^{(j)})=[\vct{v}_0^j,\dots,\vct{v}_n^j]$ and $\ell=|I^c|$. Cutting the path at each long step partitions the set of vertex labels $\cU:=\{0,\dots,n\}$ into disjoint \emph{clusters} $\cU = \cU_0\cup \cdots \cup \cU_{\ell}$,
where each cluster consists of the labels of a maximal run of vertices that are joined by short steps (a cluster may consist of a single label). By~\eqref{eq:twoscale}, the vertices in the $i$-th cluster converge to a common point $\vct{b}_i$, and the limit simplex $B:=[\vct{b}_0,\dots,\vct{b}_{\ell}]$ is an orthoscheme whose steps are the limits of the long steps. In order to see the shape of a cluster, let $C_i^{(j)}$ denote the convex hull of the vertices of $S_j$ with labels in $\cU_i$, translated so that the first of these vertices is at the origin and divided by $t_j$. The limits at the two scales are therefore
\begin{equation*}
  \lim_{j\to \infty} S_j = B, \quad \quad \lim_{j\to\infty} C_i^{(j)} = C_i = [\vct{c}_{\iota}\colon \iota\in \cU_i],
\end{equation*}
where $C_i$ is an orthoscheme whose steps are the limits of the rescaled short steps in the $i$-th cluster. The spaces $L(B),L(C_0),L(C_1),\dots,L(C_\ell)$ are mutually orthogonal. For large $j$ we can think 
of the simplices $S_j$ as being approximated by $B$ with the small orthoschemes $t_jC_i$ attached to the vertices, as shown in Figure~\ref{fig:clusters}.

We call a face of $S_j$ \emph{acceptable} if it meets every cluster, that is, if it has at least one vertex with label in each of the sets $\cU_i$. 
The subdivision of a simplex into pieces proceeds as follows. The starting point is the mean $\vct{x}$ of the barycentres of the clusters, which converges to the barycentre $\overline{\vct{b}}$ of $B$.
An acceptable face passes within distance $O(t_j)$ of $\vct{x}$,
and for all sufficiently large $j$, and its projection $\vct{x}_F$ lies in
$\relint F$ (see~Lemma~\ref{lem:centre}), while every other non-empty
face converges to a proper face of $B$. Since the foot of $\vct{x}$ on such a face is far from $\vct{x}$,
we have no control of where it lands at scale $t_j$. We therefore only
project onto acceptable faces and stop the coning operation of Lemma~\ref{lem:coning} as soon as we hit a face that loses a cluster.
The resulting simplex, which we call a \emph{piece}, is the convex hull of the vertices of the last seen face, and the feet associated with each preceding face. The next round then repeats the procedure in this piece, with one cluster fewer.

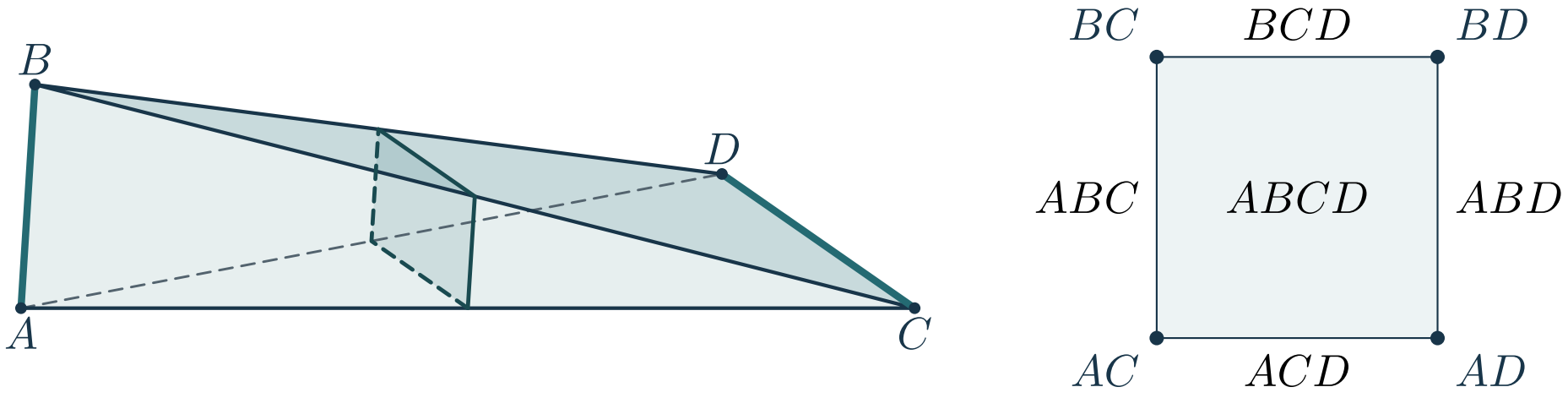
\begin{figure}[htbp]
    \centering
    \raisebox{.35cm}{\begin{tikzpicture}[font=\small,line join=round,line cap=round,
      x={(7cm,0cm)},y={(-4*5.6cm,4*4.2cm)},z={(0cm,4*7cm)},
      edge/.style={draw=ink,line width=.8pt},
      hidden edge/.style={draw=muted,densely dashed,line width=.55pt},
      short edge/.style={draw=teal,line width=1.6pt},
      slice/.style={draw=teal!70!black,line width=.9pt}]
    \pgfmathsetmacro{\tsquared}{(1/4)^2}
    \pgfmathsetmacro{\tcubed}{(1/4)^3}
    \coordinate (A) at (0,0,0);
    \coordinate (B) at (\tcubed,0,\tsquared);
    \coordinate (C) at (1,0,0);
    \coordinate (D) at ({1-\tcubed},\tsquared,0);
  
    \fill[teal!11] (A)--(B)--(C)--cycle;
    \fill[teal!25] (B)--(C)--(D)--cycle;
\coordinate (AC) at ($(A)!.5!(C)$);
    \coordinate (AD) at ($(A)!.5!(D)$);
    \coordinate (BD) at ($(B)!.5!(D)$);
    \coordinate (BC) at ($(B)!.5!(C)$);
    \fill[teal,opacity=.13] (AC)--(AD)--(BD)--(BC)--cycle;
    \draw[hidden edge] (A)--(D);
    \draw[edge] (A)--(C)--(B)--(D);
    \draw[short edge] (A)--(B) (C)--(D);
    \draw[slice,densely dashed] (AC)--(AD)--(BD);
    \draw[slice] (AC)--(BC)--(BD);
    \foreach \pt/\place in {A/below,B/above,C/below,D/above}
      {\fill[ink] (\pt) circle (1.3pt) node[\place,inner sep=2pt] {$\pt$};}
    \end{tikzpicture}}\hspace{.6cm}\begin{tikzpicture}[font=\small,x=1cm,y=1cm]
  \fill[teal!8] (0,0) rectangle (2.2,2.2);
  \draw[ink] (0,0) rectangle (2.2,2.2);
  \foreach \x/\y/\pos/\lab in {0/2.2/{above left}/BC,2.2/2.2/{above right}/BD,0/0/{below left}/AC,2.2/0/{below right}/AD}{
   \fill[ink] (\x,\y) circle (1.6pt) node[\pos] {$\lab$};}
  \node[above] at (1.1,2.2) {$BCD$}; \node[below] at (1.1,0) {$ACD$};
  \node[left] at (0,1.1) {$ABC$}; \node[right] at (2.2,1.1) {$ABD$};
  \node at (1.1,1.1) {$ABCD$};
  \end{tikzpicture}
  \caption{The section of the tetrahedron of Example~\ref{ex:no-centre} that gives each of the clusters $\{A,B\}$ and $\{C,D\}$ the weight $1/2$ (left) is a square in the coordinates $(2\mu_D,2\mu_B)$ (right).}
  \label{fig:thin-square}
  \end{figure}

Acceptable faces have a simple description in terms of the barycentric coordinates $(\mu_0,\dots,\mu_n)$ on $S_j$, which range over the standard simplex $\Delta^n$. The map 
\begin{equation*}
  \pi\colon \Delta^n\to \Delta^{\ell}, \quad (\mu_0,\dots,\mu_n) \mapsto \Bigl(\sum_{k\in \cU_i}\mu_k\Bigr)_{i=0}^{\ell},
\end{equation*}
which records the total weight of each cluster, has a product of simplices as its fibre over each interior point, since the weights within a cluster vary independently with a fixed positive sum. 
Intersecting with such a fibre identifies the acceptable faces, ordered by inclusion, with the non-empty faces 
of a product of simplices, while the faces that do not meet every cluster do not meet the fibre; 
see Figure~\ref{fig:thin-square} for an illustration in the context of Example~\ref{ex:no-centre}.

After the first round, the pieces are no longer faces of $S_j$. Some of their vertices are vertices of $S_j$ and belong to clusters, while the others are feet, which are ordered by the flag that produced them. The following definition describes the simplices that arise in the course of the construction. In what follows, we freely identify a face with its vertex set when there is no ambiguity.

\begin{definition}\label{def:cell}
  A \emph{cell} is a simplex $Z$ whose vertex set $\cV$ is partitioned
  into non-empty clusters $\Gamma_i$, $i\in R$, and a family $\cL$
  of non-empty ordered lists called \emph{chains}. The first member
  of a chain is its \emph{root}. A face of $Z$ is \emph{acceptable} if it is non-empty and meets every cluster of $Z$.
\end{definition}

The simplex $S_j$ is a cell whose clusters are given by the label sets $\cU_0,\dots,\cU_\ell$ and which has no chains. For vertices $\vct{v},\vct{w}$ of a cell we write $\vct{v}\prec\vct{w}$ if they belong to the same chain and $\vct{v}$ comes first. Let $M(F)$ be the set of minimal elements of a face $F$ with respect to this partial order. It consists of the cluster vertices of $F$ and of the first
member present from each chain that $F$ meets. An \emph{admissible flag} starts at $F_0=\cV$, follows the rule
\begin{equation}\label{eq:deletion}
  F\longmapsto F\setminus\{\vct{v}\},\qquad \vct{v}\in M(F),
\end{equation}
and stops at the first face that is not acceptable. We write
$F_0\supsetneq\cdots\supsetneq F_k$ for the acceptable faces visited and $F_{k+1}$ for the face at which the flag stops (this face is empty if $F_k$ is a vertex), and we call the sequence of
deleted vertices the \emph{deletion word} of the flag. Equivalently, an admissible flag is obtained from a total order on $\cV$ that extends $\prec$ by deleting the vertices in this order, and stopping as soon as all vertices of one cluster have been deleted, or at the end if there are no clusters. Two such orders give the same flag if they agree up to the point where the flag stops.

Suppose now that a point $\vct{x}\in\aff Z$ satisfies the \emph{support condition}
\begin{equation}\label{eq:support}
\vct{x}_F\in\relint \conv M(F) \quad \text{for every acceptable face } F.
\end{equation}
In other words, the vertices of $F$ at which $\vct{x}_F$ has a positive barycentric weight are exactly those in
$M(F)$, and the remaining weights vanish. The vertices in $M(F)$ are thus precisely the vertices whose opposite facets in
$F$ do not contain $\vct{x}_F$, so that the admissible flags are the flags that occur in Lemma~\ref{lem:coning}. Since the acceptable faces are closed under enlargement,
Lemma~\ref{lem:coning} dissects $Z$ into one piece for each admissible flag, with
\begin{equation}\label{eq:cell-update}
       Z'=F_{k+1}*[\vct{x}_{F_k},\ldots,\vct{x}_{F_0}],\qquad
       \cV'=F_{k+1}\cup\{\vct{x}_{F_k},\ldots,\vct{x}_{F_0}\}.
\end{equation}
If $R\neq\varnothing$, then the last deletion removes the last vertex of exactly one cluster $\Gamma_i$. We regard the piece $Z'$ again as a cell. Its clusters and chains are the non-empty intersections of the clusters and chains of $Z$ with $F_{k+1}$, so that the clusters are indexed by $R'=R\setminus\{i\}$ and each old chain is restricted to a final segment, and in addition $Z'$ has the new chain $\vct{x}_{F_k}\prec\cdots\prec\vct{x}_{F_0}=\vct{x}$.
If $R=\varnothing$, we call the cell \emph{terminal}. In this case, every non-empty
face is acceptable, every admissible flag ends with $F_{k+1}=\varnothing$, and by Lemma~\ref{lem:coning} the pieces are the
orthoschemes $[\vct{x}_{F_k},\ldots,\vct{x}_{F_0}]$. The deletion words
are then precisely the shuffles of the chains that preserve their individual
orders. A cell with $r$ clusters is thus dissected into orthoschemes by $r$ rounds in which a cluster is lost, followed by one terminal round, provided that a point satisfying the support condition can be found in each round. Section~\ref{sec:realizing} shows that this is the case for all sufficiently large $j$.

\begin{figure}[htbp]
      \centering
      \begin{tikzpicture}[x=1cm,y=1cm,font=\small,
        face/.style={inner xsep=4pt,inner ysep=2pt,text=ink},
        both/.style={face,draw=muted,thin,rounded corners=1.5pt,fill=pale},
        rank/.style={anchor=east,font=\small\itshape,text=muted},
        cover/.style={draw=muted!75,line width=.45pt},
        descent/.style={draw=teal,line width=1.25pt,-{Stealth[length=4.5pt]}}]
        \foreach \row/\height in {Tetrahedron/3.6,Facets/2.4,Edges/1.2,Vertices/0}
          \node[rank] at (-.55,\height) {\row};
        \node[both] (ABCD) at (4.5,3.6) {$ABCD$};
        \foreach \name/\pos in {ABC/1.2,ABD/3.4,ACD/5.6,BCD/7.8}
          \node[both] (\name) at (\pos,2.4) {$\name$};
        \foreach \name/\pos/\style in {AB/0/face,AC/1.8/both,BC/3.6/both,
                                        AD/5.4/both,BD/7.2/both,CD/9/face}
          \node[\style] (\name) at (\pos,1.2) {$\name$};
        \foreach \name/\pos in {A/1.2,B/3.4,C/5.6,D/7.8}
          \node[face] (\name) at (\pos,0) {$\name$};
\foreach \upper/\lowers in {ABCD/{ABC,ABD,ACD,BCD},
            ABC/{AB,AC,BC},ABD/{AB,AD,BD},ACD/{AC,AD,CD},BCD/{BC,BD,CD},
            AB/{A,B},AC/{A,C},BC/{B,C},AD/{A,D},BD/{B,D},CD/{C,D}}
          \foreach \lower in \lowers
            \draw[cover] (\upper.south) -- (\lower.north);
        \draw[descent] (ABCD.south) -- (BCD.north);
        \draw[descent] (BCD.south) -- (CD.north);
      \end{tikzpicture}
      \caption{The faces of the tetrahedron of Example~\ref{ex:no-centre}, ordered by inclusion. Boxes mark the acceptable faces and arrows the deletions of $A$ and $B$.}
  \label{fig:tetra-face-lattice}
      \end{figure}
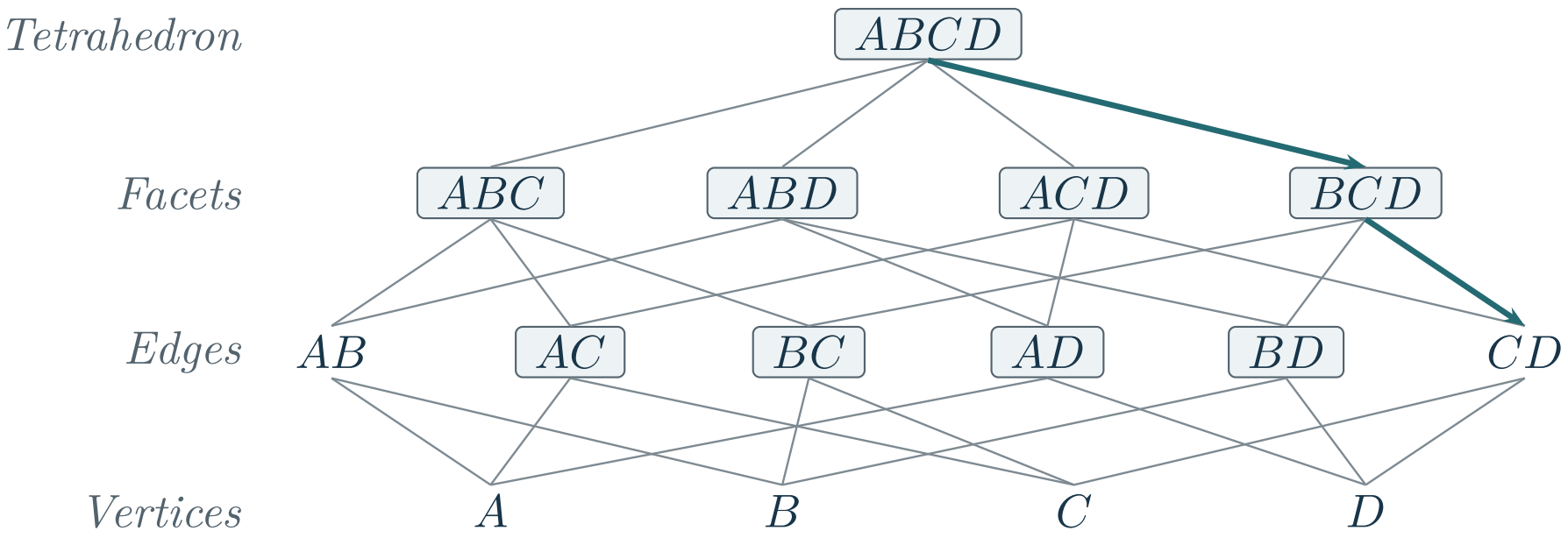

\begin{example}\label{ex:thin-branch}
We continue Example~\ref{ex:no-centre}, where the clusters are $\{A,B\}$ and $\{C,D\}$ and the scale is $t^2$. The first point is the barycentre $\vct{x}=(A+B+C+D)/4$, and its feet on the nine acceptable faces are in the relative interiors of these faces. Consider the admissible flag
\begin{equation*}
  [A,B,C,D]\supsetneq [B,C,D]\supsetneq [C,D]
\end{equation*}
that arises by first deleting $A$ and then $B$; see Figure~\ref{fig:tetra-face-lattice}. The edge $[C,D]$ is not acceptable, so that the flag stops there and gives the cell $Z=[C,D,\vct{u},\vct{x}]$ with $\vct{u}:=\vct{x}_{BCD}$. This cell has the single cluster $\{C,D\}$ and the single chain $\vct{u}\prec \vct{x}$. For the next round we take the point
\begin{equation*}
  \vct{y}=\Bigl(1-\frac{t^2}{2}\Bigr)\frac{C+D}{2}+\frac{t^2}{2}\,\vct{u},
\end{equation*}
which lives in the relative interior of the triangle $[C,D,\vct{u}]$ spanned by the minimal vertices of $Z$. Since $\vct{x}$ is not minimal, we cannot delete $\vct{x}$. Deleting $C$ gives the face $[D,\vct{u},\vct{x}]$, and the foot $\vct{v}$ of $\vct{y}$ on this face lies in the relative interior of the edge $[D,\vct{u}]$. Deleting $D$ then exhausts the cluster and gives the terminal cell $[\vct{u},\vct{x},\vct{v},\vct{y}]$ with the two chains $\vct{u}\prec \vct{x}$ and $\vct{v}\prec \vct{y}$. In the final round, the mean $\vct{z}=(\vct{u}+\vct{v})/2$ of the roots and the six shuffles of the two chains give six orthoschemes. For example, the deletion word $\vct{v},\vct{y},\vct{u},\vct{x}$ has the successive feet $\vct{z}$, $\vct{z}'$, $\vct{u}$ and $\vct{x}$, where $\vct{z}'$ is the foot of $\vct{z}$ on the line through $\vct{y}$ and $\vct{u}$, and it gives the orthoscheme $[\vct{x},\vct{u},\vct{z}',\vct{z}]$.
\end{example}

\subsection{The projection lemma}\label{sec:realizing}
In this section we show that, for large $j$, every cell that arises in the construction contains a point satisfying the support condition~\eqref{eq:support}, and we complete the proof of Theorem~\ref{thm:two-scale}. We first describe the limits of the feet. Recall the limiting orthoscheme $B$ of the two-scale sequence and its barycentre $\overline{\vct{b}}$.
Set $B_R=[\vct{b}_i\colon i\in R]$ for a set $R$ of cluster indices and let $\vct{a}_R$ be the foot of $\overline{\vct{b}}$ on $\aff B_R$. By
Lemma~\ref{lem:ortho}\ref{ortho:feet}, $\vct{a}_R\in\relint B_R$.
For $\varnothing\ne R_0\subsetneq\cdots\subsetneq R_h$
\begin{equation}\label{eq:aR}
 [\vct{a}_{R_0},\ldots,\vct{a}_{R_h}]
\end{equation}
is an orthoscheme with direction space orthogonal to $L(B_{R_0})$.
Indeed, $\vct{a}_{R_{k-1}}$ is the foot of $\vct{a}_{R_k}$ on $\aff B_{R_{k-1}}$ and the step $\vct{a}_{R_k}-\vct{a}_{R_{k-1}}$ is therefore orthogonal to $L(B_{R_{k-1}})$, which contains $L(B_{R_0})$ and all earlier steps, and it is non-zero since $\vct{a}_{R_k}$ lies in the relative interior of $B_{R_k}$. We will see that
all feet inserted in a round that starts with the cluster set
$R\ne\varnothing$ converge to $\vct{a}_R$.

Consider a sequence of cells $Z_j\subseteq S_j$ with fixed vertex labels, clusters
and chains, where each cluster $\Gamma_i$, $i\in R$, is given by a fixed non-empty subset of $\cU_i$ and consists of the corresponding vertices of $S_j$. We write $q=|\cL|$ for the number of chains and $\cV$ for the vertex set, and we omit the index $j$ when there is no ambiguity. We call such a sequence \emph{compatible} if the following two conditions hold.

\begin{enumerate}[label=\textup{(\roman*)}]
\item\label{compat:perp} For every $j$, the steps between consecutive vertices of all chains are
pairwise orthogonal and orthogonal to $L(M(\cV))$.
\item\label{compat:limits} The members of each chain $\gamma\in \cL$ converge to a common point $\vct{u}_\gamma\in\aff B$.
If $R\ne\varnothing$, then $\vct{a}_R$ and the points $\vct{u}_\gamma$ are the vertices of a
$q$-orthoscheme $O$ whose path starts at $\vct{a}_R$ and for which
$L(O)$ is orthogonal to $L(B_R)$. If $R=\varnothing$, then the points $\vct{u}_\gamma$ are the vertices of
a $(q-1)$-orthoscheme $O$.
\end{enumerate}

The simplices $S_j$ themselves form a compatible sequence, with $R=\{0,\dots,\ell\}$, no chains, and $O=\{\overline{\vct{b}}\}$. Condition~\ref{compat:perp} records the orthogonality that holds exactly at each term of the sequence, while condition~\ref{compat:limits} describes the cell in the limit: the clusters collapse to the vertices of $B_R$, and the chains collapse to the vertices of an orthoscheme that is attached to $B_R$ at the point $\vct{a}_R$ and is orthogonal to it.

\begin{example}
The cells in Example~\ref{ex:thin-branch} have the following minimal vertices and chains.
\begin{equation*}
\begin{array}{@{}lll@{}}
 \toprule
 \text{Cell}&\text{Minimal vertices}&\text{Chains}\\
 \midrule
 {[A,B,C,D]} & \{A,B,C,D\} & \text{none} \\
 {[C,D,\vct{u},\vct{x}]} & \{C,D,\vct{u}\} & \vct{u}\prec \vct{x} \\
 {[\vct{u},\vct{x},\vct{v},\vct{y}]} & \{\vct{u},\vct{v}\} & \vct{u}\prec \vct{x},\ \vct{v}\prec \vct{y} \\
 \bottomrule
\end{array}
\end{equation*}
As $t\to 0$, the limiting orthoscheme $B$ is the segment from the origin to $\vct{e}_1$. The chain $\vct{u}\prec\vct{x}$ converges to its midpoint $\overline{\vct{b}}$, and the chain $\vct{v}\prec\vct{y}$ converges to the endpoint $\vct{e}_1$, which is the point $\vct{a}_R$ for the second round.
\end{example}

For a compatible sequence, we choose the point from which the perpendiculars are dropped as follows. Write $\vct{r}_\gamma$ for the root of the chain $\gamma$ and $\overline{\vct{o}}$ for the barycentre of
$O$. If $R\neq\varnothing$, write $\vct{a}_R=\sum_{i\in R}\lambda_i \vct{b}_i$ in
barycentric coordinates, where $\lambda_i>0$ since $\vct{a}_R\in\relint B_R$, let $\vct{m}_i$ be the mean of the vertices in $\Gamma_i$, and set
\begin{equation}\label{eq:centre}
 \overline{\vct{m}}=\sum_{i\in R}\lambda_i \vct{m}_i,\qquad
 \vct{x}=\overline{\vct{m}}+\frac{t_j}{q+1}\sum_{\gamma\in\cL}(\vct{r}_\gamma-\overline{\vct{m}}).
\end{equation}
Then $\overline{\vct{m}}\to \vct{a}_R$ and $(\vct{x}-\overline{\vct{m}})/t_j\to\overline{\vct{o}}-\vct{a}_R$. The factor
$t_j$ places the displacement towards the roots on the same scale as
the diameters of the clusters. For the initial cell $S_j$ we have $\lambda_i=1/(\ell+1)$ and no chains, so that $\vct{x}$ is the mean of the cluster barycentres, as in Section~\ref{sec:clusters}. If $R=\varnothing$, we take
$\vct{x}$ to be the mean of the roots, which converges to $\overline{\vct{o}}$.

\begin{lemma}\label{lem:centre}
Let $(Z_j)$ be a compatible sequence and let $\vct{x}$ as in~\eqref{eq:centre}. Then for sufficiently large $j$ and every acceptable face $F$,
\begin{equation*}
    \vct{x}_F\in\relint \conv M(F).
\end{equation*}
If $R\ne\varnothing$, then $\vct{x}_F\to \vct{a}_R$ and the barycentric weights of $\vct{x}_F$ at the
cluster vertices in $F$ have positive limits. For each chain $\gamma$
that meets $F$, the coordinate at the first member of $\gamma$ in $F$ is
$t_j(\xi_\gamma+o(1))$ for some $\xi_\gamma>0$.
\end{lemma}

\begin{proof}
Since there are only finitely many acceptable faces, we can restrict to one of them. Fix $F$, let $\cL_F$ be the set of chains that meet $F$, and write $\vct{z}_\gamma$ for the first member of $\gamma\in\cL_F$ in $F$.

We first show that $\vct{x}_F=\vct{x}_{M(F)}$, so that the vertices of $F$ outside $M(F)$ play no role. The direction space of $M(\cV)\cup M(F)$ is spanned by $L(M(\cV))$ and
the differences $\vct{z}_\gamma-\vct{r}_\gamma$ for $\gamma\in\cL_F$. Each of these differences is a sum of steps that are ahead of $\vct{z}_\gamma$
on its chain, so that by~\ref{compat:perp} all later steps of the chains are
orthogonal to this space. Since $\vct{x}\in\aff M(\cV)$, the vector
$\vct{x}-\vct{x}_{M(F)}$ lives in this space. It is orthogonal to $L(M(F))$ (by the definition of the foot), and it is orthogonal to the difference between any vertex in $F\setminus M(F)$ and the first member $\vct{z}_\gamma$ of its chain, as this difference is a sum of later steps. It follows that $\vct{x}-\vct{x}_{M(F)}$ is orthogonal to $L(F)$, and $\vct{x}_F=\vct{x}_{M(F)}$.

If $R=\varnothing$, then the vertices $\vct{z}_\gamma$ of $M(F)$ converge to the vertices $\vct{u}_\gamma$ of a face of $O$, and $\vct{x}\to\overline{\vct{o}}$. By Lemma~\ref{lem:ortho}\ref{ortho:feet}, the foot of $\overline{\vct{o}}$ on the affine span of this face has positive barycentric coordinates, and by the continuity of projections (Section~\ref{sec:preliminaries}) the same holds for $\vct{x}_{M(F)}$ when $j$ is large.

Suppose now that $R\ne\varnothing$. The vertices of $M(F)$ live on two scales, and we choose a basis of $L(M(F))$ that is adapted to them. Set $T_i=\Gamma_i\cap F$ for $i\in R$, choose one
vertex $\vct{p}_i$ in each $T_i$, and put $\vct{p}=\sum_{i\in R}\lambda_i \vct{p}_i$. This is a point of $\aff M(F)$ that converges to $\vct{a}_R$, and $\vct{x}_F-\vct{p}$ is the orthogonal projection of $\vct{x}-\vct{p}$ onto $L(M(F))$. For a cluster vertex $\vct{v}$ with label $\iota$ we write $\vct{c}_{\vct{v}}:=\vct{c}_\iota$, and we let $\overline{\vct{c}}_i$ be
the mean of the points $\vct{c}_{\vct{v}}$ over $\vct{v}\in\Gamma_i$. By~\eqref{eq:centre},
\begin{equation}\label{eq:target}
 \frac{\vct{x}-\vct{p}}{t_j}
 =\sum_{i\in R}\lambda_i\frac{\vct{m}_i-\vct{p}_i}{t_j}+\frac{\vct{x}-\overline{\vct{m}}}{t_j}
 \ \longrightarrow\
 \sum_{i\in R}\lambda_i(\overline{\vct{c}}_i-\vct{c}_{\vct{p}_i})+(\overline{\vct{o}}-\vct{a}_R).
\end{equation}
Note that the choice of $\vct{p}$ cancels the long steps before the division by $t_j$, so that no rate of convergence of $\vct{p}$ to $\vct{a}_R$, or of the chains to their limits, is needed. Fix $i_0\in R$. The vectors
\begin{equation}\label{eq:basis}
 \frac{\vct{v}-\vct{p}_i}{t_j} \ \ (i\in R,\ \vct{v}\in T_i\setminus\{\vct{p}_i\}),\qquad
 \vct{p}_i-\vct{p}_{i_0}\ \ (i\in R\setminus\{i_0\}),\qquad
 \vct{z}_\gamma-\vct{p} \ \ (\gamma\in\cL_F)
\end{equation}
span the differences of the vertices in $M(F)$, and since there are $|M(F)|-1$ of them, they form a basis of $L(M(F))$. They converge to
\begin{equation*}
\vct{c}_{\vct{v}}-\vct{c}_{\vct{p}_i},\qquad \vct{b}_i-\vct{b}_{i_0},\qquad \vct{u}_\gamma-\vct{a}_R,
\end{equation*}
respectively. Let $C_i'=[\vct{c}_{\vct{v}}\colon \vct{v}\in T_i]$ and let $O_F$ be the face of $O$ with vertices
$\vct{a}_R$ and $\vct{u}_\gamma$ for $\gamma\in\cL_F$. The three groups of limit vectors are bases of the spaces $L(C_i')$ for $i\in R$, of $L(B_R)$, and of $L(O_F)$. These spaces are mutually orthogonal. In fact, the spaces $L(C_i)$ are orthogonal to each other and to $L(B)$ by the two-scale hypothesis, $L(O)$ is contained in $L(B)$ since the vertices of $O$ lie in $\aff B$, and $L(O)$ is orthogonal to $L(B_R)$ by~\ref{compat:limits}. In particular, the limit vectors are linearly independent, and by the continuity of projections the coefficients of the projection of $(\vct{x}-\vct{p})/t_j$ onto $L(M(F))$ in the basis~\eqref{eq:basis} converge to the coefficients of the projection of the limit in~\eqref{eq:target} onto the sum of these spaces.

The projection of the limit can be computed in each summand separately. The component of the limit in $L(C_i)$ is $\lambda_i(\overline{\vct{c}}_i-\vct{c}_{\vct{p}_i})$, and its projection onto $L(C_i')$ is
\begin{equation*}
\lambda_i\sum_{\vct{v}\in T_i\setminus\{\vct{p}_i\}}\alpha_{i\vct{v}}\,(\vct{c}_{\vct{v}}-\vct{c}_{\vct{p}_i}),
\end{equation*}
where $\alpha_{i\vct{v}}$, for $\vct{v}\in T_i$, are the barycentric coordinates of the foot of $\overline{\vct{c}}_i$ on $\aff C_i'$. The limit is orthogonal to $L(B_R)$. Its projection onto $L(O_F)$ is $\sum_{\gamma\in\cL_F}\xi_\gamma(\vct{u}_\gamma-\vct{a}_R)$, where $\xi_\gamma$ is the barycentric coordinate at $\vct{u}_\gamma$ of the foot of $\overline{\vct{o}}$ on $\aff O_F$. The numbers $\alpha_{i\vct{v}}$ and $\xi_\gamma$ are positive by Lemma~\ref{lem:ortho}\ref{ortho:feet}, applied to the barycentre of the orthoscheme $[\vct{c}_{\vct{v}}\colon\vct{v}\in\Gamma_i]$ and its face $C_i'$, and to the barycentre of $O$ and its face $O_F$.

Multiplying by $t_j$ and adding $\vct{p}$, we get the barycentric weights of $\vct{x}_F$ on $M(F)$. Each vertex $\vct{v}\in T_i\setminus\{\vct{p}_i\}$ has weight $\lambda_i\alpha_{i\vct{v}}+o(1)$ while each $\vct{z}_\gamma$ has weight $t_j(\xi_\gamma+o(1))$. The vectors of the second and third group in~\eqref{eq:basis} change the total weight of $T_i$ by only $O(t_j)$, so that $\vct{p}_i$ has weight $\lambda_i\alpha_{i\vct{p}_i}+o(1)$. Since $\lambda_i>0$, all weights are positive for large $j$. Moreover, $\vct{x}_F=\vct{p}+O(t_j)$ converges to $\vct{a}_R$.
\end{proof}

\begin{proposition}\label{prop:cells}
Let $(Z_j)$ be a compatible sequence of cells with $m$ vertices and $r$ clusters. Then
for sufficiently large $j$, the cell $Z_j$ admits a dissection into
at most $(m!)^{r+1}$ orthoschemes.
\end{proposition}

\begin{proof}
The proof is by induction on $r$. By Lemma~\ref{lem:centre}, the point $\vct{x}$ satisfies the support condition~\eqref{eq:support} for large $j$, so that $Z_j$ is dissected by the pieces~\eqref{eq:cell-update}. Every admissible flag arises from a total order on the $m$ vertices, and a total order determines only one flag, so that there are at most $m!$ pieces. If $r=0$, then the pieces are orthoschemes and we are done. Suppose that $r>0$ and consider the piece $Z'$ of an admissible flag $F_0\supsetneq\cdots\supsetneq F_k$ that stops at $F_{k+1}=F_k\setminus\{\vct{v}\}$. As a cell, $Z'$ has $r-1$ clusters, and it has $m$ vertices, because the feet replace the deleted
vertices. The set of admissible flags does not depend on $j$, and it is therefore enough to show that the pieces $Z'_j$ that belong to a fixed flag form a compatible sequence. By the induction hypothesis we can thus dissect each of the at most $m!$ pieces into at most $(m!)^{r}$ orthoschemes.

To verify condition~\ref{compat:perp}, note that $\vct{v}$ is a cluster vertex and that $\vct{x}_{F_k}$ is the root of the new chain, so that
\begin{equation*}
   M(\cV')=(M(F_k)\setminus\{\vct{v}\})\cup\{\vct{x}_{F_k}\}.
\end{equation*}
By Lemma~\ref{lem:centre}, the weight of $\vct{x}_{F_k}$ at $\vct{v}$ is positive, and hence $\aff M(\cV')=\aff M(F_k)$.
The steps of the old chains that remain in $Z'$ are pairwise orthogonal, and they come after the first members of their chains in $F_k$. As shown in the first part of the proof of Lemma~\ref{lem:centre}, such steps are orthogonal to $L(M(F_k))$. The steps of the new chain are
mutually orthogonal and orthogonal to $L(F_k)$ by
Lemma~\ref{lem:coning}, and $L(F_k)$ contains the remaining old steps and
$L(M(\cV'))$. This proves~\ref{compat:perp}.

For condition~\ref{compat:limits}, recall from Lemma~\ref{lem:centre} that all members of the new chain converge to $\vct{a}_R$. The limits of the chains of $Z'$ are therefore $\vct{a}_R$ and those points $\vct{u}_\gamma$ for which $\gamma$ meets $F_{k+1}$, and these points are the vertices of a face $O'$ of $O$ whose path starts at $\vct{a}_R$. If $R'=\varnothing$, this is what is required. Otherwise, we prepend $\vct{a}_{R'}$ to
the path of $O'$.
By~\eqref{eq:aR}, the added step $\vct{a}_R-\vct{a}_{R'}$ is non-zero, lies in $L(B_R)$
and is orthogonal to $L(B_{R'})$. The steps of $O'$ are orthogonal to $L(B_R)$, and hence to the added step and to $L(B_{R'})\subseteq L(B_R)$. The resulting simplex is therefore an orthoscheme whose path starts at $\vct{a}_{R'}$ and whose direction space is orthogonal to $L(B_{R'})$, which proves~\ref{compat:limits} for the sequence $(Z_j')$.
\end{proof}

\begin{proof}[Proof of Theorem~\ref{thm:two-scale}]
For large $j$ the steps $\vct{s}^{(j)}_k$ are linearly independent, and hence $P(\vct{s}^{(j)})$ is an $n$-simplex. If all steps are long or all steps are short, then Lemma~\ref{lem:persist} gives a dissection into $(n+1)!\leq N_n$ orthoschemes. If there are both long and short steps, then the simplices $S_j=P(\vct{s}^{(j)})$ form a compatible sequence of cells
with $m=n+1$ vertices and $r=|I^c|+1\le n$ clusters, and
Proposition~\ref{prop:cells} gives a dissection into at most $((n+1)!)^{r+1}\le N_n$
orthoschemes.
\end{proof}

\section{Thin solids}\label{sec:thin-solids}
Throughout this section, let $\R^d=V\oplus W$ with complementary linear spaces of dimension $k\geq 1$ and $m\geq 1$, respectively. 
In this section we consider sequences of polytopes $\Sigma_j$ in $\R^d$ that ``flatten'' into a polytope $P$ in $V$ as $j\to \infty$: the projections of the $\Sigma_j$ to $V$ converge to $P$, and the fibres over the points of the base are homothetic copies of a polytope $Q$ in $W$, with a factor that varies affinely over the base and that may vanish on part of its boundary, and they shrink to points at a common rate. We call such sequences \emph{thin solids}. A pyramid that is flattened onto its base is an example, with intervals as fibres. We show that under Assumption~\eqref{eq:standard}, a thin solid is eventually dissectable into 
orthoschemes. The first step is to triangulate such solids.

\subsection{The generalised staircase triangulation}
Let $P=[\vct{v}_0,\ldots,\vct{v}_k]$ be a labelled $k$-simplex spanning $V$ and $Q=[\vct{w}_0,\ldots,\vct{w}_m]$ be a labelled $m$-simplex spanning $W$. Let $f\colon V\to W$ and $\lambda\colon V\to \R$ be affine maps, with $\lambda\geq 0$ on $P$ and $\lambda$ not identically zero. Define the polytope
\begin{equation}\label{eq:cayley}
  \Sigma = \{\,(\vct{x},\ f(\vct{x})+\lambda(\vct{x})\vct{y})\colon\ \vct{x}\in P,\ \vct{y}\in Q\,\}
\end{equation}
and the points $\vct{p}_{ij} = (\vct{v}_i,\ f(\vct{v}_i)+\lambda(\vct{v}_i)\vct{w}_j)$ for $0\leq i\leq k$ and $0\leq j\leq m$.
Recall the definition of a lattice path from Section~\ref{sec:preliminaries}: it is a sequence $\gamma=(\gamma_0,\ldots,\gamma_{k+m})$ of index pairs with $\gamma_0=(0,0)$ and $\gamma_{k+m}=(k,m)$, in which each pair arises from the previous one by increasing one coordinate by one.
We call a lattice path \emph{admissible} with respect to $\Sigma$ if every increase in the second coordinate 
happens at a pair $(i,j)$ with $\lambda(\vct{v}_i)>0$. The following lemma 
generalises the classical staircase triangulation of Lemma~\ref{lem:staircase-triangulation}, which is the case $\lambda\equiv 1$ and $f\equiv \vct{0}$.

\begin{lemma}\label{lem:stairs}
Let $\Sigma$ be defined as in~\eqref{eq:cayley}. Then the simplices
\begin{equation*}
  \Delta_\gamma=\conv\{\vct{p}_{ij}\colon (i,j)\in\gamma\},\qquad\gamma\text{ an admissible
  lattice path}
\end{equation*}
are non-degenerate and dissect $\Sigma$.
\end{lemma}

\begin{figure}[htbp]
  \centering
  \begin{tikzpicture}[font=\small,line join=round,line cap=round,
    x={(1cm,0cm)},y={(0.10cm,0.55cm)},z={(0cm,1cm)},
    path/.style={teal,line width=1.6pt,-{Stealth[length=6pt,width=5pt]},shorten >=1.5pt},
    hid/.style={muted,line width=.5pt,densely dashed},
    gridpt/.style={circle,fill=ink,inner sep=1.3pt}]
\begin{scope}
\coordinate (x0) at (0,0,-1.4); \coordinate (x1) at (2.7,1.6,-1.4);
  \coordinate (x2) at (-2.0,2.3,-1.4);
  \fill[pale] (x0)--(x1)--(x2)--cycle;
  \draw[muted,line width=.5pt] (x0)--(x1)--(x2)--cycle;
  \node[muted] at (0.95,1.25,-1.4) {$P\subsetneq V$};
  \node[muted,below,inner sep=3pt] at (x0) {$\mathbf{v}_0$};
  \node[muted,right,inner sep=3pt] at (x1) {$\mathbf{v}_1$};
  \node[muted,left,inner sep=3pt] at (x2) {$\mathbf{v}_2$};
  \draw[muted,->] (-3.25,2.3,-1.4)--(-3.25,2.3,0.3) node[above,inner sep=2pt] {$W$};
\coordinate (p00) at (0,0,0);        \coordinate (p01) at (0,0,0.9);
  \coordinate (p10) at (2.7,1.6,0.3);  \coordinate (p11) at (2.7,1.6,2.8);
  \coordinate (p20) at (-2.0,2.3,0.1); \coordinate (p21) at (-2.0,2.3,1.9);
  \draw[muted,line width=.4pt,dotted] (x0)--(p00) (x1)--(p10) (x2)--(p20);
\fill[teal!30] (p00)--(p10)--(p11)--cycle;               \fill[teal!8]  (p00)--(p01)--(p11)--cycle;               \fill[teal!8]  (p00)--(p01)--(p21)--cycle;
  \fill[teal!4]  (p01)--(p11)--(p21)--cycle;
  \fill[teal!17] (p00)--(p20)--(p21)--cycle;               \draw[hid] (p10)--(p20);
  \draw[hid,teal] (p10)--(p21);
\draw[teal,line width=1pt] (p00)--(p11) (p00)--(p21);
\draw[ink,line width=.8pt] (p00)--(p10)--(p11)--(p21)--(p20)--cycle
     (p00)--(p01) (p01)--(p11) (p01)--(p21);
\draw[path] (p00)--(p10); \draw[path] (p10)--(p11); \draw[path] (p11)--(p21);
  \foreach \p/\lab/\pl in {p00/{\mathbf{p}_{00}}/{below right},p01/{\mathbf{p}_{01}}/{above},
     p10/{\mathbf{p}_{10}}/right,p11/{\mathbf{p}_{11}}/right,p20/{\mathbf{p}_{20}}/left,p21/{\mathbf{p}_{21}}/left}
    {\fill[ink] (\p) circle (1.3pt) node[\pl,inner sep=3pt] {$\lab$};}
  \end{scope}
\begin{scope}[shift={(1.5cm,-2.75cm)},x=1cm,y=1cm]
  \draw[muted,line width=.5pt] (0,0) grid (2,1);
  \draw[path] (0,0)--(1,0); \draw[path] (1,0)--(1,1); \draw[path] (1,1)--(2,1);
  \foreach \i in {0,1,2} {\foreach \l in {0,1} {\node[gridpt] at (\i,\l) {};}}
  \foreach \i in {0,1,2} {\node[muted,below=3pt] at (\i,0) {\scriptsize $\i$};}
  \foreach \l in {0,1} {\node[muted,left=3pt] at (0,\l) {\scriptsize $\l$};}
  \node[muted] at (2.5,0) {\scriptsize $i$};
  \node[muted] at (0,1.42) {\scriptsize $j$};
  \end{scope}
\begin{scope}[shift={(7.5cm,0cm)}]
  \coordinate (x0) at (0,0,-1.4); \coordinate (x1) at (2.7,1.6,-1.4);
  \coordinate (x2) at (-2.0,2.3,-1.4);
  \fill[pale] (x0)--(x1)--(x2)--cycle;
  \draw[muted,line width=.5pt] (x0)--(x1)--(x2)--cycle;
  \node[muted] at (0.95,1.25,-1.4) {$P\subsetneq V$};
  \node[muted,below,inner sep=3pt] at (x0) {$\mathbf{v}_0$};
  \node[muted,right,inner sep=3pt] at (x1) {$\mathbf{v}_1$};
  \node[muted,left,inner sep=3pt] at (x2) {$\mathbf{v}_2$};
  \coordinate (q0) at (0,0,0);
  \coordinate (q10) at (2.7,1.6,0.3);  \coordinate (q11) at (2.7,1.6,2.8);
  \coordinate (q20) at (-2.0,2.3,0.1); \coordinate (q21) at (-2.0,2.3,1.9);
  \draw[muted,line width=.4pt,dotted] (x0)--(q0) (x1)--(q10) (x2)--(q20);
  \fill[teal!30] (q0)--(q10)--(q11)--cycle;
  \fill[teal!22] (q0)--(q11)--(q21)--cycle;
  \fill[teal!17] (q0)--(q20)--(q21)--cycle;
  \draw[hid] (q10)--(q20);
  \draw[hid,teal] (q10)--(q21);
  \draw[teal,line width=1pt] (q0)--(q21);
  \draw[ink,line width=.8pt] (q0)--(q10)--(q11)--(q21)--(q20)--cycle (q0)--(q11);
  \draw[path] (q0)--(q10); \draw[path] (q10)--(q11); \draw[path] (q11)--(q21);
  \fill[ink] (q0) circle (1.3pt) node[below right,inner sep=2pt] {$\mathbf{p}_{00}=\mathbf{p}_{01}$};
  \foreach \p/\lab/\pl in {q10/{\mathbf{p}_{10}}/right,q11/{\mathbf{p}_{11}}/right,q20/{\mathbf{p}_{20}}/left,q21/{\mathbf{p}_{21}}/left}
    {\fill[ink] (\p) circle (1.3pt) node[\pl,inner sep=3pt] {$\lab$};}
  \end{scope}
\begin{scope}[shift={(9.0cm,-2.75cm)},x=1cm,y=1cm]
  \draw[muted,line width=.5pt] (0,0)--(2,0) (0,1)--(2,1) (1,0)--(1,1) (2,0)--(2,1);
  \draw[muted,line width=.5pt,densely dotted] (0,0)--(0,1);
  \node[muted,inner sep=0pt] at (0,.5) {\footnotesize$\times$};
  \draw[path] (0,0)--(1,0); \draw[path] (1,0)--(1,1); \draw[path] (1,1)--(2,1);
  \foreach \i in {0,1,2} {\foreach \l in {0,1} {\node[gridpt] at (\i,\l) {};}}
  \foreach \i in {0,1,2} {\node[muted,below=3pt] at (\i,0) {\scriptsize $\i$};}
  \foreach \l in {0,1} {\node[muted,left=3pt] at (0,\l) {\scriptsize $\l$};}
  \node[muted] at (2.5,0) {\scriptsize $i$};
  \node[muted] at (0,1.42) {\scriptsize $j$};
  \end{scope}
  \end{tikzpicture}   \caption{The staircase triangulation for a triangle as base and segments as fibres, with $\lambda>0$ at all vertices (left) and with $\lambda(\vct{v}_0)=0$ (right).}
  \label{fig:stairs3d}
\end{figure}
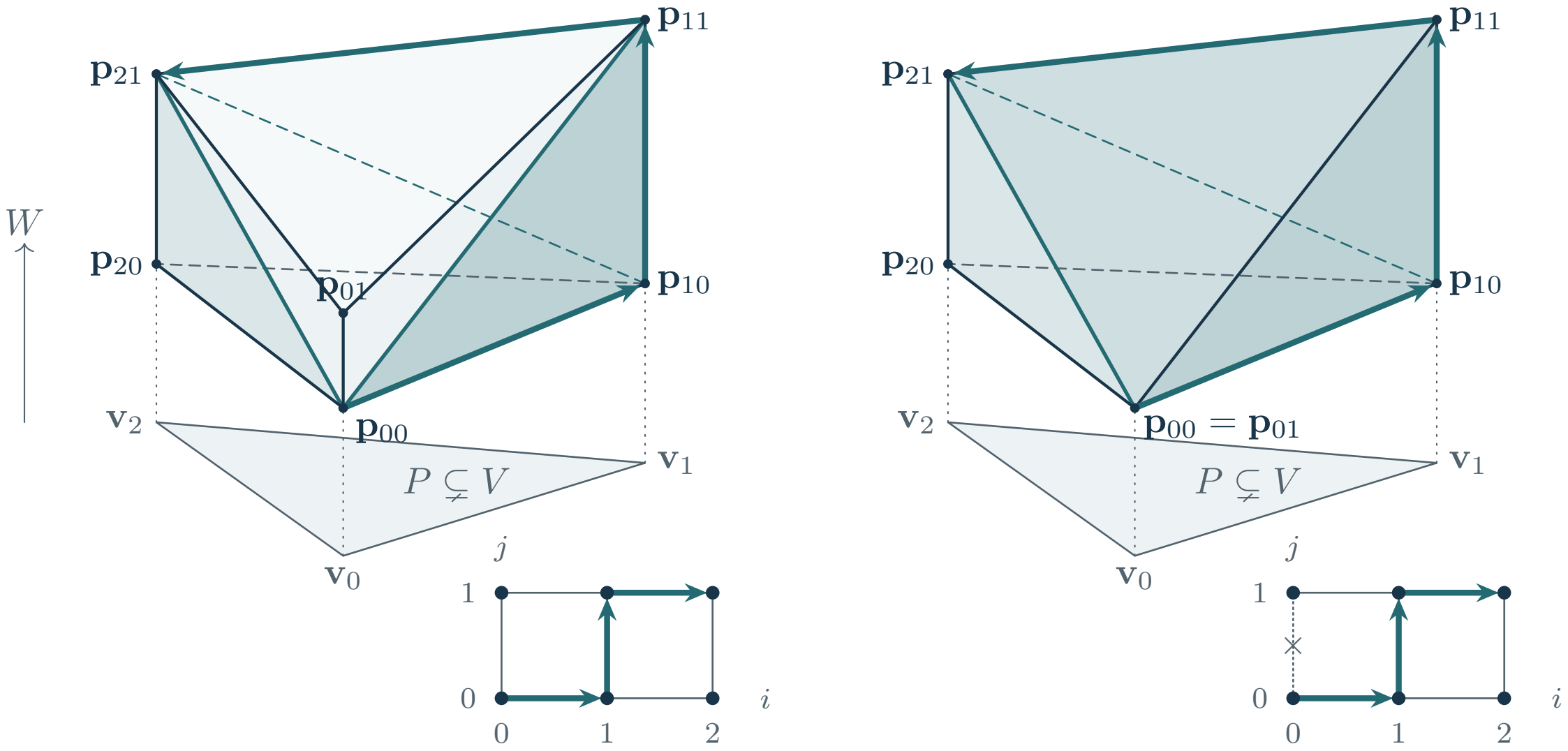

Figure~\ref{fig:stairs3d} illustrates the case $k=2$, $m=1$. If $\lambda$ is positive at all three vertices of the base, then all three lattice paths are admissible and $\Sigma$ is
dissected into three tetrahedra. If $\lambda(\vct{v}_0)=0$, then the fibre over $\vct{v}_0$ is a point, the step from $(0,0)$ to
$(0,1)$ is not allowed, and the two remaining paths dissect the pyramid
$\Sigma$ into two tetrahedra.

The case where the function $\lambda$ is positive at the vertices is easily reduced to the 
classical staircase triangulation. 
In the case where $\lambda$ vanishes at some vertex, we use a perturbation argument, for which we need
the following convergence result.

\begin{lemma}\label{lem:closed}
  Let $(P_j)$ be a sequence of polytopes in $\R^d$ and suppose that each $P_j$ is dissected into
  $d$-simplices $\Delta^1_j,\ldots,\Delta^N_j$, with $N$ fixed, and that
  each labelled sequence $(\Delta^\ell_j)$ converges to a possibly
  degenerate simplex $\Delta^\ell$. Then $(P_j)$ converges in the Hausdorff metric
  to the union $P=\bigcup_\ell \Delta^\ell$ and $P$ is convex. If $P$ has an interior point, then the non-degenerate simplices $\Delta^\ell$ dissect $P$.
  \end{lemma}

  \begin{proof}
  Since the vertices of $\Delta^\ell_j$ converge to
  those of $\Delta^\ell$, we have $d_H(\Delta^\ell_j,\Delta^\ell)\to0$ 
  (this also holds for degenerate limits). 
  For finite unions we have
  $d_H(\bigcup_\ell A_\ell,\bigcup_\ell B_\ell)
  \le\max_\ell d_H(A_\ell,B_\ell)$, and hence $P_j=\bigcup_\ell\Delta^\ell_j$ converges to $P$.

  To see that $P$ is convex, let $\vct{x},\vct{y}\in P$ and choose $\vct{x}_j,\vct{y}_j\in P_j$
converging to them. The segments $[\vct{x}_j,\vct{y}_j]$ lie in $P_j$ and converge to
$[\vct{x},\vct{y}]$. So every point of $[\vct{x},\vct{y}]$ is a limit of
points of $P_j$, and these have distance at most $d_H(P_j,P)$ from $P$.
Since $P$ is closed, $[\vct{x},\vct{y}]\subseteq P$.
  
Let $A$ be the union of the non-degenerate $\Delta^\ell$ and 
  $B$ the union of the degenerate ones.
  The set $B$ lies in a union of finitely many hyperplanes
  and has no interior points. The set $\intr P\setminus A$ is open, because
  $A$ is closed, but it is also contained in $B$, and is therefore empty. Hence $\intr P\subseteq A$,
  and since $P$ is convex and has interior
  points, it is the closure of its interior and $P=A$ follows.
  
To show that the non-degenerate $\Delta^\ell$ dissect $P$, we need to prove that their interiors are disjoint. Since the barycentric coordinates of an interior point in a simplex are positive, unique and depend continuously on the vertices, a point interior to two different $\Delta^{\ell}$ would also have to be an interior point of the corresponding $\Delta^{\ell}_j$ for sufficiently large $j$, which is impossible since these are two pieces of a dissection.
\end{proof}

\begin{proof}[Proof of Lemma~\ref{lem:stairs}]
The map $(\vct{x},\vct{y})\mapsto(\vct{x},\vct{y}-f(\vct{x}))$ is an affine bijection of $\R^d$, so we may without loss
of generality assume $f\equiv \vct{0}$. 
Let $t_i$ be the barycentric coordinates of
$P$ and write $\lambda_i=\lambda(\vct{v}_i)$. Since $\lambda$ is affine, $\Sigma$ is convex. Writing
$\vct{x}=\sum_it_i\vct{v}_i$ gives $(\vct{x},\lambda(\vct{x})\vct{y})=\sum_it_i(\vct{v}_i,\lambda_i\vct{y})$, 
and therefore
\begin{equation*}
   \Sigma=\conv\bigcup_{i=0}^k\{\vct{v}_i\}\times \lambda_iQ.
\end{equation*}
Since $\lambda\ge0$ is affine and not
identically zero, it is positive on the relative interior of $P$, and
$\Sigma$ has dimension $k+m$.

Assume first that $\lambda_i>0$ for all $i$, which implies that every lattice path is admissible. In this case, we can construct a regular projective transformation
$\Pi\colon P\times Q\to \Sigma$ that maps the staircase triangulation of the product to that of $\Sigma$. 
Set $\delta(\vct{x}):=\sum_i t_i(\vct{x})/\lambda_i$ and define the maps on $P$ and $P\times Q$, respectively,
\begin{equation*}
  \varphi(\vct{x})= \frac{1}{\delta(\vct{x})}\sum_i\frac{t_i(\vct{x})}{\lambda_i}\,\vct{v}_i, \quad \Pi(\vct{x},\vct{y})=\Bigl(\varphi(\vct{x}),\
                 \frac{\vct{y}}{\delta(\vct{x})}\Bigr).
\end{equation*}
The function $\varphi$ is a bijection of $P$ and 
$\Pi$ is a projective transformation that is regular on $P\times Q$. 
Applying the affine function $\lambda$ to $\varphi$ gives 
\begin{equation*}
  \lambda(\varphi(\vct{x}))=\lambda\left(\frac{1}{\delta(\vct{x})}\sum_i \frac{t_i(\vct{x})}{\lambda_i}\vct{v}_i\right)=\frac{1}{\delta(\vct{x})} \sum_i \frac{t_i(\vct{x})\lambda_i}{\lambda_i}=\frac{1}{\delta(\vct{x})},
\end{equation*}
so that $\Pi(\vct{x},\vct{y})=(\varphi(\vct{x}),\lambda(\varphi(\vct{x}))\vct{y})$. Thus $\Pi$ maps $P\times Q$ onto $\Sigma$,
and $\Pi(\vct{v}_i,\vct{w}_j)=\vct{p}_{ij}$. As a regular projective transformation
on a convex set, $\Pi$ maps segments to segments and preserves dissections. By Lemma~\ref{lem:staircase-triangulation}, the simplices
$\conv\{(\vct{v}_i,\vct{w}_{j})\colon (i,j)\in\gamma\}$, with $\gamma$ a lattice path, form the
staircase triangulation of the product $P\times Q$, and their images are the
simplices $\Delta_\gamma$.

If $\lambda_i=0$ for some $i$, we can apply the first case to the perturbed function $\lambda+\varepsilon$ with
$\varepsilon>0$, and let $\varepsilon\to0$. The corresponding solids converge to
$\Sigma$ in the Hausdorff metric, and their staircase simplices converge to the
simplices $\conv\{\vct{p}_{ij}\colon (i,j)\in\gamma\}$. By Lemma~\ref{lem:closed}, the
non-degenerate limits dissect $\Sigma$ and it remains to be seen which limits are
non-degenerate. The differences of consecutive vertices of $\Delta_\gamma$ are
$(\vct{0},\lambda_i(\vct{w}_{j+1}-\vct{w}_j))$ where $j$ increases, and
$(\vct{v}_{i+1}-\vct{v}_i,(\lambda_{i+1}-\lambda_i)\vct{w}_j)$ where $i$ increases. 
Projecting to $V$ shows that the latter $k$ vectors are linearly independent modulo $W$. The former
$m$ vectors lie in $W$ and are linearly independent when none of the factors $\lambda_i$ vanishes. Therefore,
$\Delta_\gamma$ is non-degenerate exactly when $\gamma$ is admissible.
\end{proof}

The definition~\eqref{eq:cayley} of $\Sigma$ makes sense when $P$ and $Q$ are polytopes of dimension $k$ and $m$ instead of simplices, and Lemma~\ref{lem:stairs} extends to this case as follows.

\begin{corollary}\label{cor:stairs-polytopes}
  Let $P\subseteq V$ and $Q\subseteq W$ be polytopes of dimension $k$ and $m$ that are dissected into simplices $\{P^a\}$ and $\{Q^b\}$, respectively. Then the polytopes
  \begin{equation*}
    \Sigma_{ab}=\{\,(\vct{x},\ f(\vct{x})+\lambda(\vct{x})\vct{y})\colon\ \vct{x}\in P^a,\ \vct{y}\in Q^b\,\}
  \end{equation*}
  dissect $\Sigma$, and each of them is dissected by the simplices of Lemma~\ref{lem:stairs}.
\end{corollary}

\begin{proof}
The polytopes $\Sigma_{ab}$ cover $\Sigma$, and their interiors are disjoint since the map $(\vct{x},\vct{y})\mapsto (\vct{x},f(\vct{x})+\lambda(\vct{x})\vct{y})$ is injective where $\lambda>0$. As $\lambda$ does not vanish identically on any of the simplices $P^a$, Lemma~\ref{lem:stairs} applies to each $\Sigma_{ab}$.
\end{proof}

\subsection{Thin solids are dissectable}
We now show that the staircase simplices of a thin solid are two-scale in the sense of Section~\ref{sec:orthogonal-limits}, provided that the base and the fibre are first dissected into orthoschemes. This is where the induction hypothesis enters.

\begin{proposition}\label{prop:thin}
  Assume that~\eqref{eq:standard} holds and that $V$ and $W$ are orthogonal. Let
  $(P_j)$ and $(Q_j)$ be sequences of polytopes of dimension $k$ and $m$ with $P_j\subseteq V$ and $Q_j\subseteq W$, and assume that they converge with fixed combinatorics to polytopes $P$ and $Q$ of the same dimensions. 
  Let $f_j\colon V\to W$ and $\lambda_j\colon V\to\R$ be affine maps with $\lambda_j\geq 0$ on $P_j$, and let $(s_j)$ be
  a sequence of positive numbers with $s_j\to 0$. Suppose that
  \begin{enumerate}[label=\textup{(\alph*)}]
  \item\label{item:thin:lambda} at each labelled vertex of the base $P_j$, either $\lambda_j$ vanishes for all
  $j$, or its values converge to a positive number, and the second case
  occurs at least once;
  \item\label{item:thin:f} the differences of the values of $f_j$ at the vertices of the base
  tend to zero.
  \end{enumerate}
  Then the solids
  \begin{equation*}
    \Sigma_j=\{\,(\vct{x},\ f_j(\vct{x})+s_j\lambda_j(\vct{x})\vct{y})\colon\ \vct{x}\in P_j,\ \vct{y}\in Q_j\,\}
  \end{equation*}
  are eventually dissectable.
  \end{proposition}

  \begin{proof}
    By taking barycentric subdivisions of $P_j$ and $Q_j$ and using Corollary~\ref{cor:stairs-polytopes}, we may without loss of generality assume that $P_j$ and $Q_j$ are simplices. The simplices of the barycentric subdivisions converge to those of $P$ and $Q$, and conditions~\ref{item:thin:lambda} and~\ref{item:thin:f} remain valid, because the value of an affine function at the mean of some vertices is the mean of its values at these vertices.
    By Assumption~\eqref{eq:standard}, the limits $P$ and $Q$ are dissectable. Let 
    $S$ and $T$ be two orthoschemes in orthoscheme dissections of $P$ and $Q$, respectively, and let
    $A_j$ and $B_j$ be the affine maps that take the labelled vertices of $P$ and $Q$ to those of $P_j$ and $Q_j$.
The images $A_jS$ and $B_jT$ are simplices that converge to $S$ and $T$, and we order their vertices by the paths of $S$ and $T$.
    Note that a vertex $\vct{v}$ of $A_jS$ has barycentric coordinates in $P_j$ that do not
    depend on $j$. 
    Hence, by~\ref{item:thin:lambda} and~\ref{item:thin:f}, 
    either $\lambda_j(\vct{v})=0$ for all $j$ or
    $\lambda_j(\vct{v})$ converges to a positive number, and the differences of the values of $f_j$ at such vertices tend to zero.
    
    By Corollary~\ref{cor:stairs-polytopes} and Lemma~\ref{lem:stairs} it suffices to show
    that, for each pair $(S,T)$ and each admissible lattice path $\gamma$,
    the staircase simplices $\Delta_\gamma^j$ over $A_jS$ and $B_jT$ are eventually dissectable. For large $j$, the set of
    admissible paths does not depend on $j$. Let $A_jS=[\vct{v}_0^j,\ldots,\vct{v}_k^j]$ and
    $B_jT=[\vct{w}_0^j,\ldots,\vct{w}_m^j]$. The
    steps of $\Delta_\gamma^j$, in the order of $\gamma$, are of two kinds. 
    \begin{enumerate}
    \item Where the second index increases from $(i,\ell)$, the step is
    \begin{equation*}
       \bigl(\vct{0},\ s_j\,\lambda_j(\vct{v}_i^j)\,(\vct{w}_{\ell+1}^j-\vct{w}_{\ell}^j)\bigr),
    \end{equation*}
    and after division by $s_j$ it converges to a positive multiple of a step of $T$. 
    \item Where the first index increases from $(i,\ell)$, the step is
    \begin{equation*}
       \bigl(\vct{v}_{i+1}^j-\vct{v}_i^j,\ \ f_j(\vct{v}_{i+1}^j)-f_j(\vct{v}_i^j)+s_j\,(\lambda_j(\vct{v}_{i+1}^j)-\lambda_j(\vct{v}_i^j))\,\vct{w}_{\ell}^j\bigr),
    \end{equation*}
    and it converges to a step of $S$, with zero component in $W$.
    \end{enumerate}
    The limiting steps are non-zero and mutually perpendicular, since $S\subsetneq V$ and $T\subsetneq W$ are orthoschemes and $V$ is orthogonal to $W$. The paths of the simplices $\Delta_\gamma^j$ therefore form a two-scale sequence, with the short steps being those at which the second index increases, 
    and Theorem~\ref{thm:two-scale} shows that the staircase simplices $\Delta_\gamma^j$ are eventually dissectable.
  \end{proof}

  Since dissectability is invariant under rotations, Proposition~\ref{prop:thin}, and with it its special case in Corollary~\ref{cor:blowup} below, also applies when the orthogonal splitting $\R^d=V_j\oplus W_j$ depends on $j$ and converges, as rotations that tend to the identity carry such splittings to a fixed one. We use this without further comment. The following special case, in which one vertex of a simplex is blown up to a small simplex, is the form in which thin solids are used in Section~\ref{sec:flat}.

  \begin{corollary}\label{cor:blowup}
  Assume that~\eqref{eq:standard} holds and that $V$ and $W$ are orthogonal. Let $(s_j)$ be a sequence of positive numbers with $s_j\to 0$, let $[\vct{v}_0^j,\ldots,\vct{v}_k^j]\subsetneq V$ and $[\vct{w}_0^j,\ldots,\vct{w}_m^j]\subsetneq W$ be labelled simplices that converge to non-degenerate simplices, and let $\vct{y}_1^j,\dots,\vct{y}_k^j\in W$ with $\vct{y}_i^j\to \vct{0}$. Then the $d$-simplices with the vertices
  \begin{equation*}
    (\vct{v}_0^j,s_j\vct{w}_0^j),\ \ldots,\ (\vct{v}_0^j,s_j\vct{w}_m^j) \quad \text{ and } \quad
    (\vct{v}_1^j,\vct{y}_1^j),\ \ldots,\ (\vct{v}_k^j,\vct{y}_k^j)
  \end{equation*}
  are eventually dissectable.
  \end{corollary}

  \begin{proof}
  Set $P_j=[\vct{v}_0^j,\ldots,\vct{v}_k^j]$ and $Q_j=[\vct{w}_0^j,\ldots,\vct{w}_m^j]$. Let $\lambda_j$ be the barycentric coordinate of $P_j$ at $\vct{v}_0^j$,
  and let $f_j\colon V\to W$ be the affine map with $f_j(\vct{v}_0^j)=\vct{0}$ and $f_j(\vct{v}_i^j)=\vct{y}_i^j$ for $i\in[k]$.
  A point of the simplex is a convex combination of the listed vertices. If $\vct{x}$ is its component in $V$, then
  the first $m+1$ vertices carry the total weight $\lambda_j(\vct{x})$, and the point is
  $(\vct{x},\ f_j(\vct{x})+s_j\lambda_j(\vct{x})\vct{y})$ with $\vct{y}\in Q_j$. Conversely, all such points
  occur. The simplex is therefore the solid over $P_j$ with fibres
  $f_j(\vct{x})+s_j\lambda_j(\vct{x})Q_j$, and Proposition~\ref{prop:thin}
  applies.
  \end{proof}

\section{Flat pyramids}\label{sec:flat}
In this section we consider sequences of $d$-simplices whose vertices approach a hyperplane. We call such simplices \emph{flat pyramids}, since each of them is a pyramid of small height over one of its facets. The simplices that are cut off when the far vertices are moved along their rays are of this kind. We show that, under Assumption~\eqref{eq:standard}, flat pyramids are eventually dissectable if their vertices converge to distinct limits at a rate that is comparable to the volume, and we use this to prove Proposition~\ref{prop:rays}.

\begin{proposition}\label{prop:flat-pyramid}
Assume that~\eqref{eq:standard} holds. Let $(s_j)$ be a sequence of positive numbers with $s_j\to 0$, and let $\Delta_j=[\vct{v}_0^j,\dots,\vct{v}_d^j]$ be $d$-simplices in $\R^d$ such that
\begin{equation*}
  \vct{v}_i^j=\vct{v}_i+O(s_j) \ \text{ for } 0\leq i\leq d, \qquad \vol_d(\Delta_j)\asymp s_j.
\end{equation*}
Suppose that the limits $\vct{v}_0,\dots,\vct{v}_d$ are pairwise distinct and that their affine span is a hyperplane. Then the simplices $\Delta_j$ are eventually dissectable.
\end{proposition}

The condition on the rate of convergence is a restriction. For example, the tetrahedra with the vertices $\vct{0},\vct{e}_1,\vct{e}_2$ and $(1/2,\sqrt{h},h)$ in $\R^3$ have volume $h/6$, while the last vertex approaches its limit at a rate of order $\sqrt{h}$ as $h\to 0$, so that Proposition~\ref{prop:flat-pyramid} does not apply. It does apply, with $s=h$, when the last vertex is replaced by $(1/2,h,h)$, even though the two families have the same limiting configuration.

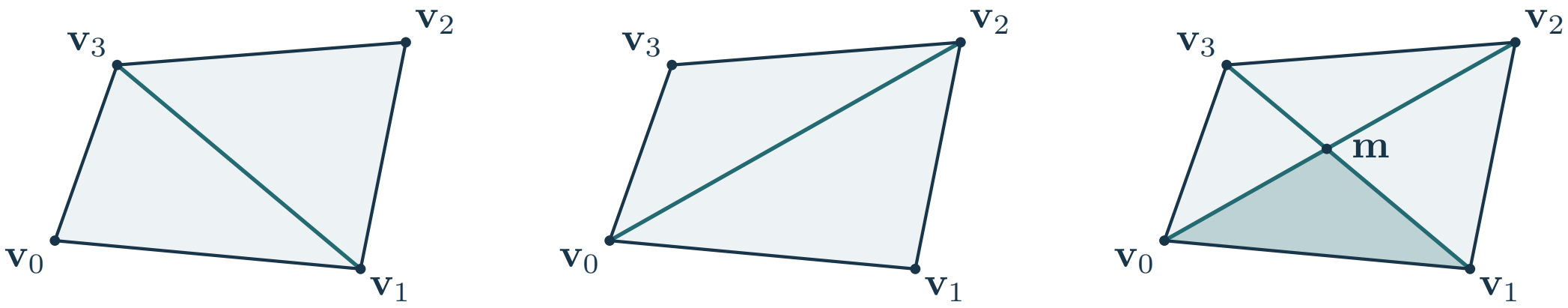
\begin{figure}[htbp]
  \centering
  \begin{tikzpicture}[font=\small,line join=round,line cap=round,x=1cm,y=1cm,
  edge/.style={draw=ink,line width=.8pt},
  cut/.style={draw=teal,line width=1pt}]
\def\quadpts{\coordinate (A) at (0,0); \coordinate (B) at (2.7,-.25);
  \coordinate (C) at (3.1,1.75); \coordinate (D) at (.55,1.55);
  \coordinate (R) at (intersection of A--C and B--D);}
\def\quadlabels{\foreach \pt/\place/\lab in {A/below left/{\mathbf{v}_0},B/below right/{\mathbf{v}_1},
                               C/above right/{\mathbf{v}_2},D/above left/{\mathbf{v}_3}}
    {\fill[ink] (\pt) circle (1.3pt) node[\place,inner sep=2pt] {$\lab$};}}
\begin{scope}
  \quadpts
  \fill[teal!8] (A)--(B)--(C)--(D)--cycle;
  \draw[cut] (B)--(D);
  \draw[edge] (A)--(B)--(C)--(D)--cycle;
  \quadlabels
\end{scope}
\begin{scope}[xshift=4.9cm]
  \quadpts
  \fill[teal!8] (A)--(B)--(C)--(D)--cycle;
  \draw[cut] (A)--(C);
  \draw[edge] (A)--(B)--(C)--(D)--cycle;
  \quadlabels
\end{scope}
\begin{scope}[xshift=9.8cm]
  \quadpts
  \fill[teal!8] (A)--(B)--(C)--(D)--cycle;
  \fill[teal!30] (A)--(B)--(R)--cycle;
  \draw[cut] (A)--(C) (B)--(D);
  \draw[edge] (A)--(B)--(C)--(D)--cycle;
  \quadlabels
  \fill[ink] (R) circle (1.3pt) node[right,inner sep=6pt] {$\mathbf{m}$};
\end{scope}
\end{tikzpicture}
   \caption{The two triangulations of a quadrilateral onto which a tetrahedron flattens, and their common refinement.}
  \label{fig:circuit}
\end{figure}

To explain the idea of the proof, note that $d+1$ points that span a hyperplane satisfy exactly one affine relation $\sum_i c_i\vct{v}_i=\vct{0}$ with $\sum_i c_i=0$, up to scaling. Collecting the terms with positive and with negative coefficients on different sides and normalising, we obtain two convex combinations of disjoint sets of points that represent the same point $\vct{m}$. Suppose first that all coefficients $c_i$ are non-zero. The convex hull of the points $\vct{v}_i$ in the hyperplane then has exactly two triangulations.
One consists of the simplices that omit one point with a positive coefficient, and the other of those that omit one point with a negative coefficient~\cite[Lemma~2.4.2]{deloera2010triangulations}. Seen
along the normal of the hyperplane, these are the two halves of the
boundary of $\Delta_j$. Both triangulations are refined by the simplices spanned by $\vct{m}$
and all the points but one of each sign, as shown in Figure~\ref{fig:circuit}. Over such a simplex both halves of the
boundary are flat, and the part of $\Delta_j$ between them is a simplex
with a short edge above $\vct{m}$ and with all other vertices near the
hyperplane. The short edge is perpendicular to the hyperplane, so that this simplex is the result of blowing up a vertex to an interval, and
Corollary~\ref{cor:blowup} shows that it is eventually dissectable.

In general, some of the coefficients vanish and the corresponding points lie outside the relation. The short edge
above $\vct{m}$ is then perpendicular only to the flat spanned by the
points that take part in the relation, and it can be oblique to the others. The proof
therefore needs two further ingredients. Lemma~\ref{lem:transverse} dissects a simplex with
an oblique short edge, provided that some of its vertices converge to points of a subspace and
all the others lie in its orthogonal complement. The proof of Proposition~\ref{prop:flat-pyramid} then reaches
this configuration by cuts that increase the number of points taking part in the limiting
relation.

All the cuts in this section are of the following kind. Let $G$ be a face of a simplex $\Delta$ and let $\vct{c}$ be a point in the relative interior of $G$. The simplices that are obtained from $\Delta$ by replacing one vertex of $G$ by $\vct{c}$ dissect $\Delta$, and we refer to this dissection as \emph{coning $G$ from $\vct{c}$}. The volume of the simplex in which the vertex $\vct{v}$ is replaced equals the volume of $\Delta$ multiplied by the barycentric coordinate of $\vct{c}$ at $\vct{v}$.

\subsection{Cuts transverse to a subspace}\label{sec:transverse}
The following lemma is also used for the layers of a needle in Section~\ref{sec:needle}.

\begin{lemma}\label{lem:transverse}
Assume that~\eqref{eq:standard} holds. Let $\R^d=H\oplus N$ be an orthogonal splitting with $\dim H=b\ge1$
and $\dim N=k+1\ge1$, and let $(s_j)$ be a sequence of positive numbers with $s_j\to 0$. Let $\vct{x}_1^j,\dots,\vct{x}_b^j$ be points in $\R^d$ that converge to linearly independent vectors in $H$, and let 
$[\vct{u}_0^j,\vct{u}_1^j,\vct{z}_1^j,\ldots,\vct{z}_k^j]\subseteq N$ be $(k+1)$-simplices of volume
comparable to $s_j$, such that $\vct{u}_0^j,\vct{u}_1^j=O(s_j)$ and such that the vectors $\vct{z}_i^j$ converge to
linearly independent vectors. Then the $d$-simplices
\begin{equation*}
  [\vct{x}_1^j,\dots,\vct{x}_b^j]*[\vct{u}_0^j,\vct{u}_1^j,\vct{z}_1^j,\ldots,\vct{z}_k^j]
\end{equation*}
are eventually dissectable.
\end{lemma}

\begin{proof}
We omit the index $j$ and call $\vct{x}_1,\dots,\vct{x}_b$ the \emph{external} vertices. The external vertices are kept throughout, and all cuts are made in $N$. At a given
stage, the simplex in $N$ has $\ell$ \emph{long} vertices $\vct{z}_1,\ldots,\vct{z}_\ell$ that converge to linearly independent vectors, and $m+1$ \emph{small} vertices of norm $O(s)$, where $m=k+1-\ell$. We maintain the property that its volume is
comparable to $s^m$. Initially, $\ell=k$ and $m=1$. Write $Z=\lin\{\vct{z}_1,\ldots,\vct{z}_\ell\}$.
Our aim is to arrive at simplices in which all small vertices have the same orthogonal projection to $Z$.

Suppose that $\ell>0$, and set $\vct{d}=Ks\sum_i \vct{z}_i\in Z$ for a constant $K>0$ to be chosen below. For a small vertex $\vct{u}$,
write its projection to $Z$ as $\sum_i a_i \vct{z}_i$. Since the $\vct{z}_i$ converge to linearly independent vectors, we have
$a_i=O(s)$. The point $\vct{c}$ of $[\vct{u},\vct{z}_1,\ldots,\vct{z}_\ell]$ with the barycentric weights
\begin{equation*}
   \lambda=\frac{1-\ell Ks}{1-\sum_i a_i}\quad\text{at }\vct{u},
   \qquad \lambda_i=Ks-\lambda a_i\quad\text{at }\vct{z}_i
\end{equation*}
has projection $\vct{d}$ to $Z$ and norm $O(s)$. We choose $K$ greater than $1+2\max_i |a_i|/s$ for
the finitely many small vertices of the simplex and all large $j$.
Then $\lambda\to1$ and $\lambda_i\asymp s$, so that $\vct{c}$ lies in the relative interior of the face $[\vct{u},\vct{z}_1,\ldots,\vct{z}_\ell]$, and we 
apply a coning operation to this face from $\vct{c}$. If we replace $\vct{u}$ by $\vct{c}$, we  
get a simplex with volume of the same ordern, and in which one more small vertex has projection $\vct{d}$. Replacing a vertex $\vct{z}_i$ by $\vct{c}$
gives a simplex with one less long vertex and one more small vertex, and multiplies the volume by a factor
comparable to $s$. We can handle the other small vertices of the first simplex in the same way, with the same point $\vct{d}$, and repeat the procedure in each of the other simplices with its
own space $Z$ and point $\vct{d}$. This gives rise to a finite tree of cuts whose depth is bounded in terms of $k$.

Consider one of the simplices at arises at the end of this procedure, and let $N'=N\cap Z^\perp$. The small vertices
project to a single point $\vct{d}=O(s)$ of $Z$, and their differences lie in $N'$.
In the determinant that gives the volume of the simplex in $N$, the $m$ differences of the small vertices contribute a
factor that is a determinant in $N'$, and the vectors $\vct{z}_i-\vct{d}$ contribute a determinant in $Z$ that
is bounded away from zero. The face spanned by the small vertices therefore has $m$-dimensional volume proportional to $s^m$. After division by $s$, it has bounded vertices
and its volume is bounded from below, and by passing to a subsequence we can assume that it converges to a non-degenerate simplex. With respect to the orthogonal splitting $\R^d=(H\oplus Z)\oplus N'$, which depends on $j$ and converges, the small vertices thus have the form $(\vct{d},s\vct{w}_i)$, where the $\vct{w}_i$ are the vertices of simplices in $N'$ with a non-degenerate limit. The remaining vertices are the external and the long vertices. Their components in $H\oplus Z$ converge to linearly independent vectors, so that together with $\vct{d}$ they span simplices with a non-degenerate limit, and their components in $N'$ converge to zero.
Corollary~\ref{cor:blowup}, applied with $V=H\oplus Z$ and $W=N'$, shows that these simplices are eventually dissectable. Note that the dimensions $b+\ell$ and $m$ of these spaces are both at least one.
\end{proof}

\subsection{Proof of Proposition~\ref{prop:flat-pyramid}}\label{sec:support}
We omit the index $j$ when there is no danger of confusion and denote the limit of a point $\vct{y}$ in a sequence of simplices by $\vct{y}^*$. Let $b+2$ be the number of non-zero coefficients in the affine relation among the limits $\vct{v}_0,\dots,\vct{v}_d$. The limits with non-zero coefficients span a flat $X$ of dimension $b$, and any $b+1$ of them are affinely independent. We call the corresponding vertices of $\Delta_j$ the \emph{sites} and write $Y$ for their convex hull, which is a face of $\Delta_j$ of dimension $b+1$. Since the limits are pairwise distinct, the relation has at least three non-zero coefficients, and hence $b\geq 1$. The remaining $k=d-b-1$ vertices are called \emph{outside} vertices. Their limits are linearly independent modulo $L(X)$, after subtracting a point of $X$. We use induction on $k$, and the constants implied in the notation $O(s)$ and $\asymp$ may depend on the limiting configuration.

We translate the origin into $X$. The projections of the sites to $X$ are $b+2$ points, any $b+1$ of which are affinely independent for large $j$, so that they satisfy a unique affine relation. Normalising its positive and negative parts separately gives convex weights on two disjoint sets of sites, and the corresponding weighted means of the sites, which we denote by $\vct{m}_+$ and $\vct{m}_-$, have the same projection $\vct{m}_j$ to $X$. For large $j$, the signs do not depend on $j$ and the weights differ from their limits by $O(s)$, as one sees by solving for them in the affine basis obtained by deleting one of the sites. In particular, $\vct{m}_j=\vct{m}+O(s)$. The limit $\vct{m}$ lies in the relative interior of the convex hull of the limits of the sites, since the average of its two representations uses every site with a positive weight.

Our aim is to replace each outside vertex by a point that projects to $\vct{m}_j$. The following two cuts replace one outside vertex $\vct{y}$, while all the other simplices that they produce have one outside vertex fewer. For the first cut, consider the flat $U=\aff(X\cup\{\vct{y}^*\})$, and choose a point $\vct{g}^*$ in the relative interior of the convex hull of $\vct{y}^*$ and the limits of the sites that is generic in the following sense. It avoids the affine spans of the facets of every simplex spanned by $\vct{y}^*$ and all but one of the limiting sites, and its projection to $X$ avoids the affine span of any $b$ limiting sites. Each of these conditions excludes a proper affine subspace of $U$. We express $\vct{g}^*$ as a convex combination with positive weights of $\vct{y}^*$ and all the limiting sites, and use the same weights at the moving vertices to define a point $\vct{g}=\vct{g}^*+O(s)$. We cone the face $[Y,\vct{y}]$ from $\vct{g}$ and continue with the simplex in which $\vct{y}$ is replaced by $\vct{g}$.

For the second cut, choose a fixed $\tau\in(0,1)$ so small that the point 
\begin{equation*}
  \vct{x}^*=\frac{\vct{m}-\tau\,\Proj_X(\vct{g}^*)}{1-\tau}
\end{equation*}
lies in the relative interior of the convex hull of the limiting sites and avoids the affine span of any $b$ of them. This is possible
since $\vct{m}$ is a relative interior point, and because the line through $\vct{m}$ and $\Proj_X(\vct{g}^*)$ meets each of these affine spans in at most one point, as $\Proj_X(\vct{g}^*)$ avoids them. Note that $\vct{m}$ itself lies in such a span, so that $\Proj_X(\vct{g}^*)\neq\vct{m}$ and the choice $\tau=0$ is not possible.
The point $(\vct{m}_j-\tau\,\Proj_X(\vct{g}))/(1-\tau)$ of $X$ is the projection of a point $\vct{w}\in\relint Y$ whose barycentric weights differ by $O(s)$ from fixed positive weights that represent $\vct{x}^*$. To see this, fix the weight at one site and solve for the
others in the affine basis given by the projections of the remaining sites. Set $\vct{z}=(1-\tau)\vct{w}+\tau\vct{g}$, so that $\Proj_X(\vct{z})=\vct{m}_j$. This is a point in the relative interior of $[Y,\vct{g}]$, and we cone this face from $\vct{z}$ and continue with the simplex in which $\vct{g}$ is replaced by $\vct{z}$.

We now check that the other simplices produced by the two cuts satisfy the hypotheses of the proposition with $k-1$ outside vertices, so that by the induction hypothesis, they are eventually dissectable. All the weights we encountered above 
have positive limits, which implies that every such simplex has volume
comparable to $s$ and every new vertex is within distance $O(s)$ of its limit.
In a simplex that omits a site, the limits of the remaining $b+1$ sites form an affine basis of $X$. In the first cut, $\vct{g}^*$ has non-zero
coordinates with respect to the affine basis of $U$ that consists of these points and $\vct{y}^*$.
In the second cut, $\vct{z}^*=(1-\tau)\vct{x}^*+\tau\vct{g}^*$ has the coefficient $\tau$ at $\vct{g}^*$ and
$1-\tau$ times the coordinates of $\vct{x}^*$ at the remaining sites, all of which are non-zero.
In both cases the limits satisfy an affine relation with $b+3$ non-zero coefficients, and the corresponding flat is $U$.
The other $k-1$ outside vertices have limits that are independent modulo $L(U)$.
This holds for the outside vertices that have not yet been replaced, and also for those that were replaced before, since the component modulo $L(X)$ of the limit of such a vertex is a positive multiple of the original one. The latter
is seen from the definition of $\vct{g}$ and $\vct{z}$ and the fact that the limiting sites lie in $X$.
Consequently, the limits span a hyperplane, and they are pairwise
distinct since their affine relation has at least four non-zero coefficients.

After $k$ replacements, we are left with one simplex in which all outside vertices project
to $\vct{m}_j$. If $k=0$, no replacements are needed and the induction hypothesis is not used.
We cone the face spanned by the sites with positive coefficients from $\vct{m}_+$, and the disjoint face spanned by the sites with negative coefficients
from $\vct{m}_-$. Each of the resulting simplices contains $\vct{m}_+$, $\vct{m}_-$ and all sites
except one of each sign (if there is only one site of a given sign, then the mean coincides with this site and nothing is done).
These simplices have volume comparable to $s$, since all weights used have
positive limits. The remaining $b$ sites project, together with $\vct{m}_j$,
to a simplex in $X$ with a non-degenerate limit. Indeed, deleting the omitted site with a positive coefficient leaves an affine basis of $X$ in the limit, and in this basis the omitted site with a negative coefficient is then replaced by $\vct{m}$, in whose representation it has a non-zero coefficient.

Finally, we translate by $-\vct{m}_j$ and set $H=X$ and $N=X^\perp$. The points $\vct{m}_+$ and $\vct{m}_-$ now lie in $N$ and have norm $O(s)$, since the sites lie within distance $O(s)$ of $X$.
The $k$ outside vertices lie in $N$ and converge to linearly independent vectors, and the
$b$ remaining sites converge to linearly independent vectors in $H$. The determinant that gives the volume of the simplex factors, with respect to the splitting $H\oplus N$, into the determinant
of the projections of these $b$ sites to $H$ and the determinant of the simplex in $N$ spanned by $\vct{m}_+$, $\vct{m}_-$ and the outside vertices. The first factor has a non-zero
limit, so that the simplex in $N$ has volume comparable to $s$. Lemma~\ref{lem:transverse} applies, with the remaining sites as external vertices, and completes the proof.\qed

\medskip

For the tetrahedra that are cut off in the second step of the introduction, the three sites are collinear in the limit.
Their two convex means are the middle site and a point on the edge
joining the other two. The single outside vertex is moved over their common
projection, and Lemma~\ref{lem:transverse} then acts on a triangle in
a plane, with one external vertex.

\subsection{Sliding the far vertices}
We now apply Proposition~\ref{prop:flat-pyramid} to the simplices that are cut off when the far vertices of a datum are moved towards the origin. 

\begin{lemma}\label{lem:shell}
Assume that~\eqref{eq:standard} holds, and let $(\vct{e},\vct{v}_1,\dots,\vct{v}_{d-1})$ be a datum. Let $\theta_1,\dots,\theta_{d-1}\in(0,1)$. Then
for sufficiently small $r>0$ and every $i\in[d-1]$, the simplex
\begin{equation*}
  \Sigma_i(r) := [r\vct{e}, \theta_1\vct{v}_1,\dots,\theta_{i-1}\vct{v}_{i-1}, \theta_i\vct{v}_i,\vct{v}_i,\vct{v}_{i+1},\dots,\vct{v}_{d-1}]
\end{equation*}
is dissectable.
\end{lemma}

\begin{proof}
Let $(r_j)$ be a sequence of positive numbers with $r_j\to 0$. It suffices to show that the simplices $\Sigma_i(r_j)$ are eventually dissectable for each $i$. The $d$ vertices of $\Sigma_i(r_j)$ other than $r_j\vct{e}$ do not depend on $j$ and form a $(d-1)$-simplex in the hyperplane
$\lin\{\vct{v}_1,\ldots,\vct{v}_{d-1}\}$, since the line through $\theta_i\vct{v}_i$ and $\vct{v}_i$ contains the origin and the other vertices form a basis of this hyperplane. The distance of $r_j\vct{e}$ from the hyperplane is a multiple of $r_j$. The vertices are therefore within distance $O(r_j)$ of their limits, and the volume is comparable to $r_j$. The limits are pairwise distinct and span the hyperplane and their affine relation gives $\theta_i\vct{v}_i$ as a convex combination of $\vct{v}_i$ and the limit $\vct{0}$ of $r_j\vct{e}$.
We can apply Proposition~\ref{prop:flat-pyramid} with $s_j=r_j$.
\end{proof}

\begin{proof}[Proof of Proposition~\ref{prop:rays}]
Let $(\vct{e},\vct{v}_1,\dots,\vct{v}_{d-1})$ be a datum that is eventually dissectable and let $a_1,\dots,a_{d-1}>0$. Choose $0<\kappa<\min_i a_i$ and set $\theta_i=\kappa/a_i$, so that $\theta_ia_i\vct{v}_i=\kappa \vct{v}_i$. 
In the simplex $[\vct{0},r\vct{e},a_1\vct{v}_1,\dots,a_{d-1}\vct{v}_{d-1}]$, cut the edge $[\vct{0},a_1\vct{v}_1]$ at $\kappa\vct{v}_1$. This splits the simplex into two simplices, with one containing $\vct{0}$ and the other containing
$a_1\vct{v}_1$. In the one with $\vct{0}$ we cut the edge $[\vct{0},a_2\vct{v}_2]$ at $\kappa\vct{v}_2$,
and so on. This gives rise to a dissection
\begin{equation*}
  [\vct{0},r\vct{e},a_1\vct{v}_1,\dots,a_{d-1}\vct{v}_{d-1}] = [\vct{0},r\vct{e},\kappa\vct{v}_1,\dots,\kappa\vct{v}_{d-1}]\ \cup\ \bigcup_{i=1}^{d-1}\Sigma_i(r),
\end{equation*}
where the $\Sigma_i(r)$ are the simplices of Lemma~\ref{lem:shell} for
the datum $(\vct{e},a_1\vct{v}_1,\dots,a_{d-1}\vct{v}_{d-1})$. They are dissectable for
sufficiently small $r$. The first simplex on the right-hand side is the image of $[\vct{0},(r/\kappa)\vct{e},\vct{v}_1,\ldots,
\vct{v}_{d-1}]$ under multiplication by $\kappa$, and it is dissectable for sufficiently small
$r$ because the original datum is eventually dissectable. It follows that the datum $(\vct{e},a_1\vct{v}_1,\dots,a_{d-1}\vct{v}_{d-1})$ is eventually dissectable. The
converse follows by exchanging the roles of the two data, with the factors $1/a_i$.
\end{proof}

\section{Needles}\label{sec:needle}
In this section, we prove Proposition~\ref{prop:needle}. Throughout, we assume~\eqref{eq:standard} and use the notation of the proposition. Thus $\vct{p}$ is a unit vector, $E\subseteq\vct{p}^\perp$ is a linear subspace of dimension $d-2$, $\vct{e}$ is a unit vector outside $\R\vct{p}\oplus E$, the simplices $Q_j=[\vct{q}_1^j,\dots,\vct{q}_{d-1}^j]\subseteq E$ converge to a non-degenerate simplex $Q$, and $r_j,h_j\to 0$. We omit the index $j$ and write $r=r_j$, $h=h_j$ and $\vct{q}_i=\vct{q}_i^j$. Choose a unit normal $\vct{n}$ to the hyperplane $\R\vct{p}\oplus E$ and write
\begin{equation*}
 \vct{e}=\alpha \vct{p}+\vct{g},\qquad \vct{g}=\vct{g}_E+\beta\vct{n},\qquad \vct{g}_E\in E,\quad \beta\ne0 .
\end{equation*}
Note that $\abs{\alpha}<1$, and that $\vct{g}$ is orthogonal to $\vct{p}$. The needle is the join $[\vct{0},r\vct{e}]*(\vct{p}+hQ_j)$. We cut it by the hyperplane $\{\vct{x}\colon \inner{\vct{p},\vct{x}}=2r\}$, which is perpendicular to $\vct{p}$. The part on the side of the near edge is called the \emph{cap}, and Section~\ref{sec:nearcap} dissects it into two pyramids and a middle part, all of which are thin solids. The results of Section~\ref{sec:slab} cut the remaining part into layers whose heights are comparable to the size of the far face, and dissects the layers using the results of Section~\ref{sec:flat}.

\subsection{The cap at the near edge}\label{sec:nearcap}
Without loss of generality (dilate by a factor $1/r$) assume that the near edge is $[\vct{0},\vct{e}]$, the far face $(\vct{p}+hQ_j)/r$, and the cap is cut off
at $\inner{\vct{p},\vct{x}}=2$. Let $W=\{\vct{p},\vct{e}\}^\perp$. The space $\vct{p}^\perp$ is the orthogonal sum of $W$ and $\R\vct{g}$, and the orthogonal projection maps $E$
isomorphically onto $W$, since $E$ meets $\lin\{\vct{p},\vct{e}\}$ only in the origin. Each $\vct{q}\in E$
therefore has a unique expression $\vct{q}=\vct{w}+\phi(\vct{w})\vct{g}$ with $\vct{w}\in W$ and a fixed linear form $\phi$ on $W$. For $\vct{q}\in Q_j$, set $\vct{y}=\vct{w}/(1-\alpha h \phi(\vct{w}))$. The denominator is positive for large $j$, and since this map takes line segments to line segments, the points $\vct{y}$ form a labelled simplex
$D_j\subseteq W$ that converges to the projection of $Q$ onto $W$.

Consider the triangle spanned by the near edge and the point $(\vct{p}+h\vct{q})/r$ of the far face. For $c\in\{0,1\}$, the ray from the endpoint $c\vct{e}$ of the near edge through this point has the direction 
\begin{equation*}
    \vct{p}+h \vct{y}+(-cr+h\phi_c(\vct{y}))\vct{e},\qquad \phi_c:=(1-cr\alpha)\phi.
\end{equation*}
To see this, express $\vct{p}+h\vct{q}-cr \vct{e}$ in terms of $\vct{p}$, $\vct{e}$ and $\vct{w}$, divide by the coefficient $1-\alpha h \phi(\vct{w})$ of $\vct{p}$,
and use $(1-\alpha h \phi(\vct{w}))^{-1}=1+\alpha h \phi(\vct{y})$. The cap therefore consists of the points
$\vct{x}=t(\vct{p}+h\vct{y})+\eta \vct{e}$ with $\vct{y}\in D_j$, $t\ge0$ and
\begin{equation}\label{eq:cap}
 t h\phi_0(\vct{y})\le\eta\le 1+t(-r+h\phi_1(\vct{y})),\qquad t+\alpha\eta\le2 .
\end{equation}
For fixed $\vct{y}$, the first two inequalities describe the strip between the two
rays, and the last one is the cut. The far point lies beyond the cut, at level $1/r>2$. Note that $t$ and $\eta$ are linear functions of $\vct{x}$, as $t\vct{p}+\eta\vct{e}$ is the component of $\vct{x}$ in $\lin\{\vct{p},\vct{e}\}$.
The first two inequalities give $\abs{\eta}\le1+O(r+h)t$, so that the third one implies that $t$ is bounded uniformly in $j$.

Choose a constant $K$ such that $K\ge1+\abs{\phi_c(\vct{y})}$ for $c\in\{0,1\}$, all $\vct{y}\in D_j$ and all large $j$.
Since $t$ is bounded on the cap, we have $t(r+2hK)<1$ there for large $j$, so that the hyperplanes $\eta=thK$ and $\eta=1-t(r+hK)$ do not meet inside the cap. They cut the cap into three parts: a pyramid with apex $\vct{0}$, a pyramid with apex $\vct{e}$, and a middle part between the two hyperplanes. On the side $\eta\leq thK$ of the first hyperplane, the second inequality in~\eqref{eq:cap} holds for all $\vct{y}\in D_j$, and on the side $\eta\geq 1-t(r+hK)$ of the second hyperplane the first inequality does. In the middle part, the first two inequalities in~\eqref{eq:cap} thus hold for all $\vct{y}\in D_j$, so that the fibre
over $t\vct{p}+\eta \vct{e}$ is exactly $thD_j\subseteq W$. The base is a quadrilateral in
$\lin\{\vct{p},\vct{e}\}$ that converges to the quadrilateral given by $t\ge0$, $0\le\eta\le1$ and $t+\alpha\eta\le2$.
The factor $t$ vanishes at the two vertices on the near edge and has
positive limits at the other two. The middle part is thus a thin solid with base of dimension two and with fibres of dimension $d-2$, and by Proposition~\ref{prop:thin} is eventually dissectable.

Consider now the pyramid with apex $c\vct{e}$. It is the union of the segments from the apex to the cutting hyperplane with directions $\vct{p}_c+h \vct{u}$, where $\vct{p}_c=\vct{p}-cr \vct{e}$
and $\vct{u}=\vct{y}+v \vct{e}$ with $\vct{y}\in D_j$ and $v$ in the interval
$[\phi_0(\vct{y}),K]$ for $c=0$, and in the interval $[-K,\phi_1(\vct{y})]$ for $c=1$. Each of these intervals has length at least one, so that the set $U_j$ of these parameters $\vct{u}$ is a polytope with the combinatorics of a prism over $D_j$, and the polytopes $U_j$ converge with fixed combinatorics to a polytope of full dimension in $W\oplus\R \vct{e}$. Put $U=\bigcup_{j=1}^\infty U_j$. 
Put $\rho_c=2-c\alpha$ and $\vct{z}_c=\rho_c \vct{p}_c/\inner{\vct{p},\vct{p}_c}$. Relative to the apex,
the base of the pyramid in the cutting hyperplane consists of the points
\begin{equation*}
\frac{\rho_c(\vct{p}_c+h\vct{u})}{\inner{\vct{p},\vct{p}_c+h\vct{u}}}=\vct{z}_c+h\, \psi_j(\vct{u}),\qquad
 \psi_j(\vct{u}):=\frac{\rho_c}{\inner{\vct{p},\vct{p}_c+h\vct{u}}}
 \left(\vct{u}-\frac{\inner{\vct{p},\vct{u}}}{\inner{\vct{p},\vct{p}_c}}\vct{p}_c\right).
\end{equation*}
The map $\psi_j$ takes values in $\vct{p}^\perp$, and it is the composition of an affine map with a central projection between two hyperplanes that do not contain the origin. As the denominators are positive, it maps $U_j$ to a polytope with the same face lattice. Uniformly on the polytopes $U_j$, the maps $\psi_j$ converge to the linear map
$\vct{u}\mapsto (2-c\alpha)(\vct{u}-\inner{\vct{p},\vct{u}}\vct{p})$, which takes $W\oplus\R \vct{e}$ isomorphically onto $\vct{p}^\perp$.
Hence the polytopes $\psi_j(U_j)\subseteq\vct{p}^\perp$ converge with fixed
combinatorics to a polytope of dimension $d-1$. Relative to its apex, the pyramid consists of the points $\tau\vct{z}_c+\tau h\,\psi_j(\vct{u})$ with $\tau\in[0,1]$ and $\vct{u}\in U_j$. Since $\inner{\vct{p},\vct{z}_c}=\rho_c$, it
is the solid over the segment $[\vct{0},\rho_c\vct{p}]$ whose fibre over $\tau\rho_c\vct{p}$ is $\tau(\vct{z}_c-\rho_c\vct{p})+\tau h\,\psi_j(U_j)$. The factor $\tau$ vanishes at one endpoint of the base and equals one at the other, and the translations $\tau(\vct{z}_c-\rho_c\vct{p})$ converge to zero since $\vct{p}_c\to\vct{p}$. The pyramid is therefore a thin solid with base of dimension $1$ and fibres of dimension $d-1$, and Proposition~\ref{prop:thin} shows that both pyramids are eventually dissectable. This completes the dissection of the cap.

\subsection{Layers up to the far face}\label{sec:slab}
We return to the original scale. For a point $\vct{x}$ of the needle, let $z$ be the barycentric weight of the vertex $r\vct{e}$ and let $u=\inner{\vct{p},\vct{x}}$.
Then the total weight of the far face is $u-r\alpha z$, and hence
\begin{equation}\label{eq:needle-point}
 \vct{x}=u\vct{p}+rz\vct{g}+h(u-r\alpha z)\vct{q},\qquad \vct{q}\in Q_j.
\end{equation}
For $2r\le u\le1$ the weight $z$ ranges over the interval $0\le z\le T(1-u)$, where
$T=(1-r\alpha)^{-1}$. In fact, the upper bound expresses that the 
weight at the origin is non-negative, and the weight of the far face satisfies $u-r\alpha z\asymp u$ uniformly,
because $r/u\le1/2$ and $T\to1$.

We choose levels $2r=u^{(0)}<u^{(1)}<\cdots<u^{(N)}=1$ in a geometric progression with
$N=\ceil{\log(1/(2r))/\log(1+h)}$, and call the part of the needle between two consecutive levels a \emph{layer}. For large $j$, the common ratio of the progression lies between
$\sqrt{1+h}$ and $1+h$. The height $w$ of a layer therefore satisfies $w\asymp hu$ for all levels $u$ of the layer, so that it is comparable to the factor
$h(u-r\alpha z)$ of $Q_j$ in~\eqref{eq:needle-point}. The number of layers is not bounded as $j\to\infty$, and for this reason all estimates below are uniform over the layers.

\begin{figure}[htbp]
  \centering
  \begin{tikzpicture}[font=\small,line join=round,line cap=round]
\begin{scope}[x=5.7cm,y=2.95cm]
\coordinate (O) at (0,0); \coordinate (P) at (1,0); \coordinate (R) at (.065,1);
\fill[ink!6] (O)--(R)--(.24,.8128)--(.24,0)--cycle;
\fill[teal!16] (.44,0)--(.58,0)--(.58,.4492)--(.44,.5989)--cycle;
\draw[ink] (O)--(R)--(P)--cycle;
\foreach \x in {.24,.32,.44,.58,.76}{\draw[teal] (\x,0)--(\x,{(1-\x)/.935});}
\draw[ink,dashed] (.24,{.22*(1-.24)})--(1,0) (.24,{.78*(1-.24)})--(1,0);
\fill[teal!40] (.44,{.22*(1-.44)})--(.44,{.78*(1-.44)})--(.58,{.78*(1-.58)})--cycle;
\draw[teal!75!black,thick] (.44,{.22*(1-.44)})--(.58,{.78*(1-.58)});
\node[below] at (0,0) {$0$}; \node[below] at (.24,0) {$2r$};
\node[below] at (.44,0) {$t$}; \node[below] at (.58,0) {$t+w$};
\node[below] at (1,0) {$1$}; \node[right] at (1.06,0) {$u$};
\node[left] at (.065,1) {$z$};
\end{scope}
\begin{scope}[shift={(8.6cm,.25cm)},x=1.12cm,y=.95cm]
\foreach \y/\lab in {0/{\mathbf{b}_i(\mu_0)},1/{\mathbf{a}_i},2/{\mathbf{b}_i(\mu_1)}}{
 \draw[ink!35] (0,\y)--(2,\y);
 \node[left] at (-.12,\y) {$\lab$};
}
\foreach \x/\lab in {0/1,1/2,2/3}{
 \draw[ink!35] (\x,0)--(\x,2); \node[below] at (\x,-.1) {$i=\lab$};
}
\draw[teal,line width=1.3pt] (0,0)--(1,0)--(1,2)--(2,2);
\draw[ink,dashed,line width=.8pt] (0,0)--(0,1)--(2,1)--(2,2);
\foreach \x in {0,1,2}{\foreach \y in {0,1,2}{\fill[ink] (\x,\y) circle (1pt);}}
\end{scope}
\end{tikzpicture}
   \caption{The layers of a needle in the $(u,z)$-plane, with the part cut out by an interval and one of its triangles (left), and two lattice paths for $d=4$ (right).}
  \label{fig:needle-layer}
\end{figure}
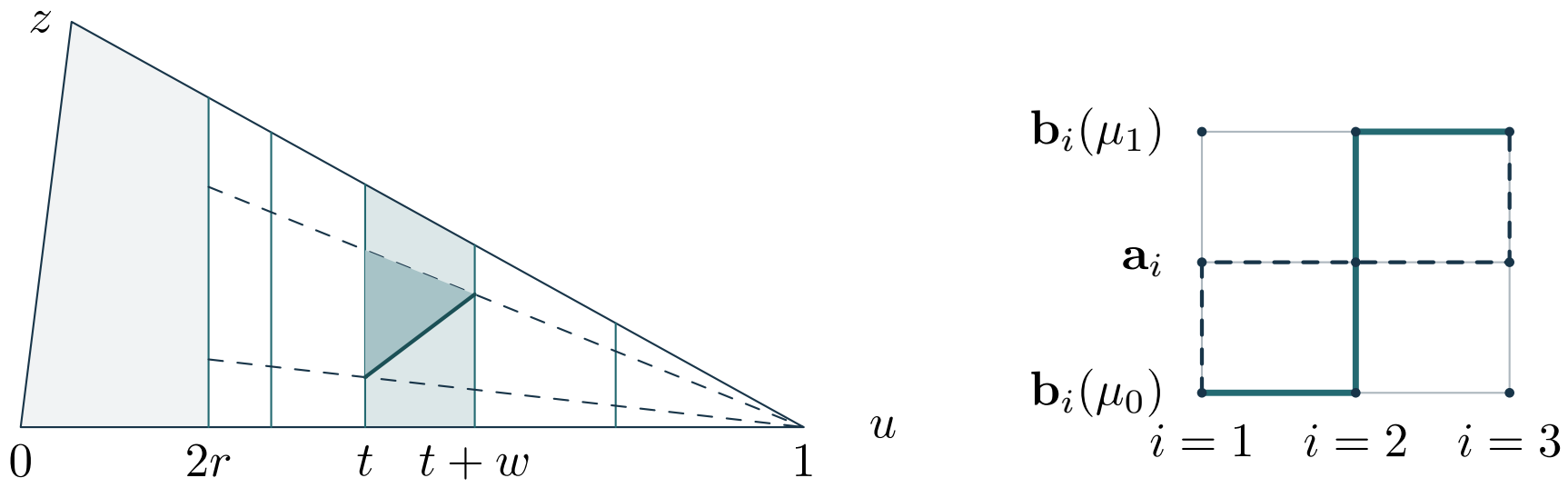

Fix a layer. An interval $[\mu_0,\mu_1]\subseteq[0,T]$ of length $\delta=\mu_1-\mu_0>0$ cuts out the part of the layer
with $(1-u)\mu_0\le z\le(1-u)\mu_1$. Subdividing the interval dissects this part,
since $u$ and $z$ are determined by the components of $\vct{x}$ along $\vct{p}$ and $\vct{n}$.
In the $(u,z)$-plane this part corresponds to a trapezoid, or to a triangle in the last
layer, as shown in the left panel of Figure~\ref{fig:needle-layer}. We cut the trapezoid along a diagonal, and order the corners of each
resulting triangle so that the two corners on the same level $u_0$ come first and last,
and the opposite corner, at level $u_1$, lies between them. Note that $u_0<1$ and
$\abs{u_1-u_0}=w$.

By~\eqref{eq:needle-point}, the part of the needle over such a triangle is a solid of the form~\eqref{eq:cayley}, with base in $\lin\{\vct{p},\vct{g}\}$ and fibres $h(u-r\alpha z)Q_j$ in the complementary space $E$, where the factor is positive and affine. Lemma~\ref{lem:stairs} dissects it into staircase simplices. The copies of the vertex $\vct{q}_i$ over the two corners at level $u_0$ are $\vct{b}_i(\mu_0)$ and $\vct{b}_i(\mu_1)$, where
\begin{equation*}
 \vct{b}_i(\mu)=u_0\vct{p}+r(1-u_0)\mu\, \vct{g}+
          h\bigl(u_0-r\alpha(1-u_0)\mu\bigr)\vct{q}_i,
\end{equation*}
and we write $\vct{a}_i$ for the copy of $\vct{q}_i$ over the opposite corner. A lattice path passes from the first corner to the second at some index $i$ and from the second corner to the third at some index $i'\geq i$, so that the corresponding staircase simplex has the vertices
\begin{equation*}
  \vct{b}_1(\mu_0),\dots,\vct{b}_i(\mu_0),\ \vct{a}_i,\dots,\vct{a}_{i'},\ \vct{b}_{i'}(\mu_1),\dots,\vct{b}_{d-1}(\mu_1).
\end{equation*}
The right panel of Figure~\ref{fig:needle-layer} shows a path with $i=i'$ and a path with $i<i'$. The $d-2$ steps of such a simplex that do not change the corner are the successive steps
of $Q_j$, each multiplied by a factor comparable to $w$. Modulo $E$,
the two steps that change the corner span a parallelogram of area
$w r(1-u_0)\delta\abs{\beta}$, as one sees in the orthonormal coordinates given by $\vct{p}$ and $\vct{n}$. Since
$Q$ is non-degenerate, the staircase simplex $\Delta$ therefore satisfies
\begin{equation}\label{eq:needle-volume}
       \vol_d(\Delta)\asymp w^{d-1}r(1-u_0)\delta,
\end{equation}
with constants that are uniform over all layers, intervals and lattice paths. We show that the staircase simplices are dissectable when $j$ is large and the interval is short, and treat the cases $i<i'$ and $i=i'$ separately.

Suppose that a layer of some needle is not dissectable. We keep this needle and this layer
fixed, bisect the interval $[0,T]$, and retain a half whose part of the layer is not dissectable. Repeating this, we obtain nested intervals that shrink to a point $\mu^*$, and each of them gives a staircase simplex that is not dissectable. Suppose that $i<i'$ for infinitely many of these simplices. Passing to a subsequence, we can assume that the type of the triangle and the lattice path are the same for all of them. In the limit, the points $\vct{b}_v(\mu_0)$ and $\vct{b}_v(\mu_1)$ both converge to $\vct{b}_v(\mu^*)$, but as $i<i'$, no index $v$ occurs at both corners of level $u_0$. The limits of the vertices are therefore pairwise distinct. They span
a hyperplane, since the steps that do not change the corner span $E$ in the limit, and since modulo $E$ the limits reduce to two distinct points, one at each of the levels $u_0$ and $u_1$. The vertices differ
from their limits by $O(\delta)$, and by~\eqref{eq:needle-volume}
the volume is comparable to $\delta$ for this fixed layer.
Proposition~\ref{prop:flat-pyramid} then shows that these simplices are dissectable for small $\delta$, which is a
contradiction. Hence a layer that is not dissectable contains a staircase simplex with
$i=i'$ that is not dissectable, over an interval of arbitrarily small length $\delta$.

Suppose now that, for infinitely many $j$, some layer of the needle is not dissectable. For each such $j$ we choose a staircase simplex with $i=i'$ that is not dissectable and for which $r\delta/w\le 1/j$, and we pass to a subsequence along which $i$ is constant.
The only vertex of this simplex that is not at level $u_0$ is $\vct{a}_i$. We translate $\vct{b}_i(\mu_0)$ to
the origin and divide all lengths by $w$. The facet opposite $\vct{a}_i$ then lies in $\vct{p}^\perp$ and has
a short edge from the origin to $(\vct{b}_i(\mu_1)-\vct{b}_i(\mu_0))/w$, whose length is $O(s_j)$ with
\begin{equation*}
                   s_j:=r(1-u_0)\delta/w\longrightarrow0 .
\end{equation*}
The other $d-2$ vertices of this facet converge, on a subsequence, to linearly independent
vectors. Indeed, the two copies of a vertex $\vct{q}_v$ at level $u_0$ differ by
$O(s_j)$ after rescaling, and the differences $\vct{b}_v(\mu_0)-\vct{b}_i(\mu_0)$ are the differences $\vct{q}_v-\vct{q}_i$ multiplied by
$h(u_0-r\alpha(1-u_0)\mu_0)$, which is comparable to $w$.
By~\eqref{eq:needle-volume}, the volume of the rescaled simplex is comparable to $s_j$,
and so is the volume of the facet, since the distance of the rescaled vertex $\vct{a}_i$ from $\vct{p}^\perp$ is one. To locate this vertex, note that for fixed $\vct{q}_i$ and fixed $\mu=z/(1-u)$, increasing $u$ by $w$ in~\eqref{eq:needle-point} displaces
$\vct{x}$ by $w(\vct{p}-r\mu\, \vct{g}+h(1+r\alpha\mu)\vct{q}_i)$, while changing $\mu$
between $\mu_0$ and $\mu_1$ displaces it by $O(r\delta)$. On a subsequence, the rescaled vertex $\vct{a}_i$
therefore converges to $\vct{p}$ or to $-\vct{p}$.
Lemma~\ref{lem:transverse} applies with $H=\R \vct{p}$, with $\vct{p}^\perp$ in the role of $N$, and with the single external vertex
$\vct{a}_i$, and shows that the chosen simplices are eventually dissectable. This contradiction shows that, for large $j$, every layer of the needle is dissectable.

\begin{proof}[Proof of Proposition~\ref{prop:needle}]
The hyperplane $\{\vct{x}\colon\inner{\vct{p},\vct{x}}=2r_j\}$ and the hyperplanes at the levels chosen in Section~\ref{sec:slab} cut the needle into the cap and finitely many layers. For large $j$, the cap is dissectable by Section~\ref{sec:nearcap} and all layers are dissectable by Section~\ref{sec:slab}.
\end{proof}

\section{Conclusions and open problems}\label{sec:conclusions}
We have shown that every Euclidean simplex, and hence every convex polytope, can be dissected into finitely many orthoschemes. We conclude with a conjecture on the number of pieces and with some remarks on simplices in spaces of constant curvature.

The number of orthoschemes in our dissection depends on the simplex. In dimensions up to five this dependence can be avoided: two right triangles suffice for a triangle, twelve orthoschemes suffice for a tetrahedron and this number cannot be improved~\cite{lenhard1960orthogonaltetraeder,bohm1980orthogonaltetraeder}, and the bounds of 500 pieces in dimension four and of 12{,}598{,}800 pieces in dimension five hold for all simplices of these dimensions~\cite{tschirpke1993dissection,tschirpke1994fivedimensional}. We suspect that this is the case in every dimension.

\begin{conjecture}\label{conj:bound}
For every $d\geq 1$ there exists a number $N(d)$ such that every $d$-simplex can be dissected into at most $N(d)$ orthoschemes.
\end{conjecture}

The only orthoschemes constructed in this paper are those of Section~\ref{sec:orthogonal-limits}, where each simplex of a two-scale sequence is cut into a number of orthoschemes that is bounded in terms of the dimension (Proposition~\ref{prop:cells}). The dependence on the simplex enters through the subdivisions of the chosen edge and of the far face in Section~\ref{sec:induction}, and through the layers of a needle in Section~\ref{sec:needle}, whose number grows as the needle becomes thinner. These subdivisions are needed because the short edge is in general not perpendicular to the hyperplane spanned by the origin and the far face. In fact, if $\vct{e}$ is perpendicular to $\vct{v}_1,\dots,\vct{v}_{d-1}$, then the simplex $[\vct{0},r\vct{e},\vct{v}_1,\dots,\vct{v}_{d-1}]$ is a thin solid over the base $[\vct{0},\vct{v}_1,\dots,\vct{v}_{d-1}]$ with fibres parallel to $\vct{e}$, and Proposition~\ref{prop:thin} applies to it directly. Conjecture~\ref{conj:bound} would imply, in particular, that the needles of Proposition~\ref{prop:needle} can be dissected into a number of orthoschemes that stays bounded along the sequence. For $d\leq 5$ this follows from the bounds cited above, while the number of layers in our construction tends to infinity. It would be interesting to see if needles can be dissected into a bounded number of orthoschemes in every dimension.

Hadwiger's problem also makes sense in spherical and in hyperbolic space, where it has been settled up to dimension five~\cite[\S 4]{tschirpke1994fivedimensional}. A \emph{spherical $d$-simplex} is the intersection of the unit sphere $\sphere{d}\subseteq \R^{d+1}$ with the cone generated by $d+1$ linearly independent vectors, and it is called an orthoscheme if its facets can be ordered so that all but consecutive ones are perpendicular. In the spherical case, the problem can be reduced to the Euclidean one.

\begin{corollary}\label{cor:spherical}
Every spherical simplex can be dissected into finitely many spherical orthoschemes.
\end{corollary}

A spherical $d$-simplex requires at most as many pieces as the Euclidean $(d+1)$-simplex $\Delta$, so that Conjecture~\ref{conj:bound} would give a bound in the spherical case as well. We do not know of a similar reduction for hyperbolic simplices. The only step of our proof that produces orthoschemes consists of dropping perpendiculars onto nested faces (Lemma~\ref{lem:coning}), and this construction is available in hyperbolic space. We therefore suspect that the approach of this paper can be adapted to the hyperbolic setting. The proof uses rescaling at several places, however, and hyperbolic space has no similarities, so that such an adaptation is not a priori trivial.

\bibliographystyle{alpha}

\end{document}